\documentclass[10pt,a4paper]{amsart}

\usepackage[T1]{fontenc}
\usepackage{lmodern}
\usepackage{amsmath,amssymb,mathtools,mathrsfs}
\usepackage{microtype,enumitem}
\usepackage{geometry}
\usepackage{xcolor}
\definecolor{crossref}{rgb}{0.06,0.22,0.37}
\usepackage[hidelinks]{hyperref}
\usepackage{bookmark}

\title[Right-handedness on strictly convex energy levels]%
{Right-handedness on strictly convex energy levels\\
and a conjecture of Ghys}
\author{Umberto L. Hryniewicz \and Pedro Salom\~ao}
\hypersetup{
  pdftitle={Right-handedness on strictly convex energy levels and a conjecture of Ghys},
  pdfauthor={Umberto L. Hryniewicz and Pedro Salom\~ao}
}

\newtheoremstyle{result}{.75\baselineskip}{.75\baselineskip}{\itshape}{}{\bfseries}{.}{.45em}{}
\newtheoremstyle{ordinary}{.75\baselineskip}{.75\baselineskip}{\normalfont}{}{\bfseries}{.}{.45em}{}

\theoremstyle{result}
\newtheorem{theorem}{Theorem}[section]
\newtheorem{proposition}[theorem]{Proposition}
\newtheorem{lemma}[theorem]{Lemma}
\newtheorem{corollary}[theorem]{Corollary}

\theoremstyle{ordinary}
\newtheorem{definition}[theorem]{Definition}
\newtheorem{remark}[theorem]{Remark}

\newcommand{\R}{\mathbb R}
\newcommand{\C}{\mathbb C}
\newcommand{\Z}{\mathbb Z}
\newcommand{\N}{\mathbb N}
\newcommand{\Q}{\mathbb Q}
\newcommand{\F}{\mathbb F}
\newcommand{\A}{\mathcal A}
\newcommand{\eps}{\varepsilon}
\newcommand{\wt}[1]{\widetilde{#1}}
\DeclareMathOperator{\lk}{lk}
\DeclareMathOperator{\slk}{sl}
\DeclareMathOperator{\wind}{wind}
\DeclareMathOperator{\CZ}{CZ}
\DeclareMathOperator{\ind}{ind}
\DeclareMathOperator{\supp}{supp}
\DeclareMathOperator{\im}{im}
\DeclareMathOperator{\coker}{coker}

\DeclareMathOperator{\id}{id}
\DeclareMathOperator{\Spec}{Spec}
\DeclareMathOperator{\dist}{dist}
\DeclareMathOperator{\Int}{int}
\DeclareMathOperator{\PD}{PD}
\DeclareMathOperator{\diag}{diag}

\begin{document}

\begin{abstract}
We prove that the Reeb flow on a smooth compact and strictly convex energy level in $\R^4$ is right-handed. Combining our angular criterion with estimates from~\cite{LS} (see also~\cite{LSeq,LSsmall}), we answer a conjecture of \'Etienne Ghys concerning the planar circular restricted three-body problem. For every positive mass ratio and every energy below the first Lagrange value, the regularized flow over each bounded component of the Hill region lifts to a right-handed flow on the three-sphere. Using~\cite{LSHill} we obtain the same conclusion for the bounded component in Hill's lunar problem at every subcritical energy. In this problem we also obtain a positive lower bound on the transverse angular speed in a suitable frame, uniform in the energy after rescaling. We also prove right-handedness for the lift to the three-sphere of the geodesic flow of a Riemannian two-sphere whose curvature is pinched by more than $1/4$. For an arbitrary dynamically convex contact form on the three-sphere we prove that two distinct periodic orbits link positively and that every nonempty finite collection of periodic orbits binds an open book whose pages are $\partial$-strong positive global surfaces of section. The argument for periodic orbits uses sutured embedded contact homology and pseudoholomorphic curves of possibly positive genus. 
\end{abstract}

\maketitle

\tableofcontents

\section{Introduction and main results}\label{sec:intro}

Let $(z_1,z_2)$ be complex coordinates on $\C^2$ and let
\[
  \alpha_0=\frac{1}{4i}\sum_{j=1}^2
       \big(\bar z_j\,dz_j-z_j\,d\bar z_j\big),\qquad
  \omega_0=d\alpha_0 .
\]
The fibers of the Hopf fibration are the periodic orbits of the Reeb flow of the contact form $\lambda_0$ given by pulling $\alpha_0$ back to $S^3$ by the inclusion map. Any two distinct fibers, oriented by the flow, have linking number one. Moreover, every finite nonempty collection of fibers spans a global surface of section. 

The two properties of the Hopf flow just mentioned are closely
related. In his work on right-handed vector fields, \'Etienne
Ghys~\cite{Ghys} showed that every nonempty finite collection of
periodic orbits of a right-handed flow on $S^3$ binds an open book
whose pages are global surfaces of section. The point is that
right-handedness requires positivity of linking also for invariant
measures carried by nonperiodic trajectories.

The idea of measuring linking between trajectories which need
not close goes back to the work of Arnol'd~\cite{Arn} on the
asymptotic Hopf invariant. For a volume preserving flow on $S^3$,
helicity can be computed by averaging the asymptotic linking number
of pairs of trajectories with respect to the invariant volume,
see also Vogel~\cite{Vog}. Ghys asked for positivity for
\emph{every pair} of ergodic invariant probability measures.
For instance, two distinct periodic orbits with their normalized
invariant measures contribute their linking number divided by the
product of their periods. We use the formulation of~\cite[Definition~2.6]{FH}, recalled in Section~\ref{sec:prelim}, which also specifies the condition when
both measures are supported on the same periodic orbit and avoids
assuming that a quadratic linking form is defined on all invariant
measures.

What becomes of the right-handedness of the Hopf flow when the
round sphere is replaced by a strictly convex energy level?
Our main result is the following.

\begin{theorem}\label{thm:main}
Let $C\subset\C^2$ be a compact convex body containing the origin in
its interior. If $\partial C$ is smooth and strictly convex, then the
Reeb flow of the contact form given by the pull back of $\alpha_0$ to $\partial C$ via the inclusion $\partial C \hookrightarrow \C^2$ is right-handed.
\end{theorem}

Throughout this paper strict convexity of a smooth hypersurface means
that its second fundamental form with respect to the outward normal is
positive definite. The Hamiltonian and Reeb parametrizations of its
characteristics differ by a positive change of time. Right-handedness
is unchanged by such a reparametrization, see
Section~\ref{sec:prelim}.

There is also a connection in the reverse direction. Rohil
Prasad~\cite[Theorem~1.2]{Pr} proved that on a closed oriented
rational homology three-sphere a volume preserving right-handed
vector field becomes a Reeb vector field after multiplication
by a smooth positive function. The question addressed here is
which geometric conditions on a contact form ensure that its
Reeb vector field is right-handed.

Recall that a contact form $\lambda$ on $S^3$ is called
\emph{dynamically convex} if the Conley--Zehnder index of every
periodic Reeb orbit, computed in a global symplectic frame of
$\ker\lambda$, is at least three. In the degenerate case one takes
the lower semicontinuous extension of the index. This notion was
introduced by Hofer, Wysocki and Zehnder~\cite[Definition~1.2]{HWZ},
who proved in Theorems~1.3 and~3.4 of the same paper that
strict convexity implies dynamical convexity and that dynamically
convex Reeb flows on $S^3$ admit disk-like global surfaces of section.


\begin{theorem}\label{thm:periodic}
Let $\lambda$ be a dynamically convex contact form on $S^3$. Then
$\lk(P,Q)>0$ for every pair of geometrically distinct periodic Reeb
orbits $P,Q$. Moreover, each simple periodic Reeb orbit $P$ is a
fibered knot and
\[
                     \slk(P)=2g(P)-1 ,
\]
where $g(P)$ denotes its Seifert genus.
\end{theorem}

We orient $S^3$ by $\lambda\wedge d\lambda$ and the orbits by the
Reeb flow. The number $\slk(P)$ is the self-linking number of $P$
as a transverse knot. An unknotted periodic orbit of self-linking
number $-1$ will be called a \emph{Hopf orbit}. In particular,
Theorem~\ref{thm:periodic} implies that every unknotted periodic
orbit is a Hopf orbit. Compare the characterization in terms of
symplectic slicing in~\cite[Theorem~1.1]{HSS2}.

Recall that a knot is \emph{fibered} if it is the binding of an open book. Thus its complement fibers over $\R/\Z$ with the fibration given near the knot by the meridional angle divided by $2\pi$ in suitable tubular coordinates. The closures of the fibers are the pages of the open book.

A global surface of section is a compact embedded surface whose boundary is a union of periodic orbits, whose interior is transverse to the flow and meets every trajectory outside the boundary in forward and backward time. We orient the surface so that the flow is positively transverse to its interior. The induced boundary orientation need not agree with that of the flow. When they agree on every boundary component we call the global surface of section \emph{positive}. It was proved in~\cite[Theorem~1.1]{HSS1} that every nonempty finite collection of Hopf orbits of a dynamically convex Reeb flow on $S^3$ bounds such a surface. We obtain the following generalization.

\begin{theorem}\label{thm:sections}
Let $L$ be a nonempty finite link formed by periodic Reeb orbits of a dynamically convex contact form on $S^3$. Then $L$ binds an open book decomposition of $S^3$ whose pages are $\partial$-strong positive global surfaces of section for the Reeb flow.
\end{theorem}

The genus of the pages brings us back to asymptotic linking. Pierre Dehornoy and Ana Rechtman~\cite{DRg} expressed the Euler characteristic of a surface transverse to a flow in its interior and bounded by periodic orbits in terms of data along its boundary. One striking consequence of their work concerns the knots formed by long periodic orbits of a right-handed flow. In the case of $S^3$, let $P_n$ be simple periodic orbits of periods $T_n\to\infty$ whose normalized orbit measures converge weakly to an ergodic invariant probability measure $\mu$. Their genus theorem \cite[Theorem~1.1]{DRg} identifies the limit of $2g(P_n)/T_n^2$ with the helicity of $\mu$ for the given flow. In particular the self-linking formula in Theorem~\ref{thm:periodic} gives the same limit for $\slk(P_n)/T_n^2$ on the energy levels of Theorem~\ref{thm:main}.

Theorems~\ref{thm:periodic} and~\ref{thm:sections} require no nondegeneracy assumption. Even for a knot, Theorem~\ref{thm:sections} goes beyond fiberedness. Every orbit off the binding crosses each page in both time directions. Along each binding orbit the page determines a circle of normal rays. The $\partial$-strong condition requires this circle to be a global section for the linearized polar flow, see Definition~\ref{def:partial-strong}.

The question whether every dynamically convex Reeb flow on $S^3$ is right-handed was raised in~\cite[Question~1]{HSS1}. In addition to Theorems~\ref{thm:periodic} and~\ref{thm:sections} one must deal with two aperiodic ergodic measures, which may coincide. It is at this point that we make use of an extra hypothesis.

Let $X=X_\lambda$ be the Reeb vector field of $\lambda$ and $\phi^t$ its flow. Fix a global $d\lambda$-symplectic frame $\tau$ of $\xi=\ker\lambda$. For $v\in\xi_z\setminus\{0\}$ denote by $\Theta_\tau(t,z,v)$ the change of argument of $d\phi^s(z)v$, $0\le s\le t$, computed in $\tau$. We shall consider the condition that there exist $a>0$, $b\ge0$ such that
\begin{equation}\label{eq:growth}
 \Theta_\tau(t,z,v)\ge at-b\qquad
 \text{for all }t\ge0,\quad z\in S^3,\quad v\in\xi_z\setminus\{0\}.
\end{equation}
This condition is independent of $\tau$. In fact, a change of frame lifts to the universal cover of the symplectic group since $S^3$ is simply connected. The resulting change of lifted argument is bounded. 

\begin{theorem}\label{thm:uniform}
Let $\lambda$ be a dynamically convex contact form on $S^3$ satisfying~\eqref{eq:growth}. Then its Reeb flow is right-handed.
\end{theorem}

For strictly convex energy levels there is a global frame in which
the instantaneous angular speed has a positive lower bound. Thus
Theorem~\ref{thm:main} follows from Theorem~\ref{thm:uniform} and
the dynamical convexity theorem of Hofer, Wysocki and Zehnder.
We give the short argument in Section~\ref{sec:convex}. Another
application concerns geodesic flows.

\begin{corollary}\label{cor:sphere}
Let $g$ be a positively curved Riemannian metric on $S^2$ whose Gaussian curvature~$K$ satisfies $K_{\min}\le K\le K_{\max}$ and $K_{\min}/K_{\max}>1/4$. Then the geodesic flow of $g$ lifts to a right-handed flow on $S^3$.
\end{corollary}

The question of handedness for geodesic flows has a history
of its own. In his work on templates, Pierre Dehornoy~\cite{Deh1}
computed linking numbers of periodic orbits for families of
hyperbolic orbifolds. He subsequently proved~\cite{Deh2} that
among closed orientable hyperbolic $2$-orbifolds the geodesic
flow is left-handed precisely for spheres with three cone points.
Here one must pay attention to orientations. Reversing the
orientation of the ambient three-manifold reverses linking numbers.

For positively curved two-spheres, it was proved in~\cite[Theorem~1.2]{FH} that the conclusion of Corollary~\ref{cor:sphere} holds under the assumption $K_{\min}/K_{\max}>\delta_*$ for an explicit $\delta_*<0.7225$. The question of the optimal pinching constant was also raised there. Dehornoy and Rechtman~\cite[Theorem~1.1]{DRs} settled the pinching question for spheres of revolution in $\R^3$ with the induced metric. They proved left-handedness of the geodesic flow on the unit tangent bundle if $K_{\min}/K_{\max}>1/4$ and constructed counterexamples for every pinching ratio in $(0,1/4]$. Their orientation of the unit tangent bundle is opposite to the contact orientation used here~\cite[Remark~3.2]{DRs}. Thus their negative linking numbers correspond to positive linking numbers in our convention. Their proof uses Clairaut's first integral to reduce the linking problem to linking with the two oriented lifts of the equator. Corollary~\ref{cor:sphere} concerns the lifted flow on the double cover $S^3$ and requires no symmetry of the metric. In our argument the pinching assumption enters through the dynamical convexity theorem of Harris and Paternain~\cite[Corollary~6.1]{HP}. The angular estimate~\eqref{eq:growth} follows from the Jacobi equation.

The sufficient condition of~\cite[Theorem~1.13]{FH} is $\kappa(\gamma)>2\pi$. The number
$\kappa(\gamma)$ compares linearized rotation to linking with a
Hopf orbit $\gamma$. Condition~\eqref{eq:growth} compares it to
elapsed time. The distinction already matters on strictly convex
energy levels.

\begin{theorem}\label{thm:kappa}
There is a smooth strictly convex energy level in $\R^4$ for which $\kappa(\gamma)<2\pi$ for every binding $\gamma$ of a disk-like global surface of section. This property persists under sufficiently small $C^2$ perturbations of the level.
\end{theorem}

\smallskip
\noindent\emph{A conjecture of \'Etienne Ghys.}
Consider the planar circular restricted three-body problem. Take the masses of the primaries to be $1-\mu$ and $\mu$ and normalize their mutual distance and angular speed to one. For $0<\mu<1$ denote by $E_c(\mu)$ the energy of the collinear equilibrium between the primaries. 
For every $E<E_c(\mu)$ the Hill region has two bounded components, one about each primary. Over either component the energy surface, after regularization of collisions, is diffeomorphic to $\R P^3$. We consider the lift of the flow to its double cover $S^3$. We use Levi--Civita coordinates to describe this cover.

\'Etienne Ghys conjectured that these flows are right-handed.
The conjecture is recorded in Marie Lhuissier's doctoral
thesis~\cite[pp.~x--xi, Conjecture~0.0.3]{Lhu} and was presented
by Ghys in his lecture at the centennial of the International
Mathematical Union in Strasbourg~\cite[slides~19 and~22]{GhysIMU}.

In Chapter~6 of her thesis Lhuissier describes the numerical
investigation she carried out with Bruno S\'evennec, based on an idea
of Pierre Dehornoy~\cite[p.~89]{Lhu}. For each choice of mass ratio
and subcritical energy in her experiments, Lhuissier closed up long
trajectory segments and computed the linking numbers of the resulting
curves in pairs. All the values she obtained were positive. We refer
to~\cite[\S6.2.4, p.~100, and Appendix~I]{Lhu} for her results
and to~\cite[slides~28--30]{GhysIMU} for Ghys' account of this work.

The terms \emph{left handed}
in~\cite[slides~9 and~13]{GhysIMU} and \emph{l\'evogyre}
in~\cite[Definition~0.0.1]{Lhu} refer to positive linking.
For this sign we use the terminology \emph{right-handed} of Ghys'
article~\cite[p.~53]{Ghys}. The following result answers Ghys'
conjecture in the invariant measure formulation of
Definition~\ref{def:rh}.

\begin{corollary}\label{cor:ghys}
For every $0<\mu<1$ and every $E<E_c(\mu)$, the regularized flow
over \emph{each} of the two bounded components of the Hill region
lifts to a right-handed flow on $S^3$.
\end{corollary}

Dynamical convexity of both regularized components was proved
for $\mu$ sufficiently close to $1/2$ in~\cite[Theorem~1.16]{LSeq},
for $\mu>0$ sufficiently small in~\cite[Theorem~1.1]{LSsmall}
and for every $0<\mu<1$ in~\cite[Theorem~1.1]{LS}.
To apply Theorem~\ref{thm:uniform} we
also have to prove~\eqref{eq:growth} along arbitrary trajectories.
For this we use estimates obtained in the proof of dynamical convexity.

The choice of regularizing coordinates is important here. On the
double cover described in Levi--Civita coordinates in~\cite[\S3]{LS},
strict convexity is established in different charts depending on
the primary, the mass ratio and the energy. These charts involve
elliptic coordinates, two polynomial changes of the base variables
in Levi--Civita coordinates, and also the Levi--Civita coordinates
themselves, see~\cite[Theorem~1.3 and \S\S5, 7, 8]{LS}.
In Subsection~\ref{subsec:ghys} we explain how the corresponding
estimates give~\eqref{eq:growth} on the same double cover, including
at collision. For a sufficiently heavy primary and energies close
to the first Lagrange value, the question of global strict convexity
is left open in~\cite[p.~3]{LS}. In this range we use the pointwise
inequality~\cite[(4.1), \S6]{LS}.
The exact derivative in that inequality can be absorbed by rotating
the frame. This gives a positive lower bound for the angular speed
on the whole regularized three-sphere.

\smallskip
\noindent\emph{Hill's lunar problem.}
We use the normalization of~\cite[\S3]{LSHill}, in which the
critical energy is $-9/2$. For $E<-9/2$ set
$h=12/|E|^{3/2}\in(0,8\sqrt2/9)$. Let $K$ be the regularized
Hamiltonian of~\cite[\S3]{LSHill} and let $\Phi$ be the symplectic
shear of~\cite[Proposition~2.6]{LSHill}. Since
$\widehat K=K\circ\Phi$ by~\cite[(2.1)]{LSHill}, it is $\Phi^{-1}$
that maps the bounded component of $K^{-1}(h)$ onto the bounded
component $M_h$ of $\widehat K^{-1}(h)$. Since $\Phi$ is symplectic,
$d(\Phi^{-1})X_K=X_{\widehat K}\circ\Phi^{-1}$. Thus, up to a
positive change of time, the lift of the regularized flow to the
double cover of the bounded component of Hill's energy level is
conjugate to the Hamiltonian flow of $\widehat K$ on $M_h$. In the
coordinates $(y,x)$ of~\cite[(2.1)]{LSHill} we take
$z_k=y_k+ix_k$, $k=1,2$, and put
$\lambda_h=\alpha_0|_{M_h}$.

\begin{corollary}\label{cor:hill}
For every $E<-9/2$ the regularized flow on the bounded component
in Hill's lunar problem lifts to a right-handed flow on $S^3$.
Moreover, there exists $a>0$ such that for every $0<h<8\sqrt2/9$
the Reeb flow of $\lambda_h$ satisfies~\eqref{eq:growth} with
this $a$, $b=0$ and the frame~\eqref{eq:normal-frame} on $M_h$.
\end{corollary}

\begin{proof}
By~\cite[Proposition~2.6 and \S5]{LSHill} each $M_h$ is strictly convex.
The first assertion follows from Theorem~\ref{thm:main} and
invariance under positive changes of time. For the second, observe
that the $M_h$ lie in the compact region bounded by the critical lobe.
The trace of $D^2\widehat K$ on tangent two-planes is bounded
below by a positive constant independent of $h$. Indeed, if $z_j\in M_{h_j}$, $z_j\to z$ and $T_{z_j}M_{h_j}\to H$,
then $D^2\widehat K(z)|_H$ is positive semidefinite by continuity.
At regular points it is positive definite by~\cite[\S5]{LSHill}.
At the origin and at the four saddle-centers the full Hessian is
nonsingular by~\cite[(2.1)]{LSHill}. Its restriction to a hyperplane
therefore has nullity at most one. Thus the trace is positive on
every two-plane in $H$, proving the bound by compactness.
By~\eqref{eq:hessian} the angular speed in Hamiltonian time is
such a trace. To pass to Reeb time we divide by
$\alpha_0(X_{\widehat K})$, which is positive on each $M_h$
and bounded above independently of $h$.
\end{proof}

\subsection{Sutured ECH and link Floer homology}\label{subsec:floer-outline}

The proof of Theorem~\ref{thm:periodic} is by induction. At each step we use linking information obtained in the preceding steps to prove fiberedness and compute the self-linking number of one more orbit. Suppose for the moment that the dynamically convex contact form $\lambda$ is nondegenerate. Fix an open book with binding $\gamma$ whose disk-like pages are $\partial$-strong positive global surfaces of section, as in Subsection~\ref{subsec:braids}. The degree of a periodic orbit $P\ne\gamma$ is the number of times it meets a page in one period, i.e.\ $d_\gamma(P)=\lk(P,\gamma)$. We order the simple orbits other than $\gamma$ by increasing degree and, within each degree, by increasing action.
A bound on the degree gives a bound on the period since the first return time is bounded. By nondegeneracy there are only finitely many such orbits of bounded degree.

At the step corresponding to $P$ we wish to prove that $P$ links
\emph{every} other periodic orbit positively. Set $p=d_\gamma(P)$.
By induction we already know that
\[
  0<\lk(Q,\gamma)<p\quad\Longrightarrow\quad \lk(Q,P)>0
\]
for every simple periodic orbit $Q\ne\gamma$. We use this information
to prove that $P$ is fibered and that $\slk(P)=2g(P)-1$. These two
conclusions will allow us to start a deformation of pseudoholomorphic
curves with positive end at $P$ and prove the required linking with
the remaining orbits.

Consider the two-component link $L=\gamma\cup P$. On the real
blow-up $M_L$ of $S^3$ along $L$ we have two integral cohomology
classes $x,y$ given on oriented loops $C$ in the interior by
\[
              x(C)=\lk(C,\gamma),\qquad y(C)=\lk(C,P).
\]
They are dual to the positive meridians $\mu_\gamma,\mu_P$.
In particular both classes are primitive.

\smallskip
\noindent\emph{Fibrations of the link exterior.}
For an integral class $a\in H^1(M_L;\Z)$, saying that $a$ is
\emph{fibered} means that there is a smooth fibration
$f:M_L\to\R/\Z$ such that
\[
                 a(C)=\deg(f\circ C)
                 \qquad\text{for every oriented loop }C.
\]
Let $ds$ be the standard $1$-form on $\R/\Z$ of integral one.
By the \emph{$1$-form defining the fibration} we mean
$\eta=f^*ds$. It is closed and represents $a$. At every point its
kernel is the tangent space to the fiber through that point.
The form $\eta$ is nowhere zero, and so is its pullback to
each boundary torus. The latter condition means that at each
boundary point the form is nonzero on some vector tangent to the
boundary.

Conversely, suppose that a smooth closed representative $\eta$ of
$a$ is nowhere zero both on $M_L$ and when pulled back to
$\partial M_L$. Fix $q_0\in M_L$. Since all periods
of $\eta$ are integers, the map
\[
           f(q)=\int_{q_0}^q\eta\pmod{\Z}
\]
is well defined and satisfies $f^*ds=\eta$. It is a submersion,
also when restricted to the boundary. Indeed, we can choose a
smooth vector field $V$ tangent to the boundary with $\eta(V)=1$.
Its flow moves the value of $f$ at unit speed and gives local
trivializations of $f$ since $M_L$ is compact. The fibers are
connected if $a$ is primitive, since in this case
$f_*:\pi_1(M_L)\to\Z$ is onto.

For instance, the page coordinate of the disk open book induces
a fibration $\Pi:M_L\to\R/\Z$ representing $x$. Its restriction
to the torus over $P$ is the projection to $P$ followed by the
covering of degree $p$ given by the page coordinate on $P$.
Each disk page meets $P$ in $p$ points, so the fibers of $\Pi$
are disks with $p$ holes. We seek a second fibration representing
$y$, hence of degree zero on $\mu_\gamma$ and degree one on $\mu_P$.

For $p=1$ the orbit $P$ is a closed one-strand braid and hence an
unknot of self-linking number $-1$. Assume $p\geq2$. We shall prove
that \emph{$y$ belongs to the same open fibered cone as $x$}.
Let us recall the meaning of this assertion. For an integral class
$a$ the Thurston seminorm $\|a\|_T$ is the minimum of
$\sum_j\max\{0,-\chi(S_j)\}$ over all properly embedded oriented
surfaces representing the Poincar\'e--Lefschetz dual of $a$, where
the $S_j$ are the connected components of the surface. It extends
by homogeneity and continuity to real classes.
By Thurston's theorem~\cite[p.~120, Theorem~5]{Th} the real classes
admitting a closed representative nonsingular both on $M_L$ and
on $\partial M_L$ form a union of open cones. Each such
\emph{fibered cone} consists of the positive multiples of the
points in the relative interior of a top-dimensional face of the
unit ball of $\|\cdot\|_T$. In particular, once we locate $y$ in
the cone containing $x$, its integrality gives the desired fibration.

Keeping the braid axis $\gamma$ as a component of $L$ thus gives
us both a class $x$ known to be fibered and a way of distinguishing
the orbits to which the induction hypothesis applies.

Why should information about orbits of degree strictly less
than $p$ suffice to locate $y$ in this cone? The integer $p$
occurs a second time, for a topological reason. The fiber of $x$
minimizes the Thurston seminorm~\cite[Theorem~3]{Th}, hence
$\|x\|_T=p-1$. By a theorem of Ozsv\'ath and Szab\'o the difference
between the largest and smallest first Alexander gradings supporting
nonzero link Floer homology of $L$ is $\|x\|_T+1=p$.

The role of sutured embedded contact homology (ECH) is to
interpret differences of the two Alexander gradings in terms of
the linking numbers with $\gamma$ and $P$. After a translation,
the first grading ranges from $0$ to $p$. The induction hypothesis
then gives a lower bound on the second grading in \emph{every
column except the last one}. Symmetry and the graded Euler
characteristic will determine the information we need in that
column.

We use coefficients in $\F_2$ for all Floer groups and in $\Z$
for the homology of the exterior.

\smallskip
\noindent\emph{The sutured manifold.}
On each boundary torus of $M_L$ take two disjoint meridians
oriented oppositely. Denote the union of these four sutures by
$\Gamma$. On removing small annular neighborhoods of the sutures
we are left on each torus with two annuli, one in the positive
region $R_+$ and one in the negative region $R_-$. This choice
serves two purposes. On the Heegaard Floer side it gives the
sutured manifold associated by Juh\'asz to the link $L$. On the
contact side we shall realize each of the two meridian classes by
a hyperbolic periodic orbit.

Let $\pi_L:M_L\to S^3$ be the blow-down map. The lifted Reeb
vector field is tangent to the boundary, where $\pi_L^*\lambda$ fails
to be contact. For an adapted contact form the Reeb vector field points
out of the manifold along $R_+$ and into it along $R_-$. Near the
sutures the form is $c\,dt+\beta$ in product coordinates
$[-1,0]\times\Gamma\times[-1,1]$, where $t$ is the last coordinate,
$c>0$ is constant and $\beta$ is pulled back from $[-1,0]\times
\Gamma$. The Reeb vector field there is $c^{-1}\partial_t$
\cite[Definitions~2.1 and~2.2]{CGH}. In Lemma~\ref{lem:meridians}
we construct such a nondegenerate form $\lambda_{\rm sut}$ by
modifying the boundary and $\pi_L^*\lambda$ only in arbitrarily
small prescribed collars.

There are two distinguished simple positive hyperbolic orbits
$h_\gamma,h_P$ representing $[\mu_\gamma],[\mu_P]$, respectively.
Every other simple orbit $C$ of the new form satisfies
\[
        x(C)>0,\qquad x(C)<p\ \Longrightarrow\ y(C)>0 .
\]
The second assertion needs proof even for orbits which only
briefly enter a collar. We first modify the form in two punctured
tubes, producing in each a band of invariant tori with irrational
linear flow. For this intermediate form $\widehat\lambda$, on the
exterior side of the bands, we bound the period of every orbit
with $x(C)<p$ independently of the size of the modification.
A bound on the logarithmic radial speed then confines any such
orbit meeting the modified region to a fixed tube. In a Seifert
framing its longitudinal winding $n$ is positive. In the tube about
$P$ this gives $x(C)=pn$, which is impossible. In the tube about
$\gamma$ it gives $y(C)=pn>0$. An orbit missing the modified region
is covered by the induction hypothesis if $x(C)<p$. On the inner
side of each band we arrange the winding inequalities directly.
The bands are kept fixed in the final perturbation to achieve
nondegeneracy. On the compact exterior the two linking inequalities
persist by compactness of periodic orbits of bounded period.

\smallskip
\noindent\emph{Connecting the sutures.}
For $K\in\{\gamma,P\}$ denote the two meridional sutures on
$T_K$ by $\Gamma_{K,1},\Gamma_{K,2}$. Attach a contact $1$-handle
with one foot at a point of $\Gamma_{K,1}$ and the other at a
point of $\Gamma_{K,2}$. To see the new suture, delete a small
open arc about each of these points and join the two remaining
arcs by the two free sides of the attaching band. This gives a
single circle $\widehat\Gamma_K$. After these two attachments
the suture is $\widehat\Gamma_\gamma\sqcup\widehat\Gamma_P$.
Attach a third contact $1$-handle, with one foot on each of these
two circles. The same operation gives one circle $\Gamma'$.

Write $(M'_L,\Gamma',\lambda'_{\rm sut})$ for the sutured contact
manifold so obtained and $\iota:M_L\hookrightarrow M'_L$ for the
inclusion. By~\cite[Theorem~2.6]{KS} the contact form extends
over the handles without introducing periodic orbits. Moreover
$\iota_*$ is injective on first homology, since we have only
attached $1$-handles.

\smallskip
\noindent\emph{The completion and the sutured ECH complex.}
The manifold $M'_L$ is compact with boundary and corners. We
recall the construction of its completion $(M'_L)^*$ following
Colin, Ghiggini, Honda and Hutchings~\cite[\S2.4]{CGHH}.
Write $R'_\pm=R_\pm(\Gamma')$, $\beta_\pm=\lambda'_{\rm sut}|_{R'_\pm}$
and $\beta_0=\lambda'_{\rm sut}|_{\Gamma'}$. In product coordinates
$(u,t,z)$ near the suture the form is $C\,dt+e^u\beta_0$, with
$C>0$, $-1\leq u\leq0$, $-1\leq t\leq1$ and $z\in\Gamma'$. Here
$\Gamma'$ is given by $u=t=0$. First attach
\[
     [1,\infty)\times R'_+,\qquad (-\infty,-1]\times R'_-
\]
along $t=1$ and $t=-1$, respectively, extending the form by
$C\,dt+\beta_\pm$ on the corresponding end. The boundary is now
$\{0\}\times\R_t\times\Gamma'$. Attach
$[0,\infty)_u\times\R_t\times\Gamma'$ along it, extending the
form by $C\,dt+e^u\beta_0$. Denote the extended form on the
manifold without boundary $(M'_L)^*$ by $\lambda^*$.

The Reeb vector field on the added pieces is $C^{-1}\partial_t$.
A trajectory meeting the upper end escapes in forward time and
one meeting the lower end escapes in backward time. On $u>0$ it
stays at constant $u$ and $t$ increases at constant speed.
Consequently all periodic orbits of $\lambda^*$ are contained in
$\Int M_L$. The generators of the sutured ECH complex are the
orbit sets
\[
\alpha=\{(\gamma_k,m_k)\}_{k=1}^N,\qquad N\geq0.
\]
Here the $\gamma_k$ are distinct simple periodic orbits of
$\lambda_{\rm sut}$ in $\Int M_L$ and $m_k\in\Z_{>0}$, with
$m_k=1$ whenever $\gamma_k$ is hyperbolic. The case $N=0$ gives
the empty set. Write $h$ for the orbit set $\{(h,1)\}$.
For every $(i,j)\in\Z^2$ put $a_{i,j}=i[\mu_\gamma]+j[\mu_P]$.
The bidegree of $\alpha$ is the unique pair $(i,j)$ such that
\[
   [\alpha]:=\sum_{k=1}^N m_k[\gamma_k]=a_{i,j},
   \qquad
   (i,j)=\sum_{k=1}^N m_k\big(x(\gamma_k),y(\gamma_k)\big).
\]

Fix a generic almost complex structure $J$ on
$\R_s\times(M'_L)^*$ tailored to the completed contact form
$\lambda^*$ in the sense of~\cite[\S3.1]{CGHH}. Given two orbit
sets $\alpha^+,\alpha^-$, the coefficient of $\alpha^-$ in
$\partial\alpha^+$ is the count modulo two of $J$-holomorphic
currents of ECH index one in the symplectization
\[
            \big(\R_s\times(M'_L)^*,\,d(e^s\lambda^*)\big)
\]
from $\alpha^+$ to $\alpha^-$, modulo translation in $s$
\cite[\S2.3]{CGH}. The curves have finite energy and punctured
domains without boundary. Their positive and negative ends are asymptotic to
covers of the orbits in $\alpha^+$ and $\alpha^-$, respectively,
with the prescribed total multiplicities. For fixed $\alpha^\pm$
there is a compact subset of $(M'_L)^*$ containing the projections
of all currents in this count~\cite[Proposition~5.20]{CGHH}.

Projecting such a current to $(M'_L)^*$ and adjoining its
asymptotic orbits gives a two-chain whose boundary is the
difference of the weighted cycles. The completion retracts onto
$M'_L$ by first collapsing the side to $u=0$ and then the
two ends to $t=\pm1$. Hence
\[
       \iota_*[\alpha^+]=\iota_*[\alpha^-]\quad
                          \text{in }H_1(M'_L;\Z).
\]
By injectivity of $\iota_*$ the differential preserves both
linking numbers.

Denote by $r(i,j)$ the dimension of the homology of the subcomplex
in bidegree $(i,j)$. All generators have $i\geq0$. We claim that
the following lists are exhaustive.
\[
\begin{array}{c|cc}
 \text{condition} & \text{orbit sets} & \text{bidegrees}\\ \hline
 i=0 & \emptyset,\ h_P & (0,0),\ (0,1)\\
 0<i<p,\ j\leq0 & h_\gamma & (1,0)
\end{array}
\]
Indeed, $h_P$ is the only simple orbit with first coordinate zero.
If $i<p$, each $\gamma_k$ satisfies $x(\gamma_k)<p$, so every
constituent other than $h_\gamma$ contributes strictly positively
to $j$. Each of $h_\gamma,h_P$ can occur at most once by
hyperbolicity. This last restriction is essential. For instance,
it excludes all the multiples of $h_P$ which would otherwise
occur in the first column.

Each of the three nonzero chain groups in the table is
one-dimensional. An endomorphism of such a space whose square is
zero vanishes. Consequently
\[
                 r(0,0)=r(0,1)=r(1,0)=1,
\]
and all other ranks in the indicated regions vanish. Already in
bidegree $(1,1)$ the same argument would fail. The orbit set
$\{(h_\gamma,1),(h_P,1)\}$ has this bidegree and our inequalities
do not exclude a simple orbit of the same bidegree.

\smallskip
\noindent\emph{The comparison theorem.}
The generators $h_\gamma$ and $h_P$ have the same total linking
number with $L$. We need to keep track of the two linking numbers
separately when passing to sutured Heegaard Floer homology (SFH).

Let $\xi'=\ker\lambda'_{\rm sut}$.
For a diffeomorphism $\psi:R'_+\to R'_-$ agreeing with the
suture identification near the boundary, set
\[
   K_\psi=\im(j_-\psi_*-j_+),\qquad
   j_\pm:H_1(R'_\pm;\Z)\longrightarrow H_1(M'_L;\Z),
\]
where $j_\pm$ are induced by inclusion. Gluing by $\psi$ identifies
a cycle in $R'_+$ with its image in $R'_-$. This accounts for the
subgroup $K_\psi$ in the theorem of Colin, Ghiggini and
Honda~\cite[Theorem~5.1]{CGH}. For every coset $B$ of $K_\psi$ in
$H_1(M'_L;\Z)$ their theorem gives
\[
 \bigoplus_{c\in B}\operatorname{ECH}(M'_L,\Gamma',\xi',c)
 \simeq
 \bigoplus_{c\in B}
 \operatorname{SFH}(-M'_L,-\Gamma',\mathfrak s_{\xi'}+\PD(c)).
\]
Here $\PD$ denotes Poincar\'e--Lefschetz duality and
$\mathfrak s_{\xi'}$ is the relative $\operatorname{Spin}^c$
structure determined by $\xi'$. Recall that SFH splits according
to relative $\operatorname{Spin}^c$ structures. These are represented
by nowhere vanishing vector fields with prescribed boundary values.
Two such vector fields represent the same structure if they are homotopic
through such vector fields relative to the boundary outside an open ball
in the interior. These structures form an affine space over
$H^2(M'_L,\partial M'_L;\Z)$, see~\cite[\S4]{Ju}. Thus, setting
\[
     V_c=\operatorname{SFH}(-M'_L,-\Gamma',
                         \mathfrak s_{\xi'}+\PD(c)),
\]
we have
\[
     \operatorname{SFH}(-M'_L,-\Gamma')
          =\bigoplus_{c\in H_1(M'_L;\Z)} V_c .
\]
This splitting is independent of $\psi$. The point of the choice
of $\psi$ below is to identify \emph{each} $V_c$ with the ECH
group in class $c$.

We choose $\psi$ so that $K_\psi=0$. Indeed, on each side the
first two handles turn the two annuli into once-punctured tori
and the last handle joins them by a band. Each $R'_\pm$ has genus
two and one boundary component. The two meridians and two curves
crossing the first and second bands once, respectively, give a
basis of its first homology. Counting signed passages through
the handles shows that $j_+$ and $j_-$ map isomorphically onto
the same subgroup, the kernel of the count through the last
handle. As explained in Subsection~\ref{subsec:two-gradings},
$j_-^{-1}j_+$ preserves intersection numbers and can therefore be
realized by such a $\psi$.

Thus each coset consists of a single class. Setting
$\mathfrak s_{i,j}=\mathfrak s_{\xi'}+\PD(\iota_*a_{i,j})$, we get
\[
 r(i,j)=\dim_{\F_2} V_{\iota_*a_{i,j}},\qquad
 \mathfrak s_{i,j}-\mathfrak s_{i',j'}
       =\PD\big(\iota_*a_{i-i',j-j'}\big).
\]
Every nonzero SFH summand occurs in this list, since every ECH
generator has class in $\im\iota_*$. Thus we know the differences
of the gradings without computing $\mathfrak s_{\xi'}$.

\smallskip
\noindent\emph{The two Alexander gradings.}
We recall how the same two differences arise in link Floer homology.
Choose an admissible Heegaard diagram for $L$ on a closed surface
$\Sigma$ of genus $g$, with a pair of basepoints $w_K,z_K$ for
each $K\in\{\gamma,P\}$. There are $g+1$ attaching circles in
each of the two families $\boldsymbol\alpha,\boldsymbol\beta$.
Cutting $\Sigma$ along either family gives two components, each
containing one $w$-basepoint and one $z$-basepoint.
A generator $\mathbf a$ of $\widehat{\operatorname{CFL}}(L)$ is
a set of $g+1$ intersection points containing exactly one point
on each $\alpha$-circle and on each $\beta$-circle. Equivalently,
it is an intersection point of the two product tori in
$\operatorname{Sym}^{g+1}(\Sigma)$.

For $K\in\{\gamma,P\}$ write $A_K$ for the Alexander grading
associated to $K$. Any two generators $\mathbf a,\mathbf b$ can be
joined by a Whitney disk in the diagram on the closed surface
$\Sigma$, as we explain in Subsection~\ref{subsec:two-gradings}.
If $\mathcal D$ is the domain of such a disk from $\mathbf a$ to
$\mathbf b$, then
\[
 A_K(\mathbf a)-A_K(\mathbf b)
       =n_{z_K}(\mathcal D)-n_{w_K}(\mathcal D),
\]
where $n_q$ is the coefficient of the region containing $q$ in
the two-chain $\mathcal D$ on $\Sigma$. The differential counts
holomorphic Whitney disks of Maslov index one with all four
multiplicities zero, so it preserves each $A_K$
\cite[Equations~(2)--(3)]{OS}. This also explains the choice of
meridional sutures. Deleting small open disks about the four
basepoints gives a diagram for $(M_L,\Gamma)$. The condition on
the four multiplicities becomes the requirement that the domains
counted by the differential avoid the boundary. Thus
$\operatorname{SFH}(M_L,\Gamma)\simeq
\widehat{\operatorname{HFL}}(L)$~\cite[Proposition~9.2]{Ju}.

To compare the gradings, join the points of $\mathbf b$ to those
of $\mathbf a$ along the $\alpha$-circles and return along the
$\beta$-circles. Denote the resulting cycle by
$\epsilon(\mathbf a,\mathbf b)$. Its class in $M_L$ is independent
of the arcs chosen since every attaching circle bounds a compressing
disk. By~\cite[Definition~4.6 and Lemma~4.7]{Ju} the relative
$\operatorname{Spin}^c$ structures of these generators satisfy
\[
     \mathfrak s(\mathbf a)-\mathfrak s(\mathbf b)
          =\PD[\epsilon(\mathbf a,\mathbf b)].
\]
On the other hand, take the boundary of $\mathcal D$ after deleting
the four disks. The circles about $z_K,w_K$ give opposite meridians
of $K$, with coefficients $n_{z_K}(\mathcal D),n_{w_K}(\mathcal D)$.
Thus for a fixed sign $\sigma\in\{1,-1\}$,
\[
 [\epsilon(\mathbf a,\mathbf b)]
    =\sigma\sum_{K\in\{\gamma,P\}}
       \big(A_K(\mathbf a)-A_K(\mathbf b)\big)[\mu_K].
\]

We now relate $V_c$ to the Floer homology of the original
link exterior. Cutting along the cocore disks of the three handles
in reverse order recovers $(-M_L,-\Gamma)$ from $(-M'_L,-\Gamma')$.
Each cut is a product disk decomposition. In an adapted diagram
the cutting arcs miss the attaching circles. The generators and
the differential are unchanged~\cite[Lemma~9.13]{Ju}.
Furthermore $\epsilon(\mathbf a,\mathbf b)$ can be drawn on the
cut surface. Its class in $M'_L$ is therefore the image under
$\iota_*$ of its class in $M_L$.

Reversing the orientations of both the manifold and the sutures
reverses the orientation of the Heegaard surface and keeps the
two families of attaching circles in the same order. Corresponding
generators have relative $\operatorname{Spin}^c$ structures
represented by the same vector field. The differential is
transposed~\cite[Proposition~2.14]{FJR}. Writing
$U^\vee=\operatorname{Hom}_{\F_2}(U,\F_2)$, we obtain
\[
 \begin{aligned}
   \bigoplus_c V_c
      &=\operatorname{SFH}(-M'_L,-\Gamma')
        \simeq\operatorname{SFH}(-M_L,-\Gamma)\\
      &\simeq\operatorname{SFH}(M_L,\Gamma)^\vee
        \simeq\widehat{\operatorname{HFL}}(L)^\vee .
 \end{aligned}
\]
For example, $\dim_{\F_2}V_0=r(0,0)=1$, whereas
$\dim_{\F_2}\operatorname{SFH}(M_L,\Gamma)\geq3$ by the three
bidegrees computed above. To locate an individual $V_c$ in the
last group we use the calculation of differences.

In the meridian basis the Alexander gradings take values in the
affine lattice
\[
  \mathbb H(L)=(p/2,p/2)+\Z^2,
\]
since $2A_K+\lk(K,L\setminus K)$ is even for either component
\cite[p.~1]{OS}. For $A=(A_\gamma,A_P)\in\mathbb H(L)$ put
\[
      h(A)=\sum_{d\in\Z}\dim_{\F_2}
                  \widehat{\operatorname{HFL}}_d(L,A),
\]
where $d$ is the Maslov grading. Take as reference the nonzero
summand indexed by $\mathfrak s_{0,0}$ and denote its Alexander
grading by $A_*$. Comparing the two formulas for differences of
relative $\operatorname{Spin}^c$ structures and using injectivity
of $\iota_*$ gives
\[
          r(i,j)=h\big(A_*+\delta(i,j)\big)
          \quad\text{for a fixed }\delta\in\{1,-1\}.
\]
By the symmetry $h(A)=h(-A)$ of~\cite[Equation~(4)]{OS}, we can
take $A_0=\delta A_*$ and obtain
\[
              r(i,j)=h\big(A_0+(i,j)\big)
              \qquad\text{for every }(i,j)\in\Z^2 .
\]
In particular, the empty set and the two hyperbolic meridians
give rank one at $A_0$, $A_0+(1,0)$ and $A_0+(0,1)$. This is a
comparison of homology groups. We do not need to associate a
Heegaard Floer generator to an orbit set or to identify the Maslov
grading under the comparison.

\smallskip
\noindent\emph{The last column.}
Put $\mathcal S=\{(i,j)\in\Z^2\mid r(i,j)\ne0\}$. This set is
finite since the Heegaard diagram has finitely many generators.
Its translate $A_0+\mathcal S$ is symmetric about the origin.
For any $u,v\in\R$ the width
\[
  \mathcal W(u,v)=\max_{\mathcal S}(ui+vj)-\min_{\mathcal S}(ui+vj)
\]
is unchanged by translation. Computing it on $A_0+\mathcal S$
and using symmetry, we obtain
\[
  \mathcal W(u,v)
   =2\max_{h(A)\ne0}|uA_\gamma+vA_P|
   =\|ux+vy\|_T+|u|+|v|.
\]
The second equality is the theorem of Ozsv\'ath and
Szab\'o~\cite[Theorem~1.1]{OS}, which applies since
$\lk(P,\gamma)>0$. The last two terms are the absolute values
of $ux+vy$ on the two meridians.

In particular $\mathcal W(1,0)=(p-1)+1=p$. The least first
coordinate is zero, so the greatest is $p$. Reflecting the column
$i=0$ about the center of symmetry of $\mathcal S$ we find that
the column $i=p$ consists of two points $(p,b),(p,b+1)$, each of
rank one, for some $b\in\Z$. In fact the center is
$-A_0=(p/2,(b+1)/2)$. By our computation of sutured ECH, a point
with $j<0$ could only occur in this last column.

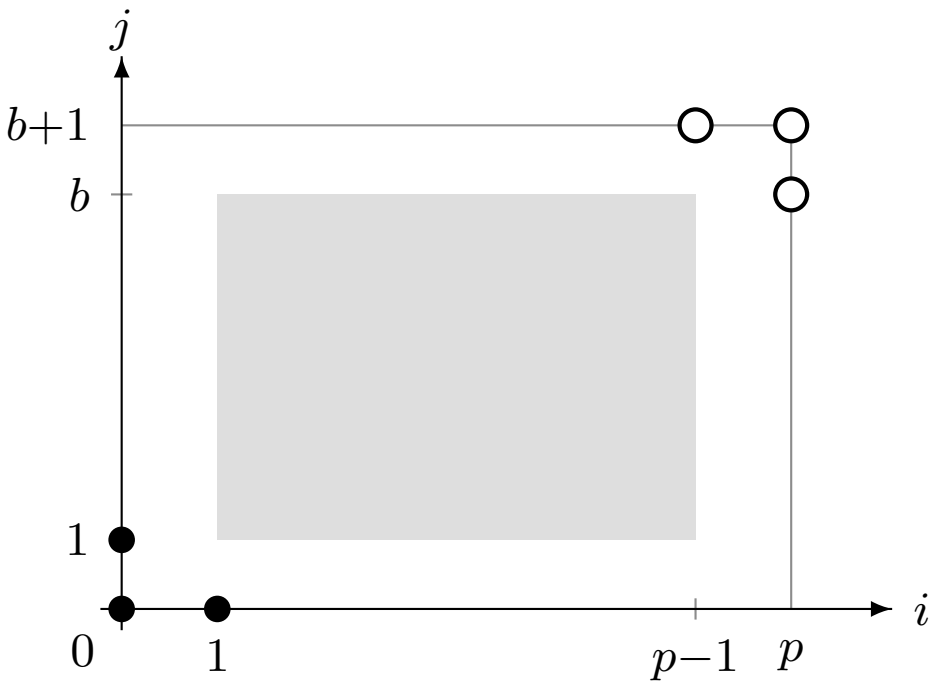
\begin{figure}[htbp]
\centering
\begin{minipage}[c]{.45\linewidth}
\centering
\setlength{\unitlength}{1pt}
\begin{picture}(182,128)(-26,-15)
\small
\put(18,13){\color{black!13}\rule{90pt}{65pt}}
{\color{black!45}
\put(0,91){\line(1,0){126}}
\put(126,0){\line(0,1){91}}
\put(108,-2){\line(0,1){4}}
\put(-2,78){\line(1,0){4}}
}
\put(-4,0){\vector(1,0){149}}
\put(149,0){\makebox(0,0)[l]{$i$}}
\put(0,-4){\vector(0,1){108}}
\put(0,109){\makebox(0,0){$j$}}
\put(0,0){\circle*{5}}
\put(0,13){\circle*{5}}
\put(18,0){\circle*{5}}
\put(126,78){\color{white}\circle*{6}}
\put(126,91){\color{white}\circle*{6}}
\put(108,91){\color{white}\circle*{6}}
\thicklines
\put(126,78){\circle{6}}
\put(126,91){\circle{6}}
\put(108,91){\circle{6}}
\put(-5,-5){\makebox(0,0)[tr]{$0$}}
\put(18,-6){\makebox(0,0)[t]{$1$}}
\put(108,-6){\makebox(0,0)[t]{$p{-}1$}}
\put(126,-6){\makebox(0,0)[t]{$p$}}
\put(-6,13){\makebox(0,0)[r]{$1$}}
\put(-6,78){\makebox(0,0)[r]{$b$}}
\put(-6,91){\makebox(0,0)[r]{$b{+}1$}}
\end{picture}
\end{minipage}\hfill
\begin{minipage}[c]{.52\linewidth}
\caption{The support of link Floer homology for $p>2$ and $b>1$.
The three filled points come from $\emptyset,h_\gamma,h_P$.
The open circles are their images under central symmetry. All
six groups have rank one. Any other point lies in the shaded
rectangle $[1,p-1]\times[1,b]$.}
\label{fig:floer-support}
\end{minipage}
\end{figure}

To determine the sign of $b$ we use the graded Euler characteristic.
In the translated gradings its Laurent polynomial is
\[
 \begin{split}
   E(X,Y)&=\sum_{i,j,d}(-1)^d\dim_{\F_2}
       \widehat{\operatorname{HFL}}_d\big(L,A_0+(i,j)\big)\,X^iY^j\\
         &\doteq (1-X)(1-Y)\Delta_L(X,Y),
 \end{split}
\]
where $\doteq$ denotes equality up to a signed monomial
\cite[Equation~(1)]{OS}. The variables $X,Y$ correspond to
$\mu_\gamma,\mu_P$, respectively. Since $E(1,Y)=0$, reduction
modulo two gives
\[
           0\equiv [Y^j]E(1,Y)\equiv\sum_i r(i,j)\pmod 2
           \qquad\text{for every }j\in\Z .
\]
Here $[Y^j]$ denotes the coefficient of $Y^j$. If $b<0$, row $b$
would contain just the rank-one group at $(p,b)$. If $b=0$, row
zero would contain exactly three rank-one groups, at $(0,0)$,
$(1,0)$ and $(p,0)$. Thus $b>0$. We know the entire bottom row,
and reflection gives the top row as well, see
Figure~\ref{fig:floer-support}. In particular we have determined
both extremal rows and both extremal columns without any hypothesis on
$y(C)$ for orbits with $x(C)\geq p$.

\smallskip
\noindent\emph{The fiber and the writhe.}
For $u,v\geq0$ the two extrema are attained at $(0,0)$ and $(p,b+1)$.
It follows that
\[
                    \|ux+vy\|_T=(p-1)u+bv .
\]
Linearity in the closed quadrant alone would allow $y$ to lie
on the boundary of a fibered cone. It is here that we use the
second point in each extremal row and column to extend the equality
to an \emph{open neighborhood} of the segment joining $x$ to $y$.
For instance, if $v>0$ and $-v/p<u<0$, consecutive rows are
strictly ordered by $ui+vj$. Hence
the minimum moves to $(1,0)$ and the maximum to $(p-1,b+1)$.
Consequently
\[
 \mathcal W(u,v)=(p-2)u+(b+1)v,\qquad
 \mathcal W(u,v)-|u|-|v|=(p-1)u+bv .
\]
The change of slope of the width is exactly compensated by that
of $|u|$. The two extremal columns give the same
conclusion for $u>0$ and $-u/(b+1)<v<0$. Thus $x$ and $y$ lie in
the interior of the cone over the same face. Since $x$ is fibered, Thurston's
fibered face theorem~\cite[Theorem~5]{Th} implies that $y$ is fibered.

On the meridian and Seifert longitude of $\gamma$ the class $y$
takes the values $0$ and $p$, respectively. A fiber of $y$ thus
meets the boundary torus over $\gamma$ in $p$ meridians.
Capping them gives a fiber surface for $P$, so that
\[
                        b=\|y\|_T=2g(P)-1+p .
\]
We can read the same integer $b$ from the Alexander polynomial.
In general a nonzero Floer group can have zero Euler characteristic.
Here the four groups in the two extremal columns have rank one,
so each contributes to $E(X,Y)$. If $\beta$
is the braid representing $P$ about $\gamma$, Morton's
formula~\cite[Theorem~1]{Mor} expresses $\Delta_L$ as
$\det(I-XM_\beta(Y))$ up to a unit, where $M_\beta$ is the
reduced Burau matrix. Its determinant is $(-Y)^{w(\beta)}$,
where $w(\beta)$ is the writhe. Thus the constant and leading
coefficients in $X$ of the determinant are $1$ and
$\pm Y^{w(\beta)}$. Multiplication by $(1-X)(1-Y)$ gives the
identity
\[
           [X^p]E(X,Y)=\pm Y^{w(\beta)}[X^0]E(X,Y).
\]
The least $Y$-exponents on the left and in $[X^0]E(X,Y)$ are
$b$ and $0$, respectively. Hence $w(\beta)=b$ and the braid
formula~\eqref{eq:bennequin} gives
$\slk(P)=w(\beta)-p=2g(P)-1$.

For example, consider the closure of the two-strand braid with
a single positive crossing together with its axis. Here $p=2$
and we can take
\[
 E(X,Y)=(1-X)(1-Y)(1+XY)
      =1-Y+X(-1+2Y-Y^2)+X^2(-Y+Y^2).
\]
The two extremal columns give $b=1$. At $(1,1)$, the bidegree
left undecided in our count of orbit sets, the Euler characteristic
is $\pm2$. Thus the rank is at least two, although the coefficient
of $XY$ vanishes modulo two.

\subsection{From a fiber surface to positive linking}

At this stage we know that $P$ is fibered and realizes the Bennequin
bound. We still have to prove that $P$ links the orbits of degree
at least $p$ positively. In particular we cannot assume that the
pages with binding $P$ are transverse to the given Reeb flow.
By Etnyre and Van Horn-Morris~\cite[Corollary~1.2 and Theorem~1.6]{EVHM}
we may take $P$ to be the binding of an open book supporting
$\ker\lambda$. A page for a suitable supporting form $f\lambda$
gives, by a graph construction in the symplectization, an embedded
symplectic surface in the star-shaped filling of $\lambda$, cylindrical
near $P$. This is the conclusion of Proposition~\ref{prop:surface}.

Fix a simple orbit $Q\ne P,\gamma$ which does not precede $P$ in
the ordering above, and fix $z\in Q$. Starting from this surface,
Proposition~\ref{prop:continuation} gives a pseudoholomorphic curve
in the symplectization with one positive puncture asymptotic to $P$.
If it has no negative punctures it passes through $(0,z)$, hence
intersects $\R\times Q$ positively. Otherwise the intersection
estimate with $\R\times\gamma$ and the action inequality imply that
each negative end is asymptotic to a cover of $\gamma$ or of a
predecessor of $P$. Each of these orbits links $Q$ positively by
the choice of $\gamma$ or by induction. Positivity of intersections
with $\R\times Q$ gives $\lk(P,Q)>0$ in either case. In the
continuation argument with a moving point constraint we have to
consider singular limits and allow the genus to drop.

Sections~\ref{sec:surface} and~\ref{sec:continuation} contain these
two arguments. The induction and passage to degenerate forms are
carried out in Section~\ref{sec:induction}. In Section~\ref{sec:sections}
we follow the orbit of a recurrent point through a finite collection
of projected curves. This provides the strict intersection inequality
for invariant measures which is needed for
Theorem~\ref{thm:sections}.

There is a different difficulty when neither measure is periodic. Even if both could be approximated by periodic orbits, a linking number equal to one divided by the product of two large periods would give very little information. In Section~\ref{sec:boxes} we close two first return arcs at a time, modifying the contact form in a long flow box. A bounded amount of negative twisting makes the comparison of linking numbers go in the desired direction. Estimate~\eqref{eq:growth} ensures that the modified form remains dynamically convex. This is one reason for proving Theorem~\ref{thm:periodic} for dynamically convex forms even when our original energy level is strictly convex.

In Section~\ref{sec:convex} we verify~\eqref{eq:growth} for convex hypersurfaces, pinched geodesic flows and the regularized flows of Corollary~\ref{cor:ghys}. The construction in Section~\ref{sec:kappa} explains why the choice of a more favorable disk binding cannot in general bring a strictly convex energy level within the scope of the numerical criterion of~\cite{FH}. The general question of~\cite{HSS1} remains open without the additional control on the linearized flow.

\medskip

\noindent \textbf{AI use declaration.} AI tools were used to explore and develop parts of the argument for positive linking of periodic orbits under dynamical convexity, to check mathematical details, and to assist in the preparation and revision of the manuscript. Selected calculations were also formalized in Lean. The authors take full responsibility for the mathematical content of this paper. This work was supported in part by a grant of access to OpenAI models through the ChatGPT for Academic Researchers program. The authors are grateful to Helmut Hofer for generously making this access available through his workspace at the Institute for Advanced Study.


\section{Preliminaries}\label{sec:prelim}

\subsection{Periodic orbits and transverse rotation}

A contact form $\lambda$ on a three-manifold $M$ determines its
Reeb vector field $X=X_\lambda$ by $\lambda(X)=1$ and
$\iota_X d\lambda=0$. We denote its flow by $\phi^t$. One can
work interchangeably with the symplectic plane bundles $(\xi,d\lambda)$ and $(N_X=TM/\R X,d\lambda)$. The latter will be useful at times.

We write $P=(x,T)$ for a periodic orbit, where $\dot x=X(x)$ and
$x(t+T)=x(t)$. Its action is $\A(P)=\int_P\lambda=T$. The orbit
is simple if $T$ is the least positive period. We use the same
letter for a simple orbit and its image, oriented by $X$. Unless
a covering multiplicity is specified, orbits considered as knots
are simple. Two orbits are distinct if their images are disjoint.
The $m$-fold cover of $P$ is denoted by $P^m$.

Suppose $M=S^3$. All global symplectic frames of $\xi$ are homotopic. Compute the path of symplectic $2\times 2$ matrices $\varphi(t)$ associated with $d\phi^t|_\xi$ along $P=(x,T)$ in such a frame. For any $u \in \R^2$, $u\neq 0$, denote by $\theta(t,u)$ a lift of the argument of $\varphi(t)u$. Set
\[
\rho(P)=\lim_{t\to\infty}\frac{T\theta(t,u)}{2\pi t}.
\]
This is independent of $u$. In particular $\rho(P^m)=m\rho(P)$.

We follow the Conley--Zehnder index conventions of~\cite{HWZ}.
For a nondegenerate endpoint the index is $2\rho$ when $\rho$ is
an integer and $2\lfloor\rho\rfloor+1$ otherwise. We write
$\CZ^-$ for the lower semicontinuous extension, and simply $\CZ$
in the nondegenerate case. In these conventions
\[
                  \CZ^-(P)\ge3\quad\Longleftrightarrow\quad
                  \rho(P)>1 .
\]
Indeed an endpoint with eigenvalue one has integral rotation,
and the lower extension at such a path has value $2\rho-1$ or
$2\rho$ according to the endpoint and the side of degeneracy.
A contact form is nondegenerate if the linearized return map
has no eigenvalue one at any periodic orbit, including all covers.

Let $P$ be simple. A Seifert frame of $N_X|_P$ is a positively
oriented frame in which a small push-off in a constant nonzero
direction has linking number zero with $P$. Choose a Seifert
surface $S$ for $P$ and a nowhere vanishing section of $\xi|_S$.
The self-linking number $\slk(P)$ is the linking number of $P$
with a small push-off in the direction of this section along $P$.
We may take the section to be the restriction of the first vector
of a global symplectic frame of $\xi$. Its projection to $N_X|_P$
winds $\slk(P)$ times in a Seifert frame. Hence the rotation number
$\rho_S(P)$ in a Seifert frame is
\begin{equation}\label{eq:rotation}
\rho_S(P) = \rho(P)+\slk(P).
\end{equation}

\subsection{Right-handed flows}\label{subsec:rh}

We recall the definition in~\cite[Section~2.2]{FH}. Let $X$ be a
nonsingular vector field on an oriented homology three-sphere, with
flow $\phi^t$. Let $p,q$ be recurrent points on distinct trajectories.
Fix a Riemannian metric for which pieces of trajectories of $X$ in
neighborhoods of $p$ and $q$ are geodesic arcs up to reparametrization.
Such a metric can be chosen by taking Euclidean metrics in disjoint
flow boxes about $p$ and $q$. For a Reeb vector field $X=X_\lambda$
a metric $g$ satisfying $g(X,\cdot)=\lambda$ works simultaneously
for all pairs of points, see Subsection~\ref{subsec:recurrent-closures}.

Let $\mathcal S(p,q)$ consist of all pairs of sequences
$T_j,S_j\to+\infty$ with $\phi^{T_j}(p)\to p$ and $\phi^{S_j}(q)\to q$.
For all sufficiently large $j$ let $\gamma_j,\delta_j$ be the unique
shortest geodesic arcs from $\phi^{T_j}(p)$ to $p$ and from
$\phi^{S_j}(q)$ to $q$, respectively, parametrized at constant speed
on $[0,1]$. For fixed $j$, close the two orbit segments by $C^1$-small
perturbations $\hat\gamma,\hat\delta$ of these arcs, with endpoints
fixed, requiring the resulting loops to be disjoint from each other.
Write $k(T_j,p)$ and $k(S_j,q)$ for these loops and put
\[
\mathcal L(T_j,p;S_j,q) = \liminf_{\substack{\hat\gamma\to\gamma_j,\ \hat\delta\to\delta_j \\ \text{in }C^1}} \lk\big(k(T_j,p),k(S_j,q)\big).
\]
Set
\begin{equation}\label{eq:ell}
\ell(p,q) = \inf_{((T_j),(S_j))\in\mathcal S(p,q)} \liminf_{j\to\infty} \frac{\mathcal L(T_j,p;S_j,q)}{T_j S_j}.
\end{equation}
In the first lower limit $j$ is fixed. In particular, the size of
the allowed perturbations may depend on $j$.

\begin{definition}\label{def:rh}
Two ergodic invariant probability measures $\mu,\nu$ are
\emph{positively linked} if one of the following holds.
\begin{enumerate}[label=\textup{(\roman*)}]
\item They are supported on the same periodic orbit and its transverse rotation number in a Seifert frame is positive.
\item For $\mu\times\nu$-almost every $(p,q)$, the points are recurrent, lie on distinct trajectories and satisfy $\ell(p,q)>0$.
\end{enumerate}
The flow is \emph{right-handed} if every pair of ergodic invariant
probability measures is positively linked.
\end{definition}

As observed in~\cite{FH}, this formulation avoids any assumption on the existence of the quadratic linking form in~\cite{Ghys}.

\smallskip
\noindent\emph{Independence of the auxiliary metric.}
Fix $p,q$ as above, two metrics satisfying the stated condition
and an element $((T_j),(S_j))$ of $\mathcal S(p,q)$. Choose flow
boxes about $p$ and $q$ with disjoint closures, each contained in
a neighborhood where the condition holds for both metrics. Write
$(s,z)\in(-a,a)\times D$ for coordinates in either box, where $D$
is an open disk in $\R^2$ and $X=\partial_s$. For all sufficiently
large $j$ the two choices of closing arc at each point lie in a
fixed smaller box.

Consider any of these geodesic arcs, written as $(s(u),z(u))$,
$0\le u\le1$, and denote its length by $d$. Since the vertical
lines are geodesics up to reparametrization, the Christoffel
symbols $\Gamma^{z_1}_{ss},\Gamma^{z_2}_{ss}$ vanish. The coordinate
speed is bounded by a constant times $d$. Thus the transverse
geodesic equation gives, with a constant $C$ independent of $j$,
\[
 |\ddot z|\le Cd|\dot z|,\qquad
 \|\dot z-\Delta z\|_\infty\le Cd\|\dot z\|_\infty,\qquad
 \Delta z=z(1)-z(0).
\]
The second inequality follows from the first by integration since
$\Delta z=\int_0^1\dot z(u)\,du$. For $Cd<1/3$ we obtain
\[
 \|\dot z-\Delta z\|_\infty
       \le \frac{Cd}{1-Cd}|\Delta z| .
\]
If $\Delta z\ne0$ then $\langle\dot z,\Delta z\rangle>0$ on
$[0,1]$. For each fixed $j$ this holds also for all sufficiently
small $C^1$ perturbations with the same endpoints. If $\Delta z=0$,
both geodesics follow the same vertical segment, possibly reduced
to a point. For fixed $j$ this segment is disjoint from the compact
orbit segment of the other point. All sufficiently small perturbations
of either closing arc are then homotopic relative to the endpoints
in the complement of the other loop.

Compare the linking numbers obtained from any two such pairs of
perturbed closing arcs by replacing one arc at a time. The closing
arcs at $p$ and $q$ stay in disjoint boxes. In the box about $p$
the other loop consists of complete vertical passages, each of
duration $2a$, since both endpoints of its orbit segment lie in
the box about $q$. The change of linking is the intersection number
of these passages with a two-chain in the box bounded by the
difference of the closing arcs at $p$. For each passage its
contribution, up to sign, is the winding number of the projected
difference cycle about the corresponding point of $D$. Indeed, the
complement of the vertical strand retracts onto a punctured disk.

When $\Delta z\ne0$, the variation of argument of either projected
arc about that point is at most one turn in absolute value. The
line through the point perpendicular to $\Delta z$ splits the arc
into at most two pieces, each contained in a closed half-plane.
Thus the change per passage is at most two in absolute value.
When $\Delta z=0$ the change is zero by the preceding homotopy.
Applying the same argument at $q$, we obtain a constant $C'>0$
such that the absolute difference of the linking numbers is at
most $C'(T_j+S_j)$ for every sufficiently large $j$ and all
sufficiently small perturbations at that $j$. The same bound
holds for the difference of the two inner lower limits. Dividing
by $T_jS_j$ and using~\eqref{eq:ell} proves independence of the
metric under the stated condition.

\smallskip
\noindent\emph{Positive changes of time.}
If $Y=fX$ with $f$ smooth and positive, the map
$\mu\mapsto f^{-1}\mu/\int f^{-1}\,d\mu$ gives a bijection between
the invariant probability measures of $X$ and $Y$. Indeed, invariance
under $X$ is equivalent to $\int Xg\,d\mu=0$ for every smooth function
$g$. The bijection preserves measure classes and ergodicity since
the invariant sets are the same. An arc of $X$-time $T$ starting at
$p$ has $Y$-time $\int_0^T f^{-1}(\phi^s(p))\,ds$, between $T/\max f$
and $T/\min f$. Thus return sequences correspond. The condition on
the metric concerns unparametrized trajectories, so the same metric
and the same closing paths can be used for both flows. Positivity
in~\eqref{eq:ell} is preserved. For a periodic orbit the path of maps on normal rays
is unchanged up to reparametrization, so its transverse rotation
number is unchanged as well.

\subsection{Angle coordinates near periodic orbits}\label{subsec:angles}

The real blow-up along a periodic orbit $\gamma=(x,T)$ is a $3$-manifold $M_\gamma$ with boundary such that $M_\gamma \setminus \partial M_\gamma = M \setminus \gamma$. The vector field $X$ smoothly extends to $M_\gamma$ as a nowhere vanishing vector field that we still denote by $X$, and $\partial M_\gamma$ consists of an invariant torus. In coordinates $(t,re^{i\varphi})$ about $\gamma$ with $(t,\varphi)\in \R/T\Z \times \R/2\pi\Z$, so that $\gamma(t) \simeq (t,0)$, one retains $(t,\varphi)$ at the torus $r=0$. The flow of the lifted vector field on the boundary is the flow on rays induced by the normal linearization. See~\cite{H} for details. 

\begin{lemma}\label{lem:polar}
Suppose $\rho_{\rm S}(P)>0$. There are tubular coordinates in a
Seifert frame for which the angular form $d\varphi$ is strictly
positive on $X$ in a neighborhood of the boundary of the real
blow-up, including the boundary.
\end{lemma}

The above lemma is well-known and its proof will be omitted. We will also use the following observation. Suppose $\eta_0,\eta_1$ are closed one-forms on a collar of $\partial M_\gamma$, smooth up to it, with the same periods and both positive on the lifted vector field. Write $\eta_1-\eta_0=dG$. One may replace $\eta_0$ by $\eta_1$ near the boundary while keeping it unchanged outside the collar. Indeed, take $\eta_0+d(\chi G)$, with $\chi=1$ near $r=0$ and $\chi=0$ near the outer edge. By taking the transition interval long enough in $\log r$, we make $\sup|r\chi'(r)|$ arbitrarily small. Since $G$ is bounded and $Xr=O(r)$, the resulting form is positive on the vector field. The same holds throughout the interpolation with $\chi$ replaced by $s\chi$, $0\le s\le1$.

\subsection{Sections and global surfaces of section}\label{subsec:sections}

We recall the notion of a $\partial$-strong global surface of
section introduced by Florio and Hryniewicz~\cite[Definitions~1.3
and~1.6]{FH}. For sections with possibly multiply covered boundary
orbits we use the terminology of Colin, Dehornoy, Hryniewicz and
Rechtman~\cite[Definitions~2.4, 2.5 and Remark~2.6]{CDHR}.

Let $X$ be a smooth nowhere vanishing vector field on a closed
oriented $3$-manifold $M$, with flow $\phi^t$. A \emph{section}
is a smooth immersion $\iota:\Sigma\to M$ of a compact surface
such that $L=\iota(\partial\Sigma)$ is a link of periodic orbits,
possibly empty, and $\iota|_{\Int\Sigma}$ is an embedding into
$M\setminus L$ transverse to $X$. If $\iota$ is an embedding, we
identify $\Sigma$ with its image. In this case $\Sigma$ is a
\emph{global surface of section} if for every $q\in M\setminus L$
there exist $t_-<0<t_+$ such that
\[
             \phi^{t_-}(q),\ \phi^{t_+}(q)\in\Int\Sigma .
\]

Orient $\Int\Sigma$ by requiring that for every $z\in\Int\Sigma$
a basis $(v_1,v_2)$ of $T_z\Sigma$ be positive if and only if
\[
       \big(X(\iota(z)),d\iota(z)v_1,d\iota(z)v_2\big)
\]
is a positive basis of $T_{\iota(z)}M$. This orientation extends
to $\Sigma$. Give $\partial\Sigma$ the induced boundary orientation,
with the outward normal first. A global surface of section is
\emph{positive} if for every $z\in\partial\Sigma$ and every positively
oriented $v\in T_z\partial\Sigma$ one has
\[
                  d\iota(z)v\in\R_{>0}\,X(\iota(z)).
\]

Fix a connected component $c$ of $\partial\Sigma$ and set $K=\iota(c)$.
The torus of oriented normal rays along $K$ is
\[
       T_K=\big((N_X|_K)\setminus 0\big)/\R_{>0},
       \qquad N_X|_K=TM|_K/TK .
\]
For $v\in T_qM\setminus T_qK$, $q\in K$, write $[v]$ for the
positive ray generated by $v\bmod T_qK$. The \emph{linearized polar
flow} along $K$ is the flow $\Phi_K^t$ on $T_K$ given by
$\Phi_K^t([v])=[d\phi^t(q)v]$. Choose a smooth vector field $n$
along $c$, tangent to $\Sigma$ and pointing outwards. The
\emph{trace} of $\iota$ along $c$ is given by
\[
        \nu_c:c\longrightarrow T_K,\qquad
        \nu_c(z)=[d\iota(z)n(z)] .
\]
It is independent of the choice of $n$ since any other choice
is of the form $hn+w$ with $h>0$ and $w$ tangent to $c$.

\begin{definition}\label{def:partial-strong}
A section $\iota$ is \emph{$\partial$-strong} if for every
connected component $c$ of $\partial\Sigma$ the map $\nu_c$ is
an embedding transverse to the linearized polar flow along
$K=\iota(c)$.

A global surface of section $\Sigma$ is a \emph{$\partial$-strong
global surface of section} if it is a $\partial$-strong section
and the following holds. For every connected component $K$ of
$\partial\Sigma$ and every $u\in T_K$ there exist $s_-<0<s_+$
such that
\[
           \Phi_K^{s_-}(u),\ \Phi_K^{s_+}(u)\in\nu_K(K) .
\]
\end{definition}

For an embedded section $\Sigma$ this has a useful formulation on
the real blow-up $M_L$ along $L=\partial\Sigma$. Denote the lifted
flow by $\widehat\phi^t$ and set
$\widehat\Sigma=\overline{\Int\Sigma}\subset M_L$, taking the
closure in $M_L$. In a boundary collar of $\Sigma$ the derivative
in the inward direction determines the limiting normal ray.
Consequently $\widehat\Sigma\cap T_K$ is the image of $\nu_K(K)$
under the antipodal map $[v]\mapsto[-v]$. This map commutes with
$\Phi_K^t=\widehat\phi^t|_{T_K}$ by linearity. Thus $\Sigma$ is a
$\partial$-strong global surface of section if and only if
$\widehat\Sigma$ is transverse to the lifted vector field up to and
including its boundary and, for every $q\in M_L$, there exist
$t_-<0<t_+$ such that
$\widehat\phi^{t_\pm}(q)\in\widehat\Sigma$.

\subsection{Periodic orbits as braids}\label{subsec:braids}

Here we recall some constructions from~\cite{FH}. By~\cite{HWZT}
a dynamically convex contact form on $S^3$ defines the standard tight
contact structure up to contactomorphism and hence admits a disk-like
global surface of section by~\cite[Theorem~1.3]{HWZ}. The orbits bounding
such disks are precisely the Hopf orbits~\cite[Theorem~1.7]{Hdisk}.
Choose one and call it $\gamma$. As shown in the proof
of~\cite[Proposition~2.8]{FH}, we may choose a smooth disk-like
$\partial$-strong global surface of section $D$ with boundary $\gamma$.
It is positive. Indeed $d\lambda$ is positive on $\Int D$ with the
orientation just specified and
$\int_{\partial D}\lambda=\int_D d\lambda>0$. Since $\partial D$
is connected, its orientation agrees with that of the Reeb flow.

By Definition~\ref{def:partial-strong} and the observation following
it, the lift $\widehat D\subset M_\gamma$ has a first return time
$\tau:\widehat D\to(0,+\infty)$ defined also on $\partial\widehat D$.
It is smooth by transversality, so $\min_{\widehat D}\tau>0$.
Take $0<c<\min_{\widehat D}\tau$ and a smooth nondecreasing function
$\sigma:[0,1]\to[0,1]$ equal to zero near zero and one near one.
For each $s\in[0,1]$ flow every $z\in\widehat D$ by time
\[
             cs+\sigma(s)(\tau(z)-c),\qquad 0\le s\le1 .
\]
The speed is positive, and the formula agrees smoothly across the identification by the return map. This gives a page coordinate $\theta \in \R/\Z$ with $d\theta(X)>0$ on the compact blow-up.

Since $\rho_{\rm S}(\gamma)=\rho(\gamma)-1>0$, Lemma~\ref{lem:polar}
applies. Let $\varphi$ be the angular coordinate in the polar coordinates around $\gamma$ as in Subsection~\ref{subsec:angles}. The periods of $d\theta$ and $\frac{1}{2\pi}d\varphi$ on the boundary torus agree, being one on the positive meridian and zero on a
Seifert longitude. Apply the interpolation of Subsection~\ref{subsec:angles}. Integration
gives a fibration which agrees with a polar angle near $\gamma$ up to
an additive constant. Throughout the interpolation the page maps
are submersions, also on the boundary. Their fibers are isotopic,
as is seen by integrating the vector field correcting the
parameter derivative along $X$. We have thus obtained a smooth
disk open book after blowing down. The form supports it in the
sense that it is positive on the binding and $d\lambda$ is positive
on the interiors of the pages. A positive lower bound for
$d\theta(X)$ gives an upper bound $B$ for first return time,
also on the boundary of $M_\gamma$. Hence each page is a
$\partial$-strong positive global surface of section.

Trivialize the open book keeping the boundary of each disk fixed. 
A periodic orbit $P\ne \gamma$ is then a closed braid with
\begin{equation}\label{eq:degree}
\lk(P,\gamma)=\int_P d\theta
\end{equation}
strands. This integer is the least period of the associated cycle
of the first return map if $P$ is simple.

Let $\beta$ denote the braid and $w(\beta)$ its writhe, with a positive crossing contributing one. We will use the Bennequin formula~\cite[p.~126]{Ben}
\begin{equation}\label{eq:bennequin}
\slk(P)=w(\beta)-\lk(P,\gamma).
\end{equation}
We justify~\eqref{eq:bennequin} for this open book at the beginning
of the proof of Proposition~\ref{prop:surface}. In particular, every
periodic orbit with linking number one with $\gamma$ is a Hopf
orbit, see~\cite{Hdisk}.



\subsection{Approximation keeping finitely many orbits}

The proof of the following lemma is standard.

\begin{lemma}\label{lem:approx}
Given a finite family $\mathcal{P}$ of simple periodic Reeb orbits, there are smooth nondegenerate contact forms $\lambda_n=f_n\lambda$ converging to $\lambda$ in $C^\infty$ such that $\lambda_n$ and $d\lambda_n$ coincide with $\lambda$ and $d\lambda$, respectively, along every orbit in $\mathcal{P}$. If $\lambda$ is dynamically convex, then for every fixed $T>0$ and all large $n$, every periodic orbit of $\lambda_n$ of action at most $T$ has Conley-Zehnder index at least three. If $\gamma \in \mathcal{P}$ is preserved, the above fibration induced by $\theta$ on $M_\gamma$ still blows-down to an open book by disk-like global surfaces of section for all large $n$, with a common upper bound for the first return time.
\end{lemma}

\begin{remark}\label{rmk:fillings}
After a contactomorphism to the standard tight sphere we can write $\lambda=f\lambda_0$ with $f>0$. The radial graph $z\mapsto\sqrt{f(z)}\,z$ realizes $\lambda$ as the restriction of $\alpha_0$ to a star-shaped hypersurface. We use this filling also for the approximations, changing $f$ accordingly.
\end{remark}


\section{A symplectic surface bounded by a periodic orbit}
\label{sec:surface}

The purpose of this section is to construct the surface which will be used
to start a deformation of pseudoholomorphic curves. The hypothesis on linking
in the following statement only involves orbits of degree smaller than the
degree of the prescribed orbit.

\begin{proposition}\label{prop:surface}
Let $\lambda$ be a nondegenerate contact form on the tight $3$-sphere. Suppose that $\lambda$ is adapted to an open book with disk-like pages and binding $\gamma$, in the sense that pages are global surfaces of section for the associated Reeb flow. Suppose that the page coordinate has positive derivative along the lifted flow on the real blow-up $M_\gamma$, and that $\rho(\gamma)>1$. Let $P\ne \gamma$ be a simple periodic orbit and set $p=\lk(P,\gamma)$. Assume that
\begin{equation}\label{eq:smaller-degrees}
Q\ne \gamma,\qquad 0<\lk(Q,\gamma)<p
\quad\Longrightarrow\quad
\lk(Q,P)>0
\end{equation}
for every simple periodic orbit $Q$. Then $P$ is a fibered knot and $\slk(P)=2g(P)-1$, where $g(P)$ is its Seifert genus. Moreover, $P$ bounds a compact connected embedded symplectic surface of genus $g(P)$ in the star-shaped filling of $\lambda$. This surface is cylindrical near $P$.
\end{proposition}

The filling of $\lambda$ is as in Remark~\ref{rmk:fillings}.

Put $L=\gamma\cup P$ and let $U=S^3\setminus L$. The blow-up $M_L$ of $S^3$ along $L$ can be obtained from $M_\gamma$ by blowing up $P\subset\Int M_\gamma$. Denote by $\pi_L:M_L\to S^3$ the projection. Its restriction to the interior is an orientation-preserving diffeomorphism
\[
\pi_L|_{\Int M_L}:\Int M_L\xrightarrow{\ \simeq\ }U, \qquad \partial M_L=T_\gamma\sqcup T_P .
\]
Here $T_K$ is the torus of oriented normal rays along $K$, for $K\in\{\gamma,P\}$. As in Section~\ref{sec:prelim}, the meridional angle is $\varphi\in\R/2\pi\Z$. In tubular coordinates the projection is $(t,r,\varphi)\mapsto(t,re^{i\varphi})$. On $T_K$ it collapses each meridian to the corresponding point of $K$. The Reeb flow of $\lambda$ lifts smoothly to $M_L$ and restricts on $T_K$ to the linearized polar flow along $K$.

The inclusion of the interior is a homotopy equivalence. Representing a degree-one homology class by a cycle $C$ in $U$, we write
\begin{equation}\label{eq:exterior-degrees}
  x(C)=\lk(C,\gamma),\qquad y(C)=\lk(C,P).
\end{equation}
Thus $x,y\in H^1(M_L;\Z)$ are dual to the basis of $H_1(M_L;\Z)$ given by the positive meridians $\mu_\gamma,\mu_P$. If $\ell_K$ is the Seifert longitude oriented by $K$, then
\[
             [\ell_\gamma]=p[\mu_P],\qquad [\ell_P]=p[\mu_\gamma].
\]
Whenever we compute linking with $\gamma$ or $P$ we use a representative in the open complement, pushing a boundary cycle into the interior first if necessary.

The class $x$ is fibered on $M_L$ in the sense that there is a smooth fibration $M_L \to \R/\Z$ that pulls the dual to the fundamental class on $\R/\Z$ back to $x$. Indeed, this is the projection $M_L\to M_\gamma$ followed by the fibration $M_\gamma\to \R/\Z$. On $T_\gamma$ it is still given by the page coordinate of the original open book. On $T_P$ the map is the projection to $P$ followed by the restriction of the map $M_\gamma\to \R/\Z$ to $P$, a covering of degree $p$. Thus, $M_L \to \R/\Z$ is a submersion also on the boundary. Its fibers are disks with $p$ open disks removed. 

For $p\ge2$ we shall prove that $y$ belongs to the same fibered cone as $x$. To this end we compute the extremal Alexander gradings of $\gamma\cup P$ using sutured embedded contact homology.

\subsection{Meridional sutures}\label{subsec:meridional-sutures}

The lifted Reeb vector field is tangent to the whole boundary of $M_L$. Moreover, $\pi_L^*\lambda$ fails to be a contact form there, since $\pi_L^*(\lambda\wedge d\lambda)$ vanishes on $\partial M_L$. We therefore construct a new contact form near the two boundary tori.

Equip $M_L$ with a pair of meridional sutures oriented against each other on each boundary torus. Their union is denoted by $\Gamma$. The positive and negative regions on each torus are annuli. We use the convention of~\cite[Definitions~2.1 and~2.2]{CGH}, with corners along the edges of the suture annuli. In the proof below we realize this sutured manifold by modifying the boundary collars of the blow-up. After rounding the corners, the resulting manifold is diffeomorphic to the original $M_L$ by an orientation-preserving diffeomorphism fixed outside the collars and preserving the meridian and Seifert longitude on each torus. We use the notation $(M_L,\Gamma)$ for the sutured manifold under this identification.

We identify the first homology of the sutured manifold with $H_1(M_L;\Z)\simeq H_1(U;\Z)$ via the inclusion. The classes $x,y$ are understood via these identifications. In particular the bidegrees in the next lemma refer to the original link $L$, including for orbits created by the modification.

\begin{lemma}\label{lem:meridians}
Under the assumptions of Proposition~\ref{prop:surface}, if $p\ge 2$, the sutured manifold $(M_L,\Gamma)$ admits a nondegenerate adapted contact form $\lambda_{\rm sut}$ with two simple positive hyperbolic orbits
$h_\gamma,h_P$ such that
\[
  (x(h_\gamma),y(h_\gamma))=(1,0),\qquad (x(h_P),y(h_P))=(0,1).
\]
Every other simple periodic orbit $C$ of this form satisfies $x(C)>0$ and, if $x(C)<p$, also $y(C)>0$. Moreover, given any disjoint open collar neighborhoods $V_\gamma,V_P$ of $T_\gamma,T_P$ in $M_L$, respectively, we can arrange that
\[
  \lambda_{\rm sut}=\pi_L^*\lambda
          \quad\text{on }M_L\setminus(V_\gamma\cup V_P).
\]
Here the identification of the sutured manifold with the blow-up is the identity outside these collars.
\end{lemma}

\begin{proof}
Fix $V_\gamma,V_P$ as in the statement and choose the tubular neighborhoods used below sufficiently small that all modifications of the form and of the boundary take place inside these collars. We begin on $U$ with the restriction of $\lambda$. In a punctured tube about each component of $L$ we produce a band of invariant tori with irrational linear flow. We keep the bands fixed from then on. On the side toward $L$ we build the sutured collars, each containing a single hyperbolic meridian. On the other side we control the orbits of small degree using the original disk pages.

\smallskip
\noindent\emph{The outer part of the tubes.}
Fix $K\in\{\gamma,P\}$, denote its period by $T$ and use coordinates $t\in\R/\Z$, $r>0$, $\varphi\in\R/2\pi\Z$ in its punctured tube in $U$. Here $t$ on the knot is the Reeb flow time divided by $T$ and $\varphi$ is a meridional angle in a Seifert framing. We may write
\begin{equation}\label{eq:exterior-form}
\lambda=(T-H)\,dt+R\,d\varphi,\qquad H(t,R,\varphi)=R\,k(t,\varphi)+e(t,R,\varphi)
\end{equation}
where $R=r^2\,a(t,r,\varphi)$ for some smooth function $a$ that is smooth and positive up to $r=0$. This is a direct application of a version of Darboux theorem that allows us to write $\lambda = a(t,r,\varphi)(dt+r^2d\varphi)$. The framing can be specified, and we keep it a Seifert framing. For $r>0$ we can use $(t,R,\varphi)$ as new coordinates. The expansion in~\eqref{eq:exterior-form} may be differentiated in $t,\varphi$ and once in $R$. Moreover,
\begin{equation}
e = O(R^{3/2}),\qquad de = O(R^{1/2}) . 
\end{equation}

The vector field $\partial_t - H_\varphi\,\partial_R + H_R\,\partial_\varphi$ points positively in the Reeb direction. The value of the contact form on this vector field is $T-H+RH_R$. 
Denote by $\widehat X_\lambda$ the lift of the original Reeb vector
field to $M_L$. Since $T-H+RH_R\to T$ as $r\to0$, on $T_K$ we have
\[
              V:=T\widehat X_\lambda|_{T_K}
                 =\partial_t+k(t,\varphi)\partial_\varphi .
\]
Thus one unit of time for $V$ corresponds to one period of $K$.

We first construct a special closed representative $\omega_x$ of $x$ on $M_L$ 
as a modification of the differential of the extended page map $\Pi:M_L \to \R/\Z$ near $\partial M_L$. Near $T_P$ we would like to interpolate it to $p\,dt$. Near $T_\gamma$ we would like to interpolate $d\Pi$ to the $1$-form $\tilde\omega$ defined as the pullback under the collar projection to $T_\gamma$, i.e. the map $(t,r,\varphi) \mapsto (t,0,\varphi) \simeq (t,\varphi)$, of the form
\[
\omega=\frac{1}{2\pi N}\int_0^N(\Phi^s)^*d\varphi\,ds.
\]
Here $\Phi^s$ is the flow of $V$ on $T_\gamma$. For every sufficiently
large integer $N$, $\omega(V)>0$. Indeed, evaluation on $V$ gives
the angular variation in time $N$ divided by $2\pi N$. This
converges uniformly on $T_\gamma$ to $\rho(\gamma)-1>0$ by the
translation number estimate for the angular return map and the
conjugacy of the return maps at different initial times.
Also $\omega(\partial_\varphi)>0$ since $\Phi^s$ preserves the orientation of the circle fibers.

On $T_P$ both $d\Pi$ and $p\,dt$ have periods $(0,p)$ on the
meridian and longitude. On $T_\gamma$ both $d\Pi$ and
$\tilde\omega$ have periods $(1,0)$. Thus on each collar the
difference of the desired form and $d\Pi$ has a smooth bounded
primitive $f$. Add $d(\chi f)$ to $d\Pi$, where $\chi$ equals one
near the knot and vanishes outside a small tube. Write
$\chi(R)=h(\log R)$ for $R>0$. For $b>0$ small and $A>0$ large
we choose $h$ with $h'$ supported in $[\log b-A,\log b]$ and
$\|h'\|_\infty=O(1/A)$, as detailed below. Then $\chi'$ is
supported in the image $[be^{-A},b]$ of this interval under the
exponential map and $R\chi'(R)=h'(\log R)$. In the transition
region the error $f\,d\chi(X_\lambda)$ is uniformly small by the
bound on the logarithmic radial speed. The convex combination of
the two evaluations is bounded away from zero there. This finishes
the construction of $\omega_x$ and proves its positivity on the
original vector field.

Return to the punctured tubes in $U$. In still smaller tubes set
\[
\widehat H=(1-\eta)H+\eta cR,\qquad c>\max\{0,\sup k\},\quad c/(2\pi)\notin\Q ,
\]
where $0\le\eta(R)\le1$ equals one for $R$ near $0$ and vanishes at the outer end. The modified contact form is $(T-\widehat H)dt + Rd\varphi$ and $\partial_t - \widehat H_\varphi \partial_R + \widehat H_R \partial_\varphi$ is a positive multiple of the associated Reeb vector field. Condition $c/(2\pi)\notin\Q$ ensures that the linear flow on the tori where $\widehat H=cR$ has no closed orbit. Make $|R\eta'|$ small as above. Then
\[
\widehat H_R=(1-\eta)H_R+\eta c+\eta'R(c-H/R)\ge k-o(1).
\]
Here the error tends to zero as the outer radius and the bound on $|R\eta'|$ tend to zero. The expression $T-\widehat H+R\widehat H_R$ stays uniformly bounded above and away from zero.
On the tube of $\gamma$ the evaluation of $\tilde \omega$
on the new characteristic vector field 
$\partial_t + \widehat H_R \partial_\varphi - \widehat H_\varphi \partial_R$ 
is $\omega(V)+(\widehat H_R-k)\omega(\partial_\varphi)$. On the other tube we use $p\,dt$. Thus $\omega_x$ evaluates on the modified Reeb vector field with a common strictly positive lower bound independent of the radii of these smaller tubes. This independence is quite crucial for the arguments that follow.

It follows that any closed orbit on the outer side of the irrational
bands with $x<p$ has uniformly bounded period. If it meets the region
where the contact form was changed, it stays for its entire period in a fixed small neighborhood of the corresponding knot, provided the change
is supported sufficiently close to the knot. We give the details.

Denote by $\widehat\lambda$ the modified contact form on $U$, by
$\widehat X$ its Reeb vector field and by $c_0>0$ the common lower
bound for $\omega_x(\widehat X)$ obtained above. At this stage we
consider the whole of $U$. For every periodic orbit $Q$ of $\widehat X$
of period $T_Q$ we have
\[
 c_0 T_Q\leq\int_Q\omega_x=x(Q).
\]
In particular $T_Q<T_*:=p/c_0$ whenever $x(Q)<p$. For $K\in\{\gamma,P\}$
denote by $U_b(K)$ the punctured tube $0<R<b$ about $K$. Fix $R_2>0$
so small that $U_{R_2}(\gamma)$ and $U_{R_2}(P)$ are disjoint, have
outer boundaries in the coordinate domains and are contained in
$V_\gamma$ and $V_P$, respectively. Here and below we identify $U$ with
$\Int M_L$ by means of $\pi_L$. We may assume that $dt(\widehat X)>0$
in both tubes.

We claim that there exists $C>0$, independent of the modification,
such that in both tubes
\[
 \big|X_\lambda(\log R)\big|
 =\frac{|H_\varphi|}{R(T-H+RH_R)}\leq C .
\]
In fact, in the coordinates used in~\eqref{eq:exterior-form} we have
$H=T-a$, $a|_K=T$ and $da|_K=0$. The last equality follows from
$\iota_{\partial_t}d\lambda=0$ along $K$, written in the smooth
coordinates $(t,r e^{i\varphi})$. Since $\sqrt R=r\sqrt a$ is a smooth
boundary defining function, Taylor expansion in $\sqrt R$ gives
$e=R^{3/2}e_1(t,\sqrt R,\varphi)$ with $e_1$ smooth up to the boundary.
In particular $H_\varphi=Rk_\varphi+O(R^{3/2})$, as needed. For
$\widehat X$ the same computation applies since
$\widehat H_\varphi=(1-\eta)H_\varphi$ and
$T-\widehat H+R\widehat H_R$ is bounded away from zero.

For precision, the cutoffs used above can be obtained by fixing a
smooth nonincreasing function $\zeta:\R\to[0,1]$ equal to one on
$(-\infty,0]$ and to zero on $[1,+\infty)$. Given $b>0$ and $A>0$,
take
\[
 h(s)=\zeta\big(1+(s-\log b)/A\big),\qquad \chi(R)=h(\log R).
\]
Thus $h'$ is supported in $[\log b-A,\log b]$ and $\chi'$ in its
image under the exponential map. In particular
$\|R\chi'\|_{L^\infty}\leq\|\zeta'\|_{L^\infty}/A$, independently of
$b$. This explains why, after fixing $\omega_x$, we are still free
to decrease the outer radius of the support of $\eta$.

Take any $0<R_1<R_2 e^{-CT_*}$ and make the modifications with support
in $U_{R_1}(\gamma)\cup U_{R_1}(P)$. We claim that for every $Q$ as
above with $x(Q)<p$ and every $K\in\{\gamma,P\}$
\[
 Q\cap U_{R_1}(K)\ne\emptyset\qquad\Longrightarrow\qquad
 Q\subset U_{R_2}(K).
\]
Indeed, parametrize $Q$ by Reeb time $s$ with $Q(0)\in U_{R_1}(K)$.
If the conclusion fails, let $s_1\in(0,T_Q)$ be the first time at
which $R(Q(s_1))=R_2$ and let $s_0$ be the last time in $[0,s_1]$
at which $R(Q(s_0))=R_1$. The forms $\widehat\lambda$ and $\lambda$
coincide on the whole annulus $R_1\leq R\leq R_2$. Consequently
\[
 \log\frac{R_2}{R_1}
 =\int_{s_0}^{s_1} X_\lambda(\log R)(Q(s))\,ds
 \leq C(s_1-s_0)<CT_* ,
\]
contradicting the choice of $R_1$. This argument allows $Q$ to leave
the support of the modification and to enter it again.

In $U_{R_2}(K)$ the longitudinal winding $n=\int_Q dt$ of such an
orbit is a positive integer. By the relations following
\eqref{eq:exterior-degrees}, $K=P$ would imply $x(Q)=pn$, which is
impossible, and $K=\gamma$ implies $y(Q)=pn>0$. Any remaining orbit
with $x(Q)<p$ is an orbit of $X_\lambda$. Apply
\eqref{eq:smaller-degrees} to the underlying simple orbit and multiply
both linking numbers by the covering multiplicity.

Fix henceforth the two tubes and, in each region where $\eta=1$, a
closed band $B_K=\{b_K^-\leq R\leq b_K^+\}$ with
$0<b_K^-<b_K^+$. Take $b_K^+$ so small that $c b_K^+/T<1/2$ and
$\eta=1$ on a neighborhood of $0<R\leq b_K^+$. The exterior of the bands is the compact set
\[
 D=U\setminus\big(U_{b_\gamma^+}(\gamma)\cup U_{b_P^+}(P)\big).
\]
We claim that for all sufficiently $C^\infty$-small perturbations of
$\widehat\lambda$ fixed on the bands, every periodic orbit $Q$ in $D$
satisfies $x(Q)>0$ and, if $x(Q)<p$, also $y(Q)>0$.
Indeed, $\omega_x$ still evaluates on the Reeb vector field to at least
$c_0/2$. Thus a failure of the assertion about
$y$ would give, for a sequence of forms converging to $\widehat\lambda$,
orbits $Q_j$ with
\[
 0<x(Q_j)<p,\qquad y(Q_j)\leq0,\qquad T_{Q_j}<2T_* .
\]
The periods are bounded away from zero by finitely many flow boxes
for the limiting vector field. Taking a subsequence of the initial conditions
and periods we obtain a periodic orbit of $\widehat X$, possibly
multiply covered. It cannot lie on a band since $c/(2\pi)\notin\Q$.
After parametrizing on $\R/\Z$, the loops converge uniformly to this
orbit and hence eventually represent its homology class. This
contradicts what we just proved.

\smallskip
\noindent\emph{A smooth collar on the blow-up.}
Fix $K\in\{\gamma,P\}$. On the side of $B_K$ toward $T_K$ the form
$T^{-1}\widehat\lambda$ is given by
\[
 (1-cR/T)\,dt+(R/T)\,d\varphi .
\]
Write $\varrho=\sqrt{cR/T}$ and $\varrho_K=\sqrt{c b_K^-/T}$.
Then $(t,\varrho,\varphi)$ are smooth coordinates on the closed
collar $0\leq\varrho\leq\varrho_K$ of $T_K$ in $M_L$. Choose a
smooth function $\chi:[0,\varrho_K]\to[0,1]$ equal to one near zero
and zero near $\varrho_K$. Set
\[
 u=\varrho^2+\eps\varrho\chi(\varrho),\qquad u_K=\varrho_K^2 .
\]
For every sufficiently small $\eps>0$ we have $du/d\varrho>0$.
Indeed this derivative is $2\varrho+\eps$ near zero and converges
uniformly to $2\varrho$ on the complement of that neighborhood.
Fix one such $\eps$. Replace $T^{-1}\widehat\lambda$ on this collar by
$(1-u)\,dt+(u/c)\,d\varphi$. The two forms coincide near $B_K$ and
the latter is contact up to $u=0$.

We next construct a smooth function $b=b(t,u)$ on
$\R/\Z\times[0,u_K]$ equal to $u/c$ near $u_K$. The normalized
contact form $\alpha$ is to be given near $u=0$ by
\begin{equation}\label{eq:collar-form}
 \alpha=(1-u)\,dt+b\,d\varphi,\qquad
 b=u^2+\delta\big((1-u)\sin(2\pi t)+u/2\big).
\end{equation}
Here $\delta>0$ will be chosen below. For any $b$ the vector field
\[
 Y=\partial_\varphi+b_u\partial_t-b_t\partial_u
 \quad\text{satisfies}\quad
 \iota_Yd\alpha=0,\qquad \alpha(Y)=b+(1-u)b_u .
\]
For $b$ as in~\eqref{eq:collar-form} we get
$\alpha(Y)=2u-u^2+\delta/2>0$.

Choose $u_0>0$ such that $3u_0<\min\{u_K,1/(2c)\}$. Fix smooth
functions $\chi_1,\chi_2:[0,u_K]\to[0,1]$ with $\chi_1$ nonincreasing,
equal to one on $[0,u_0]$ and zero on $[2u_0,u_K]$, and $\chi_2$
nondecreasing, equal to zero on $[0,2u_0]$ and one on $[3u_0,u_K]$.
On the whole collar set
\[
 b=(1-\chi_2(u))(u^2+\delta u/2)+\chi_2(u) u/c
               +\delta\chi_1(u)(1-u)\sin(2\pi t).
\]
At $\delta=0$ both $b$ and $b_u$ are strictly positive on
$u_0\leq u\leq u_K$. In fact $u/c-u^2>0$ wherever $\chi_2'$ is
nonzero. By compactness the two strict inequalities persist for all
sufficiently small $\delta>0$. Fix such a $\delta<\min\{1,4u_0\}$.
Then $\alpha(Y)>0$ everywhere. The contact form to be used in
the collar is $T\alpha$ and its Reeb vector field is $Y/(T\alpha(Y))$.

The projection of $Y$ to the $(t,u)$-annulus is the vector field
$Z=b_u\partial_t-b_t\partial_u$. It preserves $b$. Since $b_u>0$
for $u\geq u_0$, all its zeros are found by solving $b_t=b_u=0$
in~\eqref{eq:collar-form}. At $t=3/4$ we have $b_u=2u+3\delta/2$,
and at $t=1/4$ we have $b_u=2u-\delta/2$. Thus the unique zero is
\[
 z_*=(1/4,\delta/4),\qquad b(z_*)=\delta-\delta^2/16 .
\]
At $z_*$ we have $b_{ut}=0$, $b_{uu}=2$ and $b_{tt}<0$, so the
eigenvalues of $dZ(z_*)$ are $\pm\sqrt{-2b_{tt}(z_*)}$. Using a lift
of $\varphi$ as independent variable, the first return map near
$z_*$ on $\{\varphi=0\}$ is the time-$2\pi$ map of $Z$. It follows
that the meridian $h_K$ over $z_*$ is a simple positive hyperbolic
Reeb orbit.

\smallskip
\noindent\emph{The sutured boundary.}
We describe the modification of the boundary simultaneously for the two
values of $K$. The constants $T,c,u_0,\delta$ above may depend on $K$.
The constant $s_0>0$ chosen below will be the same at all four sutures.

The tangencies to $T_K$ are the meridians over $(t_\nu,0)$, where
$t_+=1/4$, $t_-=3/4$ and $\nu\in\{+1,-1\}$. At either tangency
\[
 b=\nu\delta,\qquad b_u\ne0,\qquad Y^2u=-b_{tt}b_u<0 .
\]
Extend~\eqref{eq:collar-form} for small negative $u$. On the section
$t=t_\nu$ use coordinates $q=\delta-\nu b$ and
$\kappa=\varphi\in\R/2\pi\Z$. Flowing the section by the Reeb vector field
of $T\alpha$ for time $s$ gives coordinates $(s,q,\kappa)$ near the
tangency, since $b_u\ne0$ there. The function $b$ is constant along
the flow. Invariance of $T\alpha$ and its restriction to the section give
\[
 T\alpha=ds+T\nu(\delta-q)\,d\kappa .
\]

In these coordinates the wall $u=0$ is given by $q=g(s)$ for a smooth
function $g$ defined near $0$. Indeed $u_q(0,0)>0$ and $u$ is independent
of $\kappa$. Moreover $g(0)=g'(0)=0$ and $g''(0)>0$ by the sign of
$Y^2u$ above. Reflection $t\mapsto 2t_\nu-t$ preserves $b$ and
$\alpha(Y)$ and reverses the projected Reeb vector field. Hence $g$ is even.
Shrinking the coordinate neighborhoods, we may assume that they are
pairwise disjoint, avoid the two orbits $h_K$ and satisfy $g'(s)>0$
for $s>0$. The part $u\geq0$ is given locally by $q\geq g(s)$.

Choose $s_0>0$ sufficiently small that in each of the four charts
$q_0=g(s_0)$ satisfies $0<q_0<\delta^2/16$ and the entire region
$g(s)\leq q\leq q_0$, $|s|\leq s_0$, is contained in the chart.
Remove the part $q<q_0$ of this region. The new face $q=q_0$ is an
annulus tangent to the Reeb vector field. Write $F$ for the inverse of $g$
on the positive half interval. For $q\geq q_0$ close to $q_0$ the
remaining points satisfy $|s|\leq F(q)$, with $F(q_0)=s_0$.
Choose $q_1>q_0$ sufficiently close to $q_0$ and a smooth function
$\chi:[q_0,q_1]\to[0,1]$ equal to zero near $q_0$ and one near $q_1$.
Replace these bounds on $[q_0,q_1]$ by
\[
 |s|\leq s_0+\chi(q)(F(q)-s_0).
\]
This only shortens the flow intervals. The two graphs are transverse
to $\partial_s$ and coincide with $s=\pm s_0$ near $q=q_0$.

Put $b_0=\nu(\delta-q_0)$, $\tau=\log|b/b_0|$ and $\sigma=s/s_0$.
On the retained side $\tau\leq0$. Near the new face we have
\[
 T\alpha=s_0\,d\sigma+Tb_0e^\tau\,d\kappa,\qquad -1\leq\sigma\leq1 .
\]
Attach the product $0\leq\tau\leq1$ with the same expression for the
form. After replacing $\tau$ by $\tau-1$ this gives the unit collar
of~\cite[Definitions~2.1 and~2.2]{CGH}. The Reeb vector field is
$s_0^{-1}\partial_\sigma$ on the product, including its attaching
face. No closed orbit meets this product. On each transverse face the
differential of the form restricts to an area form since its kernel
is the Reeb direction. The Liouville vector field near the boundary of each
such face is $\partial_\tau$, pointing outwards.

The entrance and exit faces are denoted by $R_-(\Gamma)$ and
$R_+(\Gamma)$, respectively. On each torus there is one annulus of
each type, since $Yu=-b_t$ changes sign at the two tangencies. The
oriented cores of the four intervening annuli form $\Gamma$. The
orientations on the two meridians corresponding to a given $K$ are
opposite by the signs of $b_0$. In particular both transverse regions
have Euler characteristic zero.

To identify the resulting manifold after rounding the corners, quotient
each collar by the meridional circle action. Each cut replaces a boundary
arc of the quotient annulus by another embedded arc with the same
endpoints. Shortening the flow intervals and attaching the products
again change only a collar of this boundary circle. After rounding, the
quotient is an annulus diffeomorphic to the original one relative to
a neighborhood of $B_K$. The meridional action is free also on the
added products, where it translates $\kappa$. Its circle bundle over
the annulus admits a trivialization extending the prescribed one near
$B_K$. For instance, choose a product structure on the base annulus
extending the one near $B_K$ and lift its radial lines by a connection
which is the product connection there.
We obtain the required identification relative to the bands, hence
also relative to $M_L\setminus(V_\gamma\cup V_P)$. Both peripheral
classes can be represented on $B_K$. We continue to denote the
manifold with corners by $(M_L,\Gamma)$.

\smallskip
\noindent\emph{Winding numbers and nondegeneracy.}
For each $K$ consider the part of the inner collar between $B_K$ and
the attaching faces of the products, including these faces. The
coordinates $(t,u,\varphi)$ are defined there. We have $d\varphi(Y)=1$
but $dt(Y)=b_u$ takes both signs. We shall exhibit a smooth map
$\Theta$ to $\R/\Z$, homotopic to $t$, such that $d\Theta(Y)\geq0$
with equality precisely on $h_K$.

Set
\[
 a_0=\delta/4,\qquad v=u-a_0,\qquad
 \theta=2\pi(t-1/4),\qquad W=1-\cos\theta
\]
and define
\[
 \Theta=t-\frac{(1-u)\sin\theta}{2\pi(1-a_0)}\pmod{\Z}.
\]
In $0\leq u\leq u_0$ we compute from~\eqref{eq:collar-form}
\[
 \begin{aligned}
 b_u&=2v+\delta W,& b_t&=-2\pi\delta(1-u)\sin\theta,\\
 (1-a_0)\Theta_t&=v+(1-u)W,&
 (1-a_0)\Theta_u&=\sin\theta/(2\pi).
 \end{aligned}
\]
Substituting in $d\Theta(Y)=b_u\Theta_t-b_t\Theta_u$ and using
$W^2+\sin^2\theta=2W$ we get
\begin{equation}\label{eq:collar-longitude}
 (1-a_0)d\Theta(Y)=2v^2+W\big[2(1-u)(v+\delta)+\delta v\big].
\end{equation}
Since $u<1/2$ and $v\geq-\delta/4$, the expression in brackets is
bounded below by $3\delta/4-\delta^2/4>0$. Thus equality holds
precisely where $v=W=0$, i.e.\ on $h_K$. For $u\geq u_0$ we have
$v>0$, hence $\Theta_t>0$. Also $b_u>0$ and
\[
 -(1-a_0)b_t\Theta_u=\delta\chi_1(u)(1-u)\sin^2\theta\geq0 .
\]
This proves the assertion. The difference $\Theta-t$ has a real-valued
lift given by the formula defining $\Theta$.

Denote the adapted form constructed so far by $\lambda'$. We now
specify the closed set on which it will be kept fixed. Choose disjoint
closed collars $D_K\subset V_K$ of the original tori containing all
the changes in their relative interiors. We use the same notation for
the corresponding regions after the boundary modifications. Thus
$\lambda'$ agrees with $\pi_L^*\lambda$ on a neighborhood of
$D_0=M_L\setminus(\Int D_\gamma\cup\Int D_P)$, where interiors are
relative to $M_L$. For each $K$ choose a small closed neighborhood
$N_K$ of $h_K$ in the region of~\eqref{eq:collar-form} whose only
complete trajectory is $h_K$. Such a neighborhood is obtained by taking
the inverse image under $(t,u,\varphi)\mapsto(t,u)$ of a small closed
neighborhood of the saddle. Every other local branch of a level set of
$b$ exits this neighborhood in at least one time direction.

Choose also a closed neighborhood $N_\partial$ of the boundary
containing the four products and containing no complete trajectory.
To see that this choice is possible, first observe that no complete
trajectory lies in the union of the boundary and the products. On
each product the coordinate $\sigma$ increases at constant speed
$s_0^{-1}$, and away from the products the vector field is transverse to
the boundary. If every closed neighborhood in a decreasing neighborhood
basis contained a complete trajectory, compactness and continuous
dependence on initial conditions on each bounded time interval would
give a complete trajectory in the intersection. Here we use a smooth
extension of the vector field across the faces. We can and do choose the
neighborhoods with smooth interior boundaries so that the six sets
\[
 D_0,\quad B_\gamma,\quad B_P,\quad N_\gamma,\quad N_P,\quad N_\partial
\]
are pairwise disjoint and each is the closure of its relative interior.

Let $\mathcal O$ be the complement of their union. Then
$\overline{\mathcal O}\subset\Int M_L$ and
$\mathcal O\subset V_\gamma\cup V_P$. Apply
\cite[Theorem~A.1]{ABW} to $\mathcal O$, extending $\lambda'$ to a
neighborhood of the manifold with corners. We obtain a smooth function
$f:M_L\to(0,+\infty)$ arbitrarily close to one in $C^\infty$, equal
to one off $\mathcal O$, such that every periodic Reeb orbit of
$\lambda_{\rm sut}=f\lambda'$ meeting $\mathcal O$, including every
iterate, is nondegenerate. All derivatives of $f-1$ vanish on the fixed
sets. A periodic orbit avoiding $\mathcal O$ lies in one of these sets.
In $D_0$ it has the linearized return map of an orbit of $\lambda$.
In $N_K$ it is a cover of $h_K$. These orbits are nondegenerate and
the other fixed sets contain no periodic orbit. The form is still
adapted and has the required restriction to the exterior.

Choose $f$ sufficiently close to one that the conclusions on the
outer part hold. On the compact part of each inner collar preceding
the products and outside $\Int N_K$, both $d\varphi$ and $d\Theta$
evaluate on $X_{\lambda'}$ with a positive minimum. Require in addition
that both evaluations remain positive there for $X_{\lambda_{\rm sut}}$.
On $N_K$ we still have~\eqref{eq:collar-longitude}. The invariant
bands separate the inner collars from the exterior and no periodic
orbit meets a product. For every simple periodic orbit $C$ in the
inner collar of $K$ the integers
\[
 m=\frac{1}{2\pi}\int_C d\varphi,\qquad n=\int_C d\Theta=\int_C dt
\]
therefore satisfy $m,n>0$ if $C\ne h_K$, and $(m,n)=(1,0)$ if
$C=h_K$. In the collar $C$ is homologous to $m\mu_K+n\ell_K$
on the band. Consequently
\[
 (x(C),y(C))=
 \begin{cases}
 (m,pn) & \text{if }K=\gamma,\\
 (pn,m) & \text{if }K=P .
 \end{cases}
\]
Together with the inequalities proved on the exterior this finishes
the proof of Lemma~\ref{lem:meridians}.
\end{proof}

\subsection{The homological gradings}\label{subsec:two-gradings}

In this subsection we assume $p\geq2$ and fix the contact form
$\lambda_{\rm sut}$ given by Lemma~\ref{lem:meridians}.
All Floer groups are taken over $\F_2$. Homology
classes used as gradings have integral coefficients. We explain how to
recover the ranks of $\widehat{\operatorname{HFL}}(L)$ in the two
Alexander gradings from the form of Lemma~\ref{lem:meridians}. The
point that needs to be checked is that the comparison in
\cite[Theorem~5.1]{CGH} involves sums over cosets in first homology.
We shall arrange that each of these cosets consists of a single element.

An orbit set for $\lambda_{\rm sut}$ is a finite collection
$\alpha=\{(\gamma_k,m_k)\}_{k=1}^N$ where the $\gamma_k$ are
distinct simple periodic orbits in $\Int M_L$ and the
$m_k\in\Z_{>0}$ are their multiplicities. We require $m_k=1$
whenever $\gamma_k$ is hyperbolic. We allow $N=0$ and write
$h$ for the singleton $\{(h,1)\}$. Put
\[
 [\alpha]=\sum_{k=1}^N m_k[\gamma_k]\in H_1(M_L;\Z),\qquad
 \deg(\alpha)=\big(x([\alpha]),y([\alpha])\big).
\]

\smallskip
\noindent\emph{Connecting the sutures.}
Attach three contact $1$-handles as in~\cite[Theorem~2.6]{KS}.
For $K=\gamma$ and then for $K=P$ take one foot on each of the
two meridional sutures on $T_K$. At $t=0$ the handle is a band.
Its two free sides replace the interiors of the two attaching
arcs in the suture. Denote the circle so obtained by
$\widehat\Gamma_K$. The third handle has one foot on
$\widehat\Gamma_\gamma$ and the other on $\widehat\Gamma_P$.
Choose both feet away from the first two bands.
Denote the connected suture by $\Gamma'$, the inclusion by
$\iota:M_L\hookrightarrow M_L'$ and the extended form by
$\lambda'_{\rm sut}$. The Reeb vector field in each handle is
vertical and tangent to the attaching faces. Hence the periodic
orbits of $\lambda'_{\rm sut}$ are precisely those of
$\lambda_{\rm sut}$.

Write $R'_\pm=R_\pm(\Gamma')$. On each of the two sides the first
two handles attach one band to each annulus joining its two boundary
circles. The third band connects the two resulting once-punctured
tori. Thus $R'_+$ and $R'_-$ are connected surfaces of genus two with
one boundary component. Let
\[
 j_\pm:H_1(R'_\pm;\Z)\longrightarrow H_1(M_L';\Z)
\]
be induced by the inclusions. We claim that $j_+$ and $j_-$ are
injective with the same image. In fact, the exact sequence of the pair
$(M_L',M_L)$ gives
\[
 0\longrightarrow H_1(M_L;\Z)\xrightarrow{\iota_*}H_1(M_L';\Z)
   \xrightarrow{\pi}\Z^3\longrightarrow0 .
\]
Here we used that $M_L$ is connected and that, relative to $M_L$,
the three handles give three $1$-cells. The components of $\pi$
count signed passages through the handles in the order of attachment.
In particular $\iota_*$ identifies $H_1(M_L;\Z)$ with $\ker\pi$.

On each $R'_\pm$ take the core circle of each original annulus and a
dual curve crossing the band attached to that annulus once. The four
curves give a basis of $H_1(R'_\pm;\Z)$ since the last band separates.
The cores, suitably oriented, map to $\iota_*[\mu_\gamma],\iota_*[\mu_P]$,
a basis of $\ker\pi$. The images of the two dual curves under
$\pi j_\pm$ can be taken to be $(1,0,0)$ and $(0,1,0)$. It follows
that both $j_\pm$ map isomorphically onto
$\pi^{-1}(\Z^2\times\{0\})$, proving the claim.

\smallskip
\noindent\emph{The differential.}
Let $((M'_L)^*,\lambda^*)$ be the completion of
$(M'_L,\Gamma',\lambda'_{\rm sut})$ described in
Subsection~\ref{subsec:floer-outline}. Choose a generic tailored
almost complex structure $J$ on $\R_s\times(M'_L)^*$
\cite[\S\S2.4, 3.1]{CGHH}. The Reeb vector field on the added
ends is $C^{-1}\partial_t$, where $C$ is the coefficient of $dt$
in the suture collar. Hence the ECH generators are exactly the
orbit sets $\alpha$ above. Their classes in $H_1(M'_L;\Z)$ are
$\iota_*[\alpha]$.

Suppose a $J$-holomorphic current in $\R_s\times(M'_L)^*$
contributes to the coefficient of $\alpha^-$ in $\partial\alpha^+$.
Truncate each punctured end of the current sufficiently far out
and project to $(M'_L)^*$. By asymptotic convergence, each
boundary loop thus obtained is homotopic in a tubular neighborhood
of the corresponding orbit to the prescribed multiple cover.
Adjoin the annuli given by these homotopies, with the multiplicities
of the current. Retracting $(M'_L)^*$ onto $M'_L$ gives a two-chain
with boundary the weighted cycle of $\alpha^+$ minus that of
$\alpha^-$. Thus $\iota_*[\alpha^+]=\iota_*[\alpha^-]$.
Injectivity of $\iota_*$ gives $\deg(\alpha^+)=\deg(\alpha^-)$.
In particular, no extension of $x,y$ over the handles is required.

\smallskip
\noindent\emph{Choice of the gluing map.}
Let $F=j_-^{-1}j_+$. Suppressing the annular neighborhood of the
suture identifies $H_1(\partial M_L';\Z)$ with the direct sum of the
first homologies of $R'_+$ and $R'_-$. The intersection form on this
direct sum is the form on the first factor minus the form on the
second. For every $v,w\in H_1(R'_+;\Z)$ the classes $(v,-Fv)$,
$(w,-Fw)$ belong to the kernel of the inclusion into $H_1(M_L';\Z)$.
By Poincar\'e--Lefschetz duality this kernel is isotropic. Hence
\[
 v\cdot w-Fv\cdot Fw=0 .
\]
Choose first any orientation-preserving identification of $R'_+$ with
$R'_-$ agreeing near their boundaries with the suture coordinates.
The mapping class group relative to the boundary of a surface with one
boundary component acts onto the integral symplectic group of its
first homology. Composing our identification with a diffeomorphism
equal to the identity near the boundary, we therefore obtain
$\psi:R'_+\to R'_-$ inducing $F$. For this choice
$K_\psi=\im(j_-\psi_*-j_+)=0$. By~\cite[Theorem~5.1]{CGH}, for
every $c\in H_1(M_L';\Z)$,
\begin{equation}\label{eq:sutured-comparison}
 \operatorname{ECH}(M_L',\Gamma',\xi',c)
 \simeq
 \operatorname{SFH}(-M_L',-\Gamma',\mathfrak s_{\xi'}+\PD(c)).
\end{equation}
Here $\xi'=\ker\lambda'_{\rm sut}$, $\mathfrak s_{\xi'}$ is the relative
$\operatorname{Spin}^c$ structure in the comparison theorem and $\PD$
denotes Poincar\'e--Lefschetz duality with its conventions.
Denote the right hand side by $V_c$. As $c$ varies over
$H_1(M'_L;\Z)$ the structures $\mathfrak s_{\xi'}+\PD(c)$ run
once through all relative $\operatorname{Spin}^c$ structures.
Thus $\bigoplus_c V_c=\operatorname{SFH}(-M'_L,-\Gamma')$.
If $c\notin\im\iota_*$, the ECH complex in class $c$ has no
generators, hence $V_c=0$ by~\eqref{eq:sutured-comparison}.

\smallskip
\noindent\emph{Removing the handles and reversing orientations.}
The cocore of each handle is a product disk. It is the product
of a cocore arc of the band with $[-1,1]$ and its boundary meets
the suture transversely in two points. Cutting along these disks
in reverse order of attachment gives
\[
 \operatorname{SFH}(-M'_L,-\Gamma')\simeq
 \operatorname{SFH}(-M_L,-\Gamma)
\]
by~\cite[Lemma~9.13]{Ju}. We record the effect of this
identification on the gradings. Starting from a diagram of the
cut manifold, the inverse operation attaches a band to the
Heegaard surface without adding attaching circles. In particular
the generators are the same. The region containing the cocore
arc of the band meets the boundary, hence has multiplicity zero
in every domain counted by the differential. The same argument
applies to periodic domains, so admissibility is preserved.

For generators $\mathbf a,\mathbf b$ take the cycle
$\epsilon(\mathbf a,\mathbf b)$ of
Subsection~\ref{subsec:floer-outline} on the cut diagram. All
its arcs lie on the attaching circles. Thus its class after the
three attachments is $\iota_*[\epsilon(\mathbf a,\mathbf b)]$.
If $\mathfrak s'$ and $\mathfrak s$ denote the assignments of
relative $\operatorname{Spin}^c$ structures on the diagrams of
$(-M'_L,-\Gamma')$ and $(-M_L,-\Gamma)$, respectively, then
\cite[Lemma~4.7]{Ju} gives
\[
 \begin{aligned}
 \mathfrak s'(\mathbf a)-\mathfrak s'(\mathbf b)
    &=\PD_{-M'_L}\big(\iota_*[\epsilon(\mathbf a,\mathbf b)]\big),\\
 \mathfrak s(\mathbf a)-\mathfrak s(\mathbf b)
    &=\PD_{-M_L}[\epsilon(\mathbf a,\mathbf b)] .
 \end{aligned}
\]
Here the subscripts specify the orientations used for duality.
By injectivity of $\iota_*$ two generators have the same relative
$\operatorname{Spin}^c$ structure before the attachments if and
only if they do afterwards. Thus every nonzero $V_c$ corresponds
to a single summand on the cut manifold.

Let $(F,\boldsymbol\alpha,\boldsymbol\beta)$ be a balanced
admissible diagram for $(M_L,\Gamma)$. Reversing the orientations
of both $M_L$ and $\Gamma$ leaves $R_+$ and $R_-$ on their
respective sides. Hence $(-F,\boldsymbol\alpha,\boldsymbol\beta)$
is a diagram for $(-M_L,-\Gamma)$. The relative
$\operatorname{Spin}^c$ structures of corresponding generators
are represented by the same vector field. With conjugate almost
complex structures a Whitney disk from $\mathbf a$ to $\mathbf b$
corresponds to one from $\mathbf b$ to $\mathbf a$. Consequently
the two differentials are transposes of each other, see
\cite[Proposition~2.14]{FJR}. Over $\F_2$ this gives, for every
relative $\operatorname{Spin}^c$ structure $\mathfrak t$,
\[
     \operatorname{SFH}(-M_L,-\Gamma,\mathfrak t)
        \simeq \operatorname{SFH}(M_L,\Gamma,\mathfrak t)^\vee .
\]

\smallskip
\noindent\emph{Comparison with the Alexander gradings.}
Take an admissible multi-pointed diagram for the oriented link $L$
on a closed surface $\Sigma$ of genus $g$, with one pair of basepoints
$w_K,z_K$ for each $K\in\{\gamma,P\}$. Deleting small open disks about
the four basepoints gives a diagram for the meridionally sutured
exterior~\cite[Proposition~9.2]{Ju}.

Fix any two generators $\mathbf a,\mathbf b$. We claim that there
exists a Whitney disk from $\mathbf a$ to $\mathbf b$ in the diagram
on the closed surface $\Sigma$. Join $\mathbf a$ to $\mathbf b$
on the $\alpha$-torus and return on the $\beta$-torus in
$\operatorname{Sym}^{g+1}(\Sigma)$. The tracks of the $g+1$ points
give a cycle in $\Sigma$. Since $H_1(S^3;\Z)=0$, the classes of all
the attaching circles together generate $H_1(\Sigma;\Z)$. By adding
loops on the two product tori we may therefore arrange that the
sum of the tracks represents zero in $H_1(\Sigma;\Z)$.

For $g=0$ the symmetric product is $S^2$. For $g\ge1$ fix
$z_0\in\Sigma$ and change the basepoint of the loop to
$[z_0,\ldots,z_0]$ by joining $z_0$ to each point of $\mathbf a$
and retracing these paths at the end. The resulting loop lifts
to a loop in $\Sigma^{g+1}$, since a permutation of the tracks
does not affect the common endpoint $z_0$. The homomorphisms on
fundamental groups induced by the $g+1$ coordinate inclusions
followed by the quotient map to the symmetric product are all
equal. Their common image is abelian since distinct factors commute
and $g+1\ge2$. Hence the class of the loop in the symmetric product
depends only on the sum of the homology classes of the lifted
tracks, which is zero. In either case the loop is null-homotopic,
proving the claim. No holomorphic representative is required.

Let $\mathcal D$ be the domain of such a Whitney disk. The difference
of the Alexander gradings of $\mathbf a$ and $\mathbf b$ is
represented in $H_1(M_L;\Z)$ by
\[
 \sum_{K\in\{\gamma,P\}}
 \big(n_{z_K}(\mathcal D)-n_{w_K}(\mathcal D)\big)[\mu_K] .
\]
Here $n_z$ denotes the local multiplicity at $z$. To compare with
the difference cycle above, take the boundary of $\mathcal D$ on the
punctured diagram. Each deleted disk contributes its boundary with
coefficient the local multiplicity, and the two circles belonging
to the same component give opposite meridians. This gives the displayed
class up to a common sign. In particular, reversing one component
interchanges its two basepoints and reverses its positive meridian,
so both signs in the corresponding product change
\cite[Equations~(3)--(4) and Lemma~2.1]{OS}. The cycle
$\epsilon(\mathbf a,\mathbf b)$ is unchanged when the orientation
of the Heegaard surface is reversed since the order of the two
families of attaching circles is unchanged. A change of orientation
in the duality map changes both meridian coordinates by the same sign.

For $m,n\in\Z$ set $a_{m,n}=m[\mu_\gamma]+n[\mu_P]$ and
$r(m,n)=\dim_{\F_2} V_{\iota_*a_{m,n}}$. By~\eqref{eq:sutured-comparison}
this is the rank of sutured ECH in bidegree $(m,n)$. The empty
set is the only generator of bidegree $(0,0)$ by
Lemma~\ref{lem:meridians}, so $r(0,0)=1$. Let $A_*$ be the
Alexander grading of the summand corresponding to $V_0$.
For every $(m,n)$ with $r(m,n)>0$, denote by $A_{m,n}$ the
Alexander grading corresponding to $V_{\iota_*a_{m,n}}$. The
difference of its label in~\eqref{eq:sutured-comparison} and
the label of $V_0$ is $\PD(\iota_*a_{m,n})$. By the two formulas
for differences of relative $\operatorname{Spin}^c$ structures
and the calculation on the punctured diagram, this gives
\[
  \iota_*a_{m,n}
     =\delta\,\iota_*\left(\sum_{K\in\{\gamma,P\}}
       \big((A_{m,n})_K-(A_*)_K\big)[\mu_K]\right),
\]
where $\delta\in\{1,-1\}$ depends only on the conventions for
duality and for the difference cycle. By injectivity of $\iota_*$
we obtain $A_{m,n}=A_*+\delta(m,n)$. Consequently
\[
 V_{\iota_*a_{m,n}}\simeq
   \left(\bigoplus_{d\in\Z}\widehat{\operatorname{HFL}}_d
               \big(L,A_*+\delta(m,n)\big)\right)^\vee
 \qquad\text{for all }(m,n)\in\Z^2 .
\]
Here we forget the Maslov grading $d$. The formula includes the
zero summands, since every nonzero Alexander summand occurs in
the comparison and the map $(m,n)\mapsto A_*+\delta(m,n)$ is
injective. By central symmetry of the ranks, putting $A_0=\delta A_*$
gives $r(m,n)=h(A_0+(m,n))$ for every $(m,n)$, with $h$ as in
Subsection~\ref{subsec:floer-outline}.

\subsection{The fibered cone and the self-linking number}

\begin{proof}[Proof of Proposition~\ref{prop:surface}]
Trivialize the disk open book at $\gamma$ relative to its binding as
in Section~\ref{subsec:braids}. The orbit $P$ gives a closed braid
$\beta$ on $p$ strands. Let us justify the use of
\eqref{eq:bennequin} for this particular braid and contact form.

Identify the disk open book with the standard one, preserving the
binding and page orientations. By composing with a page diffeomorphism
equal to the identity near the binding we can assume that the image
braid is positively transverse to $\ker\lambda_0$. Indeed, in the
standard model with page coordinate $\theta=\arg z_2/(2\pi)$ the braid
lies over a compact subdisk in the $z_1$-coordinate. On this subdisk
apply $z_1\mapsto\epsilon z_1$ and extend to a diffeomorphism of the
page fixed near its boundary. Along each strand parametrized by
$\theta$, the value of $\lambda_0$ on the new velocity tends uniformly
to $\pi$ as $\epsilon\to0$. The braid is still positively transverse
to the transported contact form $\lambda_1$ and its writhe is unchanged.

Put $\eta_s=(1-s)\lambda_0+s\lambda_1$, $0\leq s\leq1$. In a
sufficiently small common binding collar both forms are positive on
the longitudinal direction. Choose a smooth nondecreasing function
$h$ of the radial coordinate $r=|z_2|$, equal to $r^2$ near zero and
one outside this collar. The form $h\,d\theta$ extends smoothly over
the binding. The coefficient of $C$ in
$(\eta_s+Ch\,d\theta)\wedge d(\eta_s+Ch\,d\theta)$ is
\[
 h\,d\theta\wedge d\eta_s+h'\eta_s\wedge dr\wedge d\theta .
\]
It is positive off the binding by page positivity and the choice of
collar, and at the binding by $d(r^2d\theta)=
\pi^{-1}d\operatorname{Re}z_2\wedge d\operatorname{Im}z_2$.
There is no quadratic term. By compactness one $C>0$ works for all
$s$. At $s=0,1$ every nonnegative value of $C$ works. Increasing
$C$ at $s=0$, varying $s$ and then decreasing $C$ at $s=1$ gives a
path of contact forms positive on the braid throughout. The
self-linking number is constant along this path, as one sees by
choosing nonvanishing sections over a fixed Seifert surface
continuously in the parameter. Thus the standard braid formula applies.

For $p=1$ the knot $P$ is an unknot, hence fibered,
and~\eqref{eq:bennequin} gives $\slk(P)=-1$. The construction of the
surface in the filling at the end of the proof applies also in this case.

Suppose from now on that $p\geq2$. Put
$\mathcal S=\{(i,j)\in\Z^2\mid r(i,j)\ne0\}$. We first determine the
part of $\mathcal S$ in the region $i<p$, $j\leq0$, as well as
its intersection with $i=0$. By Lemma~\ref{lem:meridians} every
generator has $i\geq0$. The only simple orbit with first coordinate
zero is $h_P$. Since it is hyperbolic, the only orbit sets in $i=0$
are the empty set and $h_P$, of degrees $(0,0)$ and $(0,1)$.
In an orbit set with $0<i<p$ every constituent has first coordinate
less than $p$. Each such constituent other than $h_\gamma$ contributes
strictly positively to $j$. Thus the only generator with $0<i<p$ and
$j\leq0$ is $h_\gamma$ itself, of degree $(1,0)$. In each of these
three bidegrees the chain group is one-dimensional. Its differential
squares to zero and hence vanishes. All three ranks are one.

\smallskip
\noindent\emph{The extremal gradings.}
We now use the original smooth blow-up $M_L$, identified as in
Section~\ref{subsec:meridional-sutures} with the sutured manifold
after rounding the corners of its modified collars. Denote by $\|\cdot\|_T$ the Thurston seminorm on
$H^1(M_L;\R)$, using Poincar\'e--Lefschetz duality. For $(u,v)\in\R^2$
set
\[
 \mathcal W(u,v)=\max_{(i,j)\in\mathcal S}(ui+vj)
                  -\min_{(i,j)\in\mathcal S}(ui+vj).
\]
This quantity is unaffected by the translation of the gradings.
Since $\lk(P,\gamma)>0$, $L$ is nonsplit and no component bounds
a disk disjoint from the other. The norm formula
\cite[Theorem~1.1]{OS} and central symmetry give
\begin{equation}\label{eq:floer-width}
 \|ux+vy\|_T=\mathcal W(u,v)-|u|-|v| .
\end{equation}
The fibration $\Pi$ represents $x$ and its fiber has Euler
characteristic $1-p$. By~\cite[Theorem~3]{Th} it minimizes the norm.
Thus $\mathcal W(1,0)=p$ and the largest first coordinate is $p$.
Reflecting the column $i=0$ about the center of symmetry we find
that the column $i=p$ consists of two points $(p,b),(p,b+1)$ of
rank one, for some $b\in\Z$.

We claim that $b>0$. Write $E(X,Y)$ for the graded Euler polynomial
of $\widehat{\operatorname{HFL}}(L)$ in the translated gradings. The
variables $X,Y$ correspond to $\mu_\gamma,\mu_P$, respectively.
By~\cite[Equation~(1)]{OS},
\begin{equation}\label{eq:floer-euler}
 E(X,Y)\doteq (1-X)(1-Y)\Delta_L(X,Y),
\end{equation}
where $\doteq$ denotes equality up to a signed monomial. Reducing
the coefficients modulo two replaces the Euler characteristics by
the ranks modulo two. Evaluating at $X=1$ now shows that
$\sum_i r(i,j)$ is even for every $j$. If $b<0$, the row $j=b$
contains only $(p,b)$, of rank one. If $b=0$, the row $j=0$
consists of $(0,0),(1,0),(p,0)$, each of rank one. Both cases are
impossible, as claimed.

Put $D=b+1$. The symmetry is $(i,j)\mapsto(p-i,D-j)$.
The minimum of $j$ is zero, so the maximum is $D$. We have now
determined all the extremal bidegrees, each of rank one,
\[
\begin{array}{c|cc@{\qquad}c|cc}
 i=0 &(0,0)&(0,1) & i=p &(p,D-1)&(p,D)\\
 j=0 &(0,0)&(1,0) & j=D &(p-1,D)&(p,D).
\end{array}
\]

\smallskip
\noindent\emph{The fibered classes.}
For $u,v\geq0$ the maximum and minimum defining the width are
attained at $(p,D)$ and $(0,0)$. Hence
\begin{equation}\label{eq:common-cone}
 \|ux+vy\|_T=(p-1)u+(D-1)v\qquad (u,v\geq0).
\end{equation}
We need this equality on an open neighborhood of the segment joining
$x$ to $y$. Suppose $v>0$ and $-v/p<u<0$. Any two consecutive rows
are strictly ordered by the functional $ui+vj$ since $p|u|<v$.
Its minimum and maximum are therefore attained at $(1,0)$ and
$(p-1,D)$, giving $\mathcal W(u,v)=(p-2)u+Dv$. Similarly if $u>0$
and $-u/D<v<0$, the extremal points are $(0,1)$ and $(p,D-1)$ and
$\mathcal W(u,v)=pu+(D-2)v$. Substitution in~\eqref{eq:floer-width}
proves the required extension of~\eqref{eq:common-cone}.

Since $p-1,D-1>0$, the seminorm is positive on the segment. Its
linearity on this open neighborhood puts the whole segment in the
open cone over the relative interior of a single top-dimensional face
of the Thurston ball. If the seminorm has a kernel, the same description
is obtained by taking the inverse image of the corresponding cone in
the quotient. The exterior is irreducible since $L$ is nonsplit.
The class $x$ is fibered, so by~\cite[Theorem~5]{Th} the integral
class $y$ is fibered. A fiber $S$ is connected since $y$ is primitive.

On $(\mu_\gamma,\ell_\gamma)$ the class $y$ has values $(0,p)$.
The image of $\pi_1(T_\gamma)$ in $\pi_1(\R/\Z)$ has index $p$,
so $S\cap T_\gamma$ consists of $p$ meridians, cyclically permuted
by the monodromy. Cap them by disks and extend the monodromy across
the disks. The mapping torus of these disks is a solid torus with
meridian $\mu_\gamma$. This is exactly the filling that recovers
the exterior of $P$. On $(\mu_P,\ell_P)$ the values are $(1,0)$,
so the capped fiber has one boundary component of slope $\ell_P$.
It is a fiber surface for $P$ and has genus $g(P)$ by norm minimization
(with the disk case immediate). Thus
\begin{equation}\label{eq:genus-link-exterior}
 b=D-1=\|y\|_T=-\chi(S)=2g(P)-1+p .
\end{equation}

\smallskip
\noindent\emph{The writhe of the braid.}
Let $M_\beta(Y)$ denote the reduced Burau matrix of $\beta$. All
$p$ strands belong to $P$, so all puncture meridians have the same
variable $Y$. Morton's formula~\cite[Theorem~1]{Mor} gives
\[
 E(X,Y)\doteq(1-X)(1-Y)\det(I-XM_\beta(Y)).
\]
To specify the convention take a basepoint on the boundary of the
punctured page and let $u$ be the loop obtained by following it once
around the pages in the positive direction. If $a_i$ is a positive
meridian of a puncture, its transport is $u^{-1}a_i u$ in the
mapping torus. Thus $u$ represents $\mu_\gamma$ and has variable
$X$. A positive braid generator has reduced determinant $-Y$.
For instance a single positive crossing on two strands gives
$\det(I-XM_\beta(Y))=1+XY$.

The constant and leading coefficients in $X$ of this determinant
are $1$ and $(-1)^{p-1}(-Y)^{w(\beta)}$, respectively, since the
writhe $w(\beta)$ is the exponent sum. After multiplication by
$(1-X)(1-Y)$ the two $Y$-exponents in the last column differ from
the corresponding exponents in the first column by $w(\beta)$.
This difference is unchanged by multiplication by a monomial.
All four extremal groups have rank one, so each contributes a nonzero
Euler characteristic. Comparing the columns $i=0,p$ gives $w(\beta)=b$.
It follows from~\eqref{eq:bennequin} and~\eqref{eq:genus-link-exterior}
that
\[
 \slk(P)=w(\beta)-p=2g(P)-1 .
\]

\smallskip
\noindent\emph{The surface in the filling.}
We now include $p=1$. The tight contact structure $\xi=\ker\lambda$
on $S^3$ has zero Giroux torsion. By~\cite[Corollary~1.2 and
Theorem~1.6]{EVHM} the fibered knot type of $P$ supports $\xi$ and
the transverse representative realizing the Bennequin bound is unique
up to transverse isotopy. By contact isotopy extension we may take the
binding to be the given transverse knot $P$. Fix a supporting form
$f\lambda$ with $f:S^3\to(0,+\infty)$ smooth and a page $\Sigma$.

Use the Liouville flow to identify the punctured filling with
$(-\infty,0]\times S^3$, with primitive $e^s\lambda$. For a constant
$C>\max_{S^3}\log f$ the graph of $\log f-C$ over $\Int\Sigma$
is symplectic since the pullback of $d(e^s\lambda)$ is
$e^{-C}d(f\lambda)$. To make the surface cylindrical choose a collar
$\iota:\R/\Z\times[0,r_0]\to\Sigma$ with $\iota(t,0)$ parametrizing
$P$ positively and $r$ increasing into $\Sigma$. Thus $dt\wedge dr$
is positive. Decrease $r_0$ so that $\beta_0=\iota^*(f\lambda)$
satisfies $\beta_0(\partial_t)>0$ throughout the collar.

Choose smooth nonnegative functions $a_1,a_2$ on $[0,1]$ with
$a_1+a_2>0$, $a_1=0$ near $0$, $a_2=0$ near $1$ and
$\int_0^1 a_1(v)\,dv=r_0$. Set
\[
 r(v)=\int_0^v a_1(w)\,dw,\qquad b(v)=\int_v^1 a_2(w)\,dw .
\]
Increase $C$ so that $C>\max\log f+b(0)$. Replace the graph over
the collar by the image of
\[
 (t,v)\longmapsto
 \big(\log f(\iota(t,r(v)))-C+b(v),\,\iota(t,r(v))\big).
\]
The pullback of the symplectic form on $(\partial_t,\partial_v)$ is
\[
 e^{b(v)-C}\big(a_1(v)d\beta_0(\partial_t,\partial_r)
                         +a_2(v)\beta_0(\partial_t)\big)>0 .
\]
Indeed $d\beta_0$ is positive for $r>0$, and $a_2>0$ wherever $r=0$.
The path $(r(v),b(v))$ is embedded by monotonicity and $a_1+a_2>0$.
Near $v=1$ the surface agrees with the graph. Near $v=0$ it lies in
the cylinder over $P$ and hence extends smoothly in this cylinder up
to $s=0$. The extension is symplectic since $\lambda$ is positive on
$P$. The resulting compact embedded surface has the genus of $\Sigma$,
namely $g(P)$, and is cylindrical near its boundary.
\end{proof}

\section{A continuation argument for curves with one positive puncture}
\label{sec:continuation}

Let $W\subset\C^2$ be a compact star-shaped domain, equipped with the
restriction $\Lambda$ of the radial Liouville form. We identify
$(\partial W,\Lambda|_{\partial W})$ with $(S^3,\lambda)$ and assume
throughout this section that $\lambda$ is nondegenerate. We denote by
$\widehat W$ the completion of $W$ obtained by attaching
$[0,+\infty)\times S^3$ to $\partial W$. We still write $\Lambda$ for
the extension of this form to $\widehat W$ given by $e^s\lambda$ on the
end, where $s$ denotes the first coordinate. Fix an $\R$-invariant
almost complex structure $J_\infty$ on $\R\times S^3$ satisfying
\[
 J_\infty\partial_s=X_\lambda,\qquad J_\infty\xi=\xi,\qquad
 d\lambda(\cdot,J_\infty\cdot)|_{\xi\times\xi}
 \ \text{is a Riemannian metric on }\xi .
\]
Here and below $\xi=\ker\lambda$.

\begin{proposition}\label{prop:continuation}
Let $P$ be a simple periodic orbit satisfying $\nu=\CZ(P)\ge 3$. Suppose
that $P$ bounds a compact connected embedded symplectic surface of genus $g$
in $W$, cylindrical near its boundary. Given $z\in S^3\setminus P$, there
exists a connected finite-energy $J_\infty$-holomorphic curve in
$\R\times S^3$, of genus at most $g$, with positive $d\lambda$-area and
precisely one positive puncture, asymptotic to $P$. Moreover, one of the
following holds.
\begin{enumerate}[label=\textup{(\roman*)}]
\item The curve has at least one negative puncture.
\item The curve has no negative punctures and passes through $(0,z)$.
\end{enumerate}
\end{proposition}

Fix $P$ and $z$ as in the statement. We shall prove~(ii) under the
assumption that there is no curve as in~(i). Let $F\subset W$ be the
given symplectic surface. By the assumption near $\partial F=P$,
\[
 \widehat F=F\cup\big([0,+\infty)\times P\big)\subset\widehat W
\]
is a smooth embedded symplectic surface without boundary. Choose
$R_*>0$ and a $d\Lambda$-compatible almost complex structure $J_*$ on
$\widehat W$ such that $\widehat F$ is $J_*$-holomorphic and
$J_*=J_\infty$ on $[R_*,+\infty)\times S^3$. To make this choice, first
choose compatible complex structures on $T\widehat F$ and on its
symplectic orthogonal, agreeing with $J_\infty$ on the respective
summands along the cylinder near infinity. Extend the associated
metric to $\widehat W$, keeping the metric of $J_\infty$ near infinity,
and apply symplectic polar decomposition.

We shall show that for every $S>R_*+2$ there is a $J_*$-holomorphic
curve in $\widehat W$ through $(S,z)$, of genus at most $g$, with a
single puncture, positive and asymptotic to $P$. For this purpose we
move a point on $\widehat F$ at height $S$ along a path ending at
$(S,z)$. Even if we start with an embedded curve, we have to allow for
a drop in genus and for the appearance of critical points of the maps
parametrizing the curves. The first difficulty will be dealt with by
considering all genera $h\in\{0,\ldots,g\}$ simultaneously. To deal
with the second we adapt the argument of Shevchishin for closed
curves~\cite[Section~4]{Sh}, following~\cite[Sections~7.3--7.4]{ST}.
We explain in detail how the incidence condition and the positive
puncture enter this argument. The only cokernels that we need to
consider at critical points of the projection to the path parameter
have real dimension one, cf.~\cite[Remark~7.5]{ST}.

\subsection{The incidence constraint}\label{subsec:incidence}

Fix $S>R_*+2$ and choose a smooth path $[0,1]\ni t\mapsto z_t\in S^3$
such that $z_0\in P$ and $z_1=z$. Set
\[
 q_t=(S,z_t),\qquad U=(S-1,S+1)\times S^3,\qquad R=S+1 .
\]
In the argument at this fixed height we consider $d\Lambda$-compatible
almost complex structures $J$ on $\widehat W$ which agree with $J_*$
on $\widehat W\setminus U$. The perturbation of $J_*$ will be chosen
independently of $t$. In particular, we impose no genericity assumption
on $J_\infty$.

For each $h\in\{0,\ldots,g\}$ fix a closed connected oriented surface
$\Sigma$ of genus $h$ with a point $p_\infty\in\Sigma$ and write
$\dot\Sigma=\Sigma\setminus\{p_\infty\}$. Given $J$ as above and
$t\in[0,1]$, denote by $\mathcal M_h(J,t)$ the set of equivalence
classes $[j,u,a]$ of triples consisting of a positive complex structure
$j$ on $\Sigma$, a finite-energy $J$-holomorphic map
$u:(\dot\Sigma,j)\to\widehat W$ and a point $a\in\dot\Sigma$, such that
$p_\infty$ is a positive puncture asymptotic to the unparametrized
orbit $P$ and $u(a)=q_t$. We identify $(j,u,a)$ with
$(\phi^*j,u\circ\phi,\phi^{-1}(a))$ for every orientation-preserving
diffeomorphism $\phi$ of $\Sigma$ fixing $p_\infty$. The equations,
written in local coordinates for the incidence condition, are
\begin{equation}\label{eq:incidence}
 \mathcal F(J,t,j,u,a)
 =\left(\tfrac12(du+J(u)\circ du\circ j),\,u(a)-q_t\right)=0 .
\end{equation}
By~\cite[Theorem~6.19]{W2} every such $u$ is somewhere injective.
Indeed, the degree of a covering would be the multiplicity at the
unique puncture of the covering map, and $P$ is simple.

\smallskip
\noindent\emph{Asymptotic conditions and the index.}
Write $T=\A(P)$ and choose $x_P:\R/\Z\to S^3$ parametrizing $P$ with
$\dot x_P=TX_\lambda(x_P)$. In a holomorphic cylindrical coordinate
$(s',t')\in[0,+\infty)\times\R/\Z$ at $p_\infty$ we use reference maps
\[
 u_{c,\theta_0}(s',t')=(Ts'+c,x_P(t'+\theta_0)),\qquad
 (c,\theta_0)\in\R\times\R/\Z .
\]
Both constants are free. Choose a translation invariant metric on the
target end. A section representing the difference between $u$ and its
reference map in exponential coordinates belongs on a sufficiently
shortened end to $W^{k,p_0}_\eps$, i.e.\ its product with
$e^{\eps s'}$ belongs to $W^{k,p_0}$. We take $2<p_0<\infty$ and
choose $\eps$ sufficiently small, with
\[
 0<\eps<\min\{2\pi,\dist(0,\Spec A_P)\},
\]
where $A_P$ is the contact asymptotic operator along $x_P$, in the
convention that the asymptotic differential operator on the contact
planes is $\partial_{s'}-A_P$. Nondegeneracy of $P$ allows this choice.
We use the asymptotic and Fredholm results of~\cite[Sections~6 and~7]{W2}.
On the compact part of the domain we use the ordinary $W^{k,p_0}$
norms. For the first component of the target of~\eqref{eq:incidence}
we use $W^{k-1,p_0}_\eps$.

Trivialize the tangent bundle of the target along the end of $u$ by
the complex line spanned by $\partial_s,J_\infty\partial_s$ and a
global unitary frame of $\xi$. The corresponding relative first Chern
number is zero. Indeed, choose a smooth capping map of a disk for $P$
in a slice of the end. The frame along $P$ extends over the disk
by pulling back the above frame on the end. The absolute first Chern
number on the capped surface vanishes since $\widehat W$ is contractible.
Allowing $j$ to vary and dividing out by reparametrizations gives
Fredholm index $d=-\chi(\dot\Sigma)+\nu$ before introducing $a$. The
choice of $a$ adds two real dimensions and $u(a)=q_t$ imposes four
real equations. Thus, for fixed $J,t$ the indices before and after
imposing the marked point constraint are, respectively,
\begin{equation}\label{eq:incidenceindex}
 d=2h-1+\nu,\qquad I=d-2=2h-3+\nu .
\end{equation}
In particular $0\le I\le I_*:=2g-3+\nu$. For the evaluations of jets
below we fix integers $\ell,k$ satisfying
\[
 \ell=\max\{3,1+\lfloor (I_*+1)/2\rfloor\},\qquad
 k\ge\ell+I_*+6 .
\]

\smallskip
\noindent\emph{Local slices.}
We use local Teichm\"uller slices for the domain on which the complex
structure is fixed on disjoint coordinate disks about $p_\infty$ and
the finitely many points where derivatives are evaluated,
see~\cite[Lemma~3.4]{W1}. These points may vary in the disks. Coincident
points are treated as a single point. For $h\ge1$ the automorphism group
of the punctured Riemann surface is finite. An automorphism preserving
$u$ fixes every injective point, hence is the identity.

For $h=0$ identify $\dot\Sigma$ with $\C$ and put $p_\infty=\infty$.
Choose two distinct regular injective points away from the marked
point and the points where jets are evaluated. By an affine
reparametrization put them at $0,1$ and require $u(0),u(1)$ to lie in
two fixed small disks of real dimension two, transverse to the
respective branches of $u$. These four conditions cut out a local
slice. Indeed, the map taking an affine vector field to its pair of
values at $0,1$ is an isomorphism. Thus one can correct any variation
to lie in the slice by adding an infinitesimal affine
reparametrization, moving $a$ and any other labeled points by the
inverse reparametrization. At a solution this correction does not
affect the linearized equations.

We shall use countably many such charts. The spaces of configurations
of finitely many ordered distinct points over Teichm\"uller space are
second countable, and the Sobolev spaces above are separable. In genus
zero the transverse disks can be taken to be coordinate slices at
rational values of two coordinates in a countable collection of
coordinate boxes in $\widehat W$. Indeed, one of the coordinate
projections to a real plane restricts to a local diffeomorphism on a
sufficiently small embedded patch. We work in the individual charts,
so that we never have to differentiate changes of charts involving
composition of Sobolev maps with varying reparametrizations.

\subsection{The normal operator with a marked point}

Fix $[j,u,a]\in\mathcal M_h(J,t)$. Let $L=D_{(j,u,a)}\mathcal F$
in a slice, keeping $J$ and $t$ fixed. The linearization of the second
component is
\[
 (\dot j,v,\dot a)\longmapsto v(a)+du(a)\dot a .
\]
Denote by $T'\subset u^*T\widehat W$ the smooth complex line subbundle
obtained by extending $\im du$ across the critical points and set
$N=u^*T\widehat W/T'$. The zeros of $du$ are isolated and lie in a
compact subset of $\dot\Sigma$, by the asymptotics at $p_\infty$. Put
\[
 m=Z(du)=\sum_{b\in\dot\Sigma\,:\,du(b)=0}\operatorname{ord}_b(du).
\]
Choose a complex splitting of the quotient map onto $N$. With the
variation of $j$ included in the tangent part, the linearization of
the first equation before adding $a$ has the form
\[
 \begin{pmatrix}D_T&B_0\\0&D_N\end{pmatrix},\qquad
 \coker D_T=0,\qquad \dim_\R\ker D_T=2m,\qquad \ind D_N=d-2m .
\]
Here the tangent part is taken modulo infinitesimal automorphisms.
These assertions follow from~\cite[Lemmas~3.14--3.15 and Theorem~3]{W1}.
The zero in the lower left block follows from reparametrization
invariance at regular points and smooth extension of the tangent
line. In genus zero we can take the quotient before imposing the two
transverse disk conditions, by the description of the slice above.
Elliptic regularity gives the same kernel and cokernel dimensions at
the Sobolev orders used here. On the cylindrical end one conjugates by
the weight and applies interior estimates on overlapping strips of
fixed length, treating the two asymptotic constants separately.

We claim that
\[
 \ker D_T\oplus T_a\dot\Sigma\longrightarrow T'_a,\qquad
 ((\dot j,v),\dot a)\longmapsto v(a)+du(a)\dot a
\]
is onto, where the pair is represented before taking the quotient,
with the corresponding correction of $\dot a$. If $du(a)\ne0$ it
suffices to vary $\dot a$. Suppose $du$ vanishes to order $k_0\ge1$
at $a$. Fix a holomorphic coordinate $\zeta$ centered at $a$. For
each $1\le j_0\le k_0$ and $b_{j_0}\in\C$ consider the principal part
\begin{equation}\label{eq:principalparts}
 b_{j_0}\zeta^{-j_0}\partial_\zeta .
\end{equation}
Let $Y$ be the real vector field with this $(1,0)$-part, multiplied
by a smooth cutoff supported in the disk and equal to one near $a$.
On the punctured disk the variation $(\mathcal L_Yj,du\,Y)$ solves
the linearized equation by reparametrization invariance. The variation
of $j$ vanishes near $a$ since $Y$ is holomorphic there off $a$.

To check that the map variation extends smoothly, take a complex
connection on $T\widehat W$ whose mixed torsion vanishes. One obtains
such a connection by prescribing
$\nabla_{\bar Z}Y'=[\bar Z,Y']^{1,0}$ for vector fields $Z,Y'$ of type
$(1,0)$, using the conjugate prescription and completing the connection
on the remaining types. Since $u$ is holomorphic, the two sections
$\nabla_{\bar\zeta}u_\zeta$ and $\nabla_\zeta u_{\bar\zeta}$ agree and
have opposite types. Hence both vanish. In a holomorphic frame for the
resulting $\bar\partial$-operator on $u^*T^{1,0}\widehat W$ we obtain
$u_\zeta=\zeta^{k_0}e(\zeta)$ with $e(0)\ne0$. Thus $du\,Y$ extends
smoothly, and for $j_0=k_0$ its value at $a$ is represented by
$b_{k_0}e(0)$. This value can be prescribed arbitrarily in $T'_a$.
It is unaffected by any smooth infinitesimal reparametrization used to
put the variation in the slice. This proves the claim.

Define $D_N^a v_N=(D_Nv_N,v_N(a))$, with value constraint in $N_a$.
Denote by $K_T$ the subspace of $\ker L$ consisting of variations
with zero normal component. We obtain
\begin{equation}\label{eq:normalmarked}
 \begin{gathered}
 \ind D_N^a=I-2m,\qquad \coker L\simeq\coker D_N^a,\qquad
 \dim_\R K_T=2m,\\
 0\longrightarrow K_T\longrightarrow\ker L
 \longrightarrow\ker D_N^a\longrightarrow0 .
 \end{gathered}
\end{equation}
Indeed, the two real parameters in $\dot a$ and the two tangent
constraints cancel by the claim. Given $v_N\in\ker D_N^a$, first solve
the tangent equation with right hand side $-B_0v_N$ and then correct
its tangent value at $a$ using the claim. The same argument for
inhomogeneous data shows that projection onto the two normal outputs
induces the asserted isomorphism of cokernels. In particular every
functional annihilating $\im L$ factors through these two outputs.

\subsection{An estimate for zeros of the adjoint}
\label{subsec:adjoint}

Let $K_{\dot\Sigma}$ denote the canonical line bundle of
$(\dot\Sigma,j)$. We represent a functional annihilating $\im D_N^a$
by a pair $(\psi,\eta_a)$, with $\psi$ a section of
$K_{\dot\Sigma}\otimes N^*$ and $\eta_a:N_a\to\R$ real linear,
using the pairing specified in the proof below.

\begin{lemma}\label{lem:adjoint}
If $(\psi,\eta_a)$ is a nonzero element of the annihilator of
$\im D_N^a$, then $\psi$ has isolated zeros on
$\dot\Sigma\setminus\{a\}$ and their number, counted with multiplicity,
satisfies
\begin{equation}\label{eq:adjointbound}
 Z(\psi\vert_{\dot\Sigma\setminus\{a\}})
 \le m+1-\lceil\nu/2\rceil\le m-1 .
\end{equation}
In particular $L$ is onto whenever $u$ is immersed.
\end{lemma}

\begin{proof}
Consider first the operator $D_N^a$ with domain $W^{1,p_0}_\eps(N)$
and target $L^{p_0}_\eps(\Lambda^{0,1}T^*\dot\Sigma\otimes N)\oplus N_a$.
The point evaluation is continuous since $p_0>2$. With
$p_0'=p_0/(p_0-1)$, we identify the dual of this target with pairs
$(\psi,\eta_a)$ as above, $\psi\in L^{p_0'}_{-\eps}(K_{\dot\Sigma}\otimes N^*)$,
via the real pairing
\begin{equation}\label{eq:realpair}
 \langle(\psi,\eta_a),(H,h_a)\rangle
 =\operatorname{Re}\left(\frac i2\int_{\dot\Sigma}\psi\wedge H\right)
       +\eta_a(h_a).
\end{equation}
Here the contraction with the $N$-valued $(0,1)$-form $H$ is
complex bilinear. By elliptic regularity and invariance of the Fredholm index under
increase of Sobolev order, the dimension of the cokernel is the same
as in~\eqref{eq:normalmarked}. Since the higher order target is dense
in the one just considered, restriction is injective on annihilators
and consequently is an isomorphism.

Fix a nonzero pair as in the statement. If $\psi$ vanished identically
then $\eta_a$ would vanish since $v_N(a)$ can be prescribed freely for
smooth compactly supported $v_N$. Away from $a$ the section $\psi$
is a smooth solution of the adjoint equation. By the similarity
principle all its zeros there are isolated and of positive order.

\smallskip
\noindent\emph{The contribution of the marked point.}
In a holomorphic coordinate $\zeta$ centered at $a$ and a smooth
complex frame write $\psi$ also for its coefficient. Testing the
annihilator on compactly supported sections gives an equation of the
form
\[
 \partial_{\bar\zeta}\psi+B\psi+C\bar\psi=c\,\delta_a
\]
in distributions, for smooth functions $B,C$ and a constant $c\in\C$.
Here $\delta_a$ is the Dirac mass. Consequently $v=\zeta\psi$ solves
\[
 \partial_{\bar\zeta}v+Bv+C(\zeta/\bar\zeta)\bar v=0 .
\]
The coefficients are bounded. Starting with $v\in L^{p_0'}_{\rm loc}$,
interior estimates give $v\in W^{1,p_0'}_{\rm loc}$ and hence
$v\in L^q_{\rm loc}$ for some $q>2$. Applying the same estimates once
more gives $v\in W^{1,q}_{\rm loc}$. Let $f\in W^{1,q}_{\rm loc}$
solve the local $\partial_{\bar\zeta}$-equation with right hand side
$B+C(\zeta/\bar\zeta)\bar v/v$ where $v\ne0$, extended by $B$ at the
zeros. Then $e^f v$ is holomorphic and $e^f$ has winding zero on every
sufficiently small circle about the origin. In particular the winding
$\wind_a\psi$ on such a circle oriented counterclockwise is well-defined
and satisfies $\wind_a\psi\ge-1$.

\smallskip
\noindent\emph{The contribution of the positive puncture.}
Use the cylindrical frame on $T\dot\Sigma$ and the frame at infinity
specified in Subsection~\ref{subsec:incidence} on $u^*T\widehat W$.
The frames on $T'$ and $N$ are induced at infinity by the splitting
into the cylindrical and contact directions. The complex linear map
$du:T\dot\Sigma\to T'$ has $m$ zeros counted with multiplicity and
has winding zero at the puncture in these frames. Since
$c_1(T\dot\Sigma)=\chi(\dot\Sigma)=1-2h$ and
$c_1(u^*T\widehat W)=0$, the relative Chern numbers satisfy
\[
 c_1(T')=1-2h+m,\qquad c_1(N)=2h-1-m,\qquad
 c_1(K_{\dot\Sigma}\otimes N^*)=m .
\]

To compute the winding of $\psi$ at infinity trivialize
$K_{\dot\Sigma}$ by $ds'+i\,dt'$ and write $C_0$ for complex
conjugation in the chosen frame. The operator
$2(D_N\,\cdot)(\partial_{s'})$ is asymptotic to $\partial_{s'}-A_P$.
With the real pairing~\eqref{eq:realpair}, the asymptotic equation for
$C_0\psi$ is $\partial_{s'}(C_0\psi)+A_PC_0\psi=0$. Thus
$\widehat\psi=e^{-\eps s'}\psi$ solves a Cauchy--Riemann type equation
whose asymptotic operator, in the same sign convention as $A_P$, is
\[
 -C_0A_PC_0-\eps .
\]
We have $\widehat\psi\in L^{p_0'}$ on the end. On each unit strip
sufficiently far out the $W^{1,p_0}$ norm is bounded by a constant
times the $L^{p_0'}$ norm on the strip enlarged by one on each side,
by interior elliptic estimates. The constant is independent of the
strip. Since $p_0'<p_0$, summation over integer translates gives
$\widehat\psi\in W^{1,p_0}$ on a shortened end.

By~\cite[p.~362, equation~(2.6)]{W1}, the leading eigenvalue for
$\widehat\psi$ is negative. Write it as $-\sigma-\eps$ with
$\sigma\in\Spec A_P$. We have $\sigma>-\eps$, hence $\sigma>0$ by
the choice of $\eps$. The corresponding eigenfunction of $A_P$ has
winding at least $\lceil\nu/2\rceil$. Complex conjugation reverses
the winding and the positive weight does not affect it. Thus, with
$\wind_\infty$ computed in the direction of increasing $t'$,
\[
 \wind_\infty\psi\le-\lceil\nu/2\rceil .
\]
Apply the relative zero count to the surface obtained by truncating
the positive end and deleting a small disk about $a$. The induced
boundary orientation is the positive $t'$-orientation at the end and
the clockwise orientation about $a$. Hence
\[
 Z(\psi\vert_{\dot\Sigma\setminus\{a\}})
   =m+\wind_\infty\psi-\wind_a\psi
   \le m+1-\lceil\nu/2\rceil .
\]
This proves~\eqref{eq:adjointbound} since $\nu\ge3$. For $m=0$ the
right hand side is negative, so there is no nonzero annihilator.
The last assertion follows from~\eqref{eq:normalmarked}.
\end{proof}

\subsection{Genericity for a moving point}
\label{subsec:movingpoint}

For fixed $J$ and $0\le h\le g$ put
\[
 \mathcal M_h(J)=
 \{(t,[j,u,a])\mid 0<t<1,\ [j,u,a]\in\mathcal M_h(J,t)\},
 \qquad
 \pi_h(t,[j,u,a])=t .
\]
At a solution, keeping $J$ fixed and allowing $t$ to vary gives the
operator
\begin{equation}\label{eq:movinglinear}
 (V,\sigma)\longmapsto LV+\sigma\partial_t\mathcal F,\qquad
 V=(\dot j,v,\dot a),\quad \sigma\in\R .
\end{equation}
Here $\partial_t\mathcal F=(0,-\dot q_t)$. Wherever this operator is
onto, $\mathcal M_h(J)$ is locally a manifold of dimension $I+1$ and
$\dim_\R\coker L\le1$. At such a point $d\pi_h$ is onto if and only
if there is a solution of $LV=-\partial_t\mathcal F$, or equivalently
if and only if $L$ is onto.

A critical point of $u$ is called an \emph{ordinary cusp} if in a
holomorphic coordinate $\zeta$ centered at the critical point, and in
target coordinates identifying $J(u(0))$ with $i$, we have
\begin{equation}\label{eq:cuspjet}
 u(\zeta)=u(0)+v\zeta^2+w\zeta^3+O(|\zeta|^4),\qquad
 v,w\in\C^2\ \text{linearly independent over }\C .
\end{equation}
Indeed, if $du$ has a simple zero, then $J(u)-J(u(0))=O(|\zeta|^2)$
and $du=O(|\zeta|)$, so the Cauchy--Riemann equation implies that
the Taylor polynomial of degree three is holomorphic, with $v\ne0$.
Under $\zeta=a_1\zeta'+a_2(\zeta')^2+\cdots$ the pair $(v,w)$ becomes
$(a_1^2v,a_1^3w+2a_1a_2v)$. Nonlinear terms in a change of target
coordinates contribute only to order four or higher. This proves that
the condition $[w]\ne0$ in $\C^2/\C v$ is intrinsic.

\begin{lemma}\label{lem:ordinarycusps}
In every $C^\infty$-neighborhood of $J_*$ there exists a smooth
$d\Lambda$-compatible almost complex structure $J$ agreeing with $J_*$
on $\widehat W\setminus U$ such that for every $h\in\{0,\ldots,g\}$
the following hold.
\begin{enumerate}[label=\textup{(\roman*)}]
\item The operator~\eqref{eq:movinglinear} is onto at every point of
$\mathcal M_h(J)$.
\item If $(t,[j,u,a])$ is a critical point of $\pi_h$, then every
zero of $du$ is an ordinary cusp and $du(a)\ne0$.
\end{enumerate}
\end{lemma}

\begin{proof}
For~(ii) we shall impose two kinds of conditions. The first concern
the jets of $u$ at the zeros of $du$. The second come from the
failure of surjectivity of $L$. It is important to impose the latter
conditions as well, since the index $I$ need not be small.

\smallskip
\noindent\emph{Choice of the perturbations.}
Fix a fiberwise chart for compatible structures centered at $J_*$.
Choose a sequence $(Y_j)_{j\ge1}$ of smooth sections of the tangent
bundle to this space along $J_*$, each with compact support in $U$,
whose real span is dense among such sections in every finite $C^l$
norm. This can be done using a compact exhaustion of $U$ and taking
the union of countable dense sets for the individual norms. Rescale
each section by a positive constant so that
$\|Y_j\|_{C^j}\le2^{-j}$. For $\mathbf b=(b_j)_{j\ge1}$ in a small
open ball $\mathcal B$ about $0$ in $\ell^1(\N,\R)$ let $J_{\mathbf b}$
be the image of $\sum_{j\ge1} b_jY_j$ by the chart. For each fixed
$l$ the series converges in $C^l$ and defines a bounded linear map
into $C^l$ before applying the chart. Thus each $J_{\mathbf b}$ is
smooth, equals $J_*$ off $U$, and depends smoothly on $\mathbf b$
in each finite $C^l$ topology. At every $\mathbf b$ the $C^l$ closure
of the image of the parameter derivative contains all smooth
compatible variations compactly supported in $U$. Indeed, the inverse
of the differential of the fiberwise chart preserves compact support.

Fix a solution of~\eqref{eq:incidence} with $J=J_{\mathbf b}$, and
any finite set of additional points of $\dot\Sigma$. Since $u(a)\in U$,
the open set $u^{-1}(U)$ is nonempty. Density of injective points and
properness of $u$ give an embedded open disk in this set disjoint from
$a$ and the prescribed points, with a target neighborhood meeting
no other branch. To see the last assertion one can take a regular
injective point and shrink a neighborhood of its image away from the
closed image of the complement of a disk about this point. In a unitary
frame along the embedded disk whose first axis is the tangent line,
the infinitesimal compatible variations have the form
$\dot J(v)=C\bar v$ with $C$ a complex symmetric matrix. Its first
column can be chosen arbitrarily. Thus
$\tfrac12\dot J(u)du\circ j$ can be any smooth $(0,1)$-form along
$u$ compactly supported in a smaller disk, by extending the matrix
to a neighborhood with a cutoff. See also~\cite[Theorem~7.2 and
Remark~7.4]{W2}.

\smallskip
\noindent\emph{Regularity with $t$ free.}
Consider~\eqref{eq:incidence} in each of the slices above with
$(\mathbf b,t)\in\mathcal B\times(0,1)$ variable. Suppose a continuous
real linear functional annihilates the full derivative. Its first
component solves the distributional adjoint equation off $a$, hence
is smooth there. By the density of the parameter variations and the
disk just constructed, this component vanishes on a nonempty open set.
Unique continuation implies that it is supported at $a$. The local
calculation below for point-supported distributions, applied with just
the value constraint, shows that the functional vanishes.

The image of the full derivative contains the image of the Fredholm
operator~\eqref{eq:movinglinear}, hence is closed. It follows that
the derivative is onto and admits a bounded right inverse. Indeed,
complement the kernel of the Fredholm operator and adjoin finitely
many parameter directions mapping onto a basis of its cokernel. The
universal solution space is therefore a Banach manifold. Its projection
to $\mathcal B$ is Fredholm of index $I+1$, with kernel and cokernel
isomorphic to those of~\eqref{eq:movinglinear}. Sard--Smale applied
in the countably many slices and for each $h$ gives~(i) on a residual
subset of $\mathcal B$.

For any parameter in this subset we have
\[
 2m=\dim_\R K_T\le I+1\le I_*+1 ,
\]
since $K_T$ injects into the kernel of~\eqref{eq:movinglinear}.
Consequently $m+1\le\ell$. This gives a finite list of orders to be
considered next. The corresponding universal problems will still be
defined over the full ball $\mathcal B$.

\smallskip
\noindent\emph{Labeling the zeros of $du$.}
Fix positive integers $k_1,\ldots,k_r$ with
$\sum_i k_i\le (I+1)/2$. In the labeled problem write
$m=\sum_i k_i$, which agrees with $Z(du)$ when all zeros are labeled. Introduce $r$ ordered distinct points
$b_1,\ldots,b_r\in\dot\Sigma$. At $b_i$ impose
\[
 \partial_\zeta^j u(b_i)=0\quad (1\le j\le k_i),\qquad
 \partial_\zeta^{k_i+1}u(b_i)\ne0 ,
\]
in local coordinates as above. For the pure holomorphic derivatives
we choose a real linear identification of the target tangent space
with $\C^2$ carrying $J(u(b_i))$ to $i$, depending smoothly on $J$
and the value of the map. We hold the identification fixed while
differentiating the coordinate expression of the germ. On solutions
the Cauchy--Riemann equation determines the mixed derivatives from
lower order data, so these are precisely the conditions for a zero
of order $k_i$. There are $4k_i$ real equations and two real
parameters for its position. First take all $b_i\ne a$. We shall
also consider separately the following two problems.
\begin{enumerate}[label=\textup{(\alph*)}]
\item For a fixed $i$, take $b_i=a$. This removes the two parameters
for the position of $b_i$.
\item For a fixed $i$ with $k_i=1$ and all $b_j\ne a$, impose also
$[w]=0$ in $\C^2/\C v$ at $b_i$ in the notation
of~\eqref{eq:cuspjet}. This adds two real equations.
\end{enumerate}
Let $e=0$ in the first, unaugmented problem and $e=2$ in either
of~(a), (b). Additional unlabeled zeros are allowed at this stage.

\smallskip
\noindent\emph{Surjectivity in the presence of jets.}
We give the promised local calculation, also allowing the list of
labels to be empty. An annihilator of the universal derivative has
equation component supported on $\{a,b_1,\ldots,b_r\}$ by the disk
argument and unique continuation. We can test on arbitrary smooth
map variations supported near any one of these points. In genus zero
the simultaneous corrections of the map and the marked and labeled
points to the affine slice leave all the linearized constraints
unchanged. In particular the test is valid when the point lies
outside $u^{-1}(U)$, cf.~\cite{Z}.

In a coordinate $\zeta$ centered at the point, the equation component
is a finite sum of derivatives of the Dirac mass. Let $l$ be the
maximum of the order of this distribution plus one and the highest
order of a remaining jet constraint, omitting absent terms. Assume
$l>0$. A variation $\zeta^l v_0$, $v_0\in\C^2$, cut off to the
coordinate disk, has vanishing jets of orders less than $l$. Its
linearized Cauchy--Riemann expression has vanishing derivatives through
order $l-1$ at the center, since the principal part there is
$\partial_{\bar\zeta}$. Thus the coefficient of the pure jet constraint
of order $l$ vanishes. For the cubic constraint in~(b) use the
surjection onto $\C^2/\C v$. Differentiating the frame in the
definition of the jets only involves the value of the variation.
Next test with arbitrary homogeneous polynomials of degree $l$ in
$\zeta,\bar\zeta$ with the same cutoff. Their $\partial_{\bar\zeta}$
derivatives span all homogeneous polynomials of degree $l-1$.
It follows that the terms of order $l-1$ in the point-supported
distribution vanish. Descending in $l$ and finally testing with
constant variations near $a$ proves the assertion. If $b_i=a$ there
is just one value constraint at this point.

As before, the full derivative is split surjective. The projection
of the labeled solution manifold to $\mathcal B$ is Fredholm of index
\begin{equation}\label{eq:jetindex}
 I+1-4m+2r-e .
\end{equation}

\smallskip
\noindent\emph{The condition on the cokernel.}
Consider a point of a labeled solution manifold at which \emph{all}
zeros of $du$ are labeled and $\dim_\R\coker L=1$. Here $L$ is the
linearization in $(j,u,a)$ of~\eqref{eq:incidence}, with $\mathbf b,t$
fixed. In particular neither the auxiliary labels nor the jet equations
enter the definition of $L$. Let $L_0$ denote this operator at the
chosen point. Trivialize the domain and range bundles of the family
of operators near the point, and choose splittings
\[
 \mathcal X=\mathcal X_0\oplus K,\qquad K=\ker L_0=K_T\oplus K_N,
 \qquad \mathcal Y=\im L_0\oplus F_0,\qquad \dim_\R F_0=1 .
\]
By~\eqref{eq:normalmarked}, projection onto the normal component
identifies any complement $K_N$ of $K_T$ in $K$ with $\ker D_N^a$
at this point. In these splittings write
\[
 L=\begin{pmatrix} A&B\\ C&D\end{pmatrix},\qquad
 \mathcal S(L)=D-CA^{-1}B:K\to F_0 .
\]
The block $A:\mathcal X_0\to\im L_0$ is invertible at the center and
remains so on a sufficiently small neighborhood. Elimination of the
first component shows that $L$ is onto if and only if $\mathcal S(L)$
is onto. Since $\dim_\R F_0=1$, failure of surjectivity implies
$\mathcal S(L)=0$. We shall use only the necessary condition
\begin{equation}\label{eq:schur}
 \mathcal S(L)|_{K_N}=0,\qquad \dim_\R K_N=I+1-2m .
\end{equation}
At the center $B,C,D$ vanish. Hence the derivative of the left hand
side of~\eqref{eq:schur} is the restriction of $\dot L$ to $K_N$
followed by projection to $F_0$. Terms coming from differentiating
the trivializations vanish after restriction and projection. In
particular the splitting of $K$ is needed only at the chosen point.

We claim that~\eqref{eq:schur} cuts out a submanifold of the labeled
solution space of real codimension $I+1-2m$ near this point. We prove
that the derivative just described maps the tangent space of the
labeled solution manifold onto
$\operatorname{Hom}_\R(K_N,F_0)$. There is nothing to prove if $K_N=0$.

Choose an injective disk in $u^{-1}(U)$ as before, away from $a$ and
all $b_i$. We first use smooth variations $\dot J$ vanishing on the
whole image of $u$ with support in a neighborhood of this disk. Write
$\zeta=x+iy$ on the disk and choose a unitary frame $(e_1,e_2)$ along
the image with $du(\partial_x)=r_0 e_1$, $r_0>0$. Extend the frame
unitarily and use a tubular coordinate $n\in\C$ with normal direction
$e_2$ at $n=0$. For every smooth, compactly supported family of real
linear maps $B_\zeta:\C\to\C$ on this disk choose the matrix of
$\dot J$, acting on the conjugate of the input, to be
\[
 \frac{2i}{r_0}\chi(\zeta,n)
 \begin{pmatrix}0&B_\zeta(n)\\B_\zeta(n)&0\end{pmatrix}.
\]
Here $\chi$ is a smooth cutoff with compact support in the tubular
chart, equal to one near the support of $B_\zeta$ on $n=0$. The
matrix is symmetric and vanishes along the image, so $\dot J$ is
an infinitesimal compatible variation preserving the equations and
all jet constraints to first order. Its tangential derivatives along
the image vanish, and differentiating the frame contributes nothing
there. For a map variation $v$ with normal component $v_N$, the
normal part of the variation of the operator, evaluated on
$\partial_x$, is
\[
 \tfrac12\big((\nabla_v\dot J)du(j\partial_x)\big)_N
 =\tfrac12\,\frac{2i}{r_0}B_\zeta(v_N)\,\overline{ir_0}
 =B_\zeta(v_N).
\]

Choose a nonzero real functional $\Psi$ annihilating $\im L_0$ and
use it to identify $F_0$ with $\R$. By~\eqref{eq:normalmarked}
and~\eqref{eq:realpair} it is represented by a pair $(\psi,\eta_a)$.
Thus the variations just constructed give the functionals
\[
 \ker D_N^a\ni v_N\longmapsto
 \operatorname{Re}\int\psi(\zeta)B_\zeta(v_N(\zeta))\,dx\,dy ,
\]
where $\psi(\zeta)$ denotes the coefficient in the dual frame and
the integral is over the injective disk. These functionals separate
points of $\ker D_N^a$. In fact, for any nonzero $v_N$ there exists
a point in this disk where both $v_N$ and $\psi$ are nonzero, by
unique continuation. Choose $c\in\C$ so that $\psi c v_N=1$ at this
point. Take $B_\zeta$ to be multiplication by $c$ times a nonnegative
bump function positive at the point and supported where
$\operatorname{Re}(\psi c v_N)>0$. The functional takes a strictly
positive value on $v_N$.

It remains to check that the same functionals are obtained using
tangent vectors to the labeled manifold with parameters in
$\mathcal B$. A smooth variation $\dot J$ as above need only be a
limit of variations in our parameter space. Extend the map in
\eqref{eq:schur} to a product chart by taking the partial derivative
of the local expression for $\mathcal F$ also away from its zero set.
Let $\mathcal D_0$ be the derivative of the full universal system,
including the jet constraints, and let $G$ be a bounded right inverse.
Choose parameter variations inducing variations of $J$ converging to
$\dot J$ in $C^{k+1}$. Denote by $w_n$ the corresponding tangent
vectors in the product chart, all other components being zero.
Then $\mathcal D_0w_n\to0$ and
\[
 w_n-G\mathcal D_0w_n\in\ker\mathcal D_0,\qquad
 \|G\mathcal D_0w_n\|\to0 .
\]
The derivative of the extended map on $w_n$ converges to the
functional obtained from $\dot J$, by continuity with respect to
the actual $C^{k+1}$ variation of the structure. No bound on the
$\ell^1$ norms of the parameter variations is needed. The derivative
has the same limit on the corrected tangent vectors. Its image on
$\ker\mathcal D_0$ is a linear subspace of a finite dimensional space
and is therefore closed. Since it contains a separating family in
the dual of $K_N$, it equals $\operatorname{Hom}_\R(K_N,F_0)$.
This proves the claim.

\smallskip
\noindent\emph{Exclusion of the unwanted critical points.}
The submanifold just constructed contains every point in the chart
at which $L$ fails to be onto. By~\eqref{eq:jetindex} its projection
to $\mathcal B$ has index
\[
 I+1-4m+2r-e-(I+1-2m)=2r-2m-e .
\]
If at least one $k_i$ is greater than one, then $r<m$. If either
additional condition~(a) or~(b) is imposed, then $e=2$. In each of
these cases the index is negative. For each of these labeled problems
take a countable collection of the above neighborhoods covering the
points at which all zeros are labeled and the cokernel has dimension
one. This is possible by second countability. Our choice of $k$ leaves
more than $I_*+1$ derivatives for the evaluations of moving jets of
orders at most $\ell$ and for the derivative of the local section
used in~\eqref{eq:schur}. We may thus apply Sard--Smale to each
projection. Every regular value of a negative index projection has
empty preimage.

Intersect these residual sets of regular values with the residual
set obtained in~(i), for all the genera, orders and charts under
consideration. Fix a parameter in the intersection. At any critical
point of $\pi_h$ the cokernel of $L$ has dimension one. By
Lemma~\ref{lem:adjoint}, $m\ge1$. Label all zeros of $du$, which we
can do since $2m\le I+1$. The index calculation first excludes any
multiple zero, then excludes a zero at $a$ by~(a), and finally
excludes a simple zero with $[w]=0$ by~(b). This proves~(ii).
Parameters in the intersection can be chosen arbitrarily close to
zero in $\mathcal B$, giving the required $C^\infty$ approximation.
\end{proof}

\subsection{The second variation at an ordinary cusp}

\begin{lemma}\label{lem:saddle}
For every $J$ as in Lemma~\ref{lem:ordinarycusps} and every
$h\in\{0,\ldots,g\}$ the map $\pi_h:\mathcal M_h(J)\to(0,1)$ has
no local maximum.
\end{lemma}

\begin{proof}
Fix a critical point $(t,[j,u,a])$ of $\pi_h$. Let
$\Psi=(\psi,\eta_a)$ span the annihilator of $\im L$. By
Lemma~\ref{lem:ordinarycusps} the zeros of $du$ consist of $m$
distinct ordinary cusps, all different from $a$. Since $\psi$
has at most $m-1$ zeros away from $a$ by~\eqref{eq:adjointbound},
we may choose a cusp at which $\psi$ does not vanish.

Choose coordinates as in~\eqref{eq:cuspjet} about this cusp, and
a smooth cutoff $\chi$ supported in the coordinate disk, equal to
one near $0$. The disk is chosen disjoint from $a$ and the other
cusps. For $b\in\C$ denote by $V_b$ the variation obtained from the
principal part $\chi b/\zeta$ as in~\eqref{eq:principalparts},
including the variation of $j$ and keeping $a$ fixed before correction
to the slice. It belongs to $\ker L$. The value of the map variation
at the cusp equals $2bv$, so for $b\ne0$ its class modulo smooth
infinitesimal reparametrizations is nonzero.

\smallskip
\noindent\emph{Computation before passing to a slice.}
We use $\mathcal F''$ to denote the second derivative in $(j,u,a)$
with $J,t$ fixed, in local coordinates and a local bundle
trivialization. We first justify computing
$\langle\Psi,\mathcal F''[V_b,V_b]\rangle$ without correcting $V_b$
to the slice. For a smooth real vector field $Y$ on $\Sigma$ vanishing
at $p_\infty$ and holomorphic near $p_\infty$, the infinitesimal
reparametrization is
\[
 \mathcal X_Y=(\mathcal L_Y j,du\,Y,-Y(a)).
\]
Use the same notation $L$ temporarily for the linearization before
imposing the slice. The normal functional $\Psi$ still annihilates its
image, since the additional variations of $j$ give tangential terms.
By equivariance, $L\mathcal X_Y=0$ at a solution. Differentiating
infinitesimal equivariance in any smooth kernel direction $V$ yields
\[
 \mathcal F''[V,\mathcal X_Y]+L\big(d\mathcal X_Y[V]\big)=0 .
\]
Indeed, the terms from the action on the target involve $\mathcal F$
or $LV$ and both vanish. We can take $V=\mathcal X_Y$ as well. Pairing
with $\Psi$ shows that neither the mixed terms nor the pure terms
resulting from the infinitesimal correction change the computation.
A second derivative of a slice parametrization contributes a term
in $\im L$, and derivatives of a change of target trivialization
multiply $\mathcal F$ or a first derivative in a kernel direction.

The required differentiations can be taken in smooth finite
dimensional families. The correcting vector field fixes $p_\infty$ and is
holomorphic near it since both representatives of the domain
variation vanish there. In the cylindrical coordinate the induced
variation at the puncture is a constant shift plus a term of order
$e^{-2\pi s'}$, which is permitted by our choice of $\eps$.

\smallskip
\noindent\emph{The pole of the second variation.}
Fix a sufficiently small $\delta>0$. On the complement of the disk
$|\zeta|\le\delta$ consider the local changes of variable
\[
 \vartheta_\tau(\zeta)=\zeta+\tau\frac{\chi b}{\zeta}
                 -\tau^2\frac{\chi^2b^2}{2\zeta^3},\qquad \tau\in\R ,
\]
extended by the identity off the coordinate disk. For sufficiently
small $|\tau|$, depending on $\delta$, these are local
diffeomorphisms. The pairs $(\vartheta_\tau^*j,u\circ \vartheta_\tau)$ solve the
equation on this complement and agree with $(j,u)$ near $a$ and the
puncture. Where $\chi=1$ the domain complex structure is unchanged.
The first derivative at $\tau=0$ is the restriction of $V_b$. Write
$W_b$ for the second derivative in our coordinates. The derivatives
on the complements of the different disks agree on overlaps, and
\[
 LW_b+\mathcal F''[V_b,V_b]=0
 \quad\text{away from the chosen cusp}.
\]
We only use $W_b$ off this cusp.

Where $\chi=1$ one computes
\[
 \left.\frac{d^2}{d\tau^2}\right|_{\tau=0}\vartheta_\tau^2=0,\qquad
 \left.\frac{d^2}{d\tau^2}\right|_{\tau=0}\vartheta_\tau^3=\frac{3b^2}{\zeta}.
\]
If $r(\zeta)$ denotes the remainder in~\eqref{eq:cuspjet}, then
$|D^jr(\zeta)|\le C|\zeta|^{4-j}$ for $j=0,1,2$. Thus the second
derivative of $r(\vartheta_\tau(\zeta))$ at $\tau=0$ stays bounded as
$\zeta\to0$, since $\dot\vartheta_0=b/\zeta$ and
$\ddot\vartheta_0=-b^2/\zeta^3$. A smooth change of normal frame changes
the coefficient of the pole by $O(|\zeta|)$ relative to its value at
$0$. Denote by $\eta$ the normal projection of the map component
of $W_b$ and put $\beta=[w]\in N_0=\C^2/\C v$. In a smooth normal
trivialization we have proved
\begin{equation}\label{eq:normalpole}
 \eta(\zeta)=\frac{3b^2\beta}{\zeta}+O(1),\qquad \beta\ne0 .
\end{equation}
Let $H$ be the normal projection of the first component of
$\mathcal F''[V_b,V_b]$. Since $V_b$ is smooth across the cusp, $H$
is smooth there. By the triangular form of the linearization we have
$D_N\eta=-H$ off $0$. Also $\eta$ vanishes near the outer boundary
of the coordinate disk.

\smallskip
\noindent\emph{Pairing with the adjoint.}
In the chosen trivialization write
$D_Nf=(\partial_{\bar\zeta} f+Af+B\bar f)\,d\bar\zeta$ and use
$\psi,H$ also for the coefficients in $d\zeta,d\bar\zeta$, respectively.
By~\eqref{eq:realpair} the adjoint equation on this disk is
$\partial_{\bar\zeta}\psi=A\psi+\overline{B\psi}$. Since
$\operatorname{Re}(\overline{B\psi}\,\eta)
=\operatorname{Re}(B\psi\bar\eta)$, we obtain
\[
 \operatorname{Re}(\psi H)
   =-\operatorname{Re}\big(\partial_{\bar\zeta}(\psi\eta)\big)
 \qquad(\zeta\ne0).
\]
The incidence component contributes zero since the variations are
supported away from $a$. Integrating over the complement of
$|\zeta|\le\delta$ in the disk, with the inner circle written
counterclockwise, gives
\begin{align*}
 \langle\Psi,\mathcal F''[V_b,V_b]\rangle
 &=\operatorname{Re}\left(\frac1{2i}
       \int_{|\zeta|=\delta}\psi\eta\,d\zeta\right)+O(\delta^2)\\
 &=\frac12\int_0^{2\pi}\operatorname{Re}
     \big(\psi(\zeta)\,\zeta\eta(\zeta)\big)\,d\theta+O(\delta^2),
 \qquad \zeta=\delta e^{i\theta}.
\end{align*}
The error comes from integrating the smooth function
$\operatorname{Re}(\psi H)$ over the omitted disk. By~\eqref{eq:normalpole}
the bounded remainder in $\eta$ contributes $O(\delta)$ to the last
integral. Letting $\delta\to0$ we conclude that
\begin{equation}\label{eq:cusphessian}
 \langle\Psi,\mathcal F''[V_b,V_b]\rangle
       =\operatorname{Re}(cb^2),\qquad c=3\pi\psi(0)(\beta)\ne0 .
\end{equation}
Indeed, $\psi(0)$ and $\beta$ are both nonzero and the normal line
has complex dimension one. Under a coordinate change
$\zeta=a_1\zeta'+O((\zeta')^2)$, the principal part coefficient is
replaced by $b/a_1^2$, the dual coefficient by $a_1\psi(0)$ and
$\beta$ by $a_1^3\beta$. Their product in~\eqref{eq:cusphessian} is
therefore intrinsic. For the closed case see~\cite[Lemma~7.7 and
Proposition~7.8]{ST}.

\smallskip
\noindent\emph{Variation of the path parameter.}
Take the representative of $V_b$ in the slice. By
Lemma~\ref{lem:ordinarycusps} and the implicit function theorem,
$(V_b,0)$ is the velocity at $\tau=0$ of a $C^2$ arc in
$\mathcal M_h(J)$ through the given solution, with path parameter
$t(\tau)$ satisfying $t'(0)=0$. Differentiating
\eqref{eq:incidence} twice along this arc and pairing with $\Psi$
gives
\[
 \langle\Psi,\partial_t\mathcal F\rangle\,t''(0)
       =-\operatorname{Re}(cb^2).
\]
The coefficient of $t''(0)$ is nonzero, since otherwise $\Psi$
would annihilate the image of~\eqref{eq:movinglinear}. Choose $b$
with $\operatorname{Re}(cb^2)\ne0$. Replacing $b$ by $ib$ reverses
the sign of the right hand side. Hence an arc can be chosen with
$t''(0)>0$, excluding a local maximum.
\end{proof}

\subsection{Compactness and completion of the proof}

\begin{proof}[Proof of Proposition~\ref{prop:continuation}]
We continue to assume that there is no curve as in~(i). Fix
$S>R_*+2$, the path $(q_t)_{t\in[0,1]}$, $U$ and $R=S+1$ as in
Subsection~\ref{subsec:incidence}. For every compatible $J$ under
consideration set
\[
 E_J=\{t\in[0,1]\mid \mathcal M_h(J,t)\ne\emptyset
                       \text{ for some }0\le h\le g\}.
\]
The inclusion of $\widehat F$ with a mark mapping to $q_0$ gives an
element of $\mathcal M_g(J_*,0)$. Since the inclusion is an immersion,
Lemma~\ref{lem:adjoint} gives surjectivity at fixed $t=0$ and $J=J_*$.
Applied with $(\mathbf b,t)$ as parameters, the implicit function
theorem gives a neighborhood $\mathcal B_0$ of $0$ in $\mathcal B$
and $t_0\in(0,1)$ such that
\[
 [0,t_0]\subset E_{J_{\mathbf b}}\qquad
 \text{for every }\mathbf b\in\mathcal B_0 .
\]
Here one can extend the path smoothly past $t=0$ before applying
the theorem. We have used no genericity at the endpoints.

\smallskip
\noindent\emph{Closedness at fixed height.}
Suppose $J_n\to J$ in $C^\infty$, where all these compatible
structures agree with $J_*$ off $U$. We claim that if
$t_n\in E_{J_n}$ and $t_n\to t\in[0,1]$, then $t\in E_J$. For each
$n$ choose a solution representing $t_n$ and pass to a subsequence
so that its genus $h$ is independent of $n$. Denote the maps by
$u_n$ and the marks by $a_n$.

We first record a uniform energy bound. For every smooth increasing
$f:[R,+\infty)\to\R$ agreeing with $e^s$ near $R$ and satisfying
$f(+\infty)\le e^R+2$, let $\Lambda_f$ be $\Lambda$ up to height $R$
and $f(s)\lambda$ above $R$. Stokes' theorem and the asymptotics give
\[
 \int_{\dot\Sigma}u_n^*d\Lambda_f=f(+\infty)\A(P)
 \le (e^R+2)\A(P).
\]
Below $R$ the integrand is nonnegative by compatibility. Above $R$
the two summands $f\,d\lambda$ and $f'\,ds\wedge\lambda$ are
nonnegative on $J_\infty$-complex lines. Given any smooth nonnegative
function compactly supported in $(R,+\infty)$ with integral one, we
can take $f'$ to dominate this function by choosing the neighborhood
of $R$ sufficiently small. This gives both a uniform area bound in
the compact part and a uniform bound on the cylindrical energy.
The bound at this stage is allowed to depend on $S$.

Apply SFT compactness~\cite[Theorem~9.24]{W2}, see
also~\cite[Theorem~10.2]{BEHWZ}. The asymptotic orbit is nondegenerate,
all structures coincide above height $R$, and the relative class is
fixed since $\widehat W$ is contractible. After extraction of a
subsequence we obtain a connected holomorphic building with a single
unmatched positive puncture at $P$. The mark has limiting image
$q_t$ in the filling level since $u_n(a_n)=q_{t_n}\to q_t$.
We spell out the consequences of connectedness and positivity of
energy which are needed here.

On normalizing the domains, components in the same level can be
joined by ordinary nodes. Different levels are joined by pairs of
matching punctures. A constant component may carry a mark and can
only be joined to other components by nodes. Every nonconstant
component has at least one positive puncture. In the filling this
follows from exactness, since a closed component has zero symplectic
area. In a symplectization level it follows from Stokes' theorem
applied to $d(f\lambda)$ with $f$ strictly increasing, positive and
bounded. In particular the mark forces the presence of a nonconstant
component in the filling level, even if the component carrying it is
constant. The genus of each normalized component is at most $h$,
since the arithmetic genus is the sum of the genera of the
normalizations and the first Betti number of the graph of nodes and
matched punctures.

If there are upper levels, the top level has exactly one positive
puncture, at the simple orbit $P$. Thus it has precisely one
nonconstant component. Suppose this component has zero
$d\lambda$-area. Its differential projects trivially to $\xi$, so
its projection to $S^3$ is contained in one Reeb trajectory. A loop
sufficiently far out at the positive puncture has nonzero integral
of $\lambda$. Hence the trajectory is periodic and by the asymptotics
it is $P$. In the holomorphic coordinate
\[
 \exp\big(2\pi(s+i\tau)/\A(P)\big)
 \quad\text{on }\R\times P,\qquad
 \tau\in\R/\A(P)\Z\ \text{the Reeb time along }P ,
\]
the map on the normalization extends over the punctures as a
meromorphic function, with poles at the positive ends and zeros at
the negative ends. It has one simple pole, hence has degree one and
exactly one simple zero. This proves that the component is a trivial
cylinder with one negative end at $P$.

It follows inductively that as long as the upper levels encountered
from the top have zero $d\lambda$-area, the next level has just one
positive puncture at $P$. If a first upper level of positive
$d\lambda$-area occurs, its unique nonconstant component has a
negative puncture since the building is connected and contains a
filling component. Its normalization would give a curve as in~(i)
for $J_\infty$, a contradiction. Consequently the filling level
has just one nonconstant component, with a single puncture, positive
and asymptotic to $P$. If the marked point lies on a constant
component, follow a chain of ordinary nodes to the nonconstant
component. The matching of values at these nodes puts $q_t$ on
its image. Take a preimage of $q_t$ on the normalization as the
new mark. This gives an element of $\mathcal M_{h'}(J,t)$ for some
$h'\le h$, proving the claim. In particular $E_J$ is closed.

\smallskip
\noindent\emph{The prescribed incidence at height $S$.}
Take $\mathbf b\in\mathcal B_0$ in the residual set constructed in
the proof of Lemma~\ref{lem:ordinarycusps} and put $J=J_{\mathbf b}$.
Then $t_J=\max E_J$ exists and $t_J\ge t_0$. If $t_J<1$, choose
$h\le g$ and $[j,u,a]\in\mathcal M_h(J,t_J)$. The point
$(t_J,[j,u,a])$ is a local maximum of $\pi_h$ on $\mathcal M_h(J)$,
contrary to Lemma~\ref{lem:saddle}. This argument applies to the
genus of the curve obtained at $t_J$, regardless of the genera of
curves for smaller parameters. Thus $1\in E_J$. Choose a sequence
of such parameters converging to $0$. The corresponding almost
complex structures converge smoothly to $J_*$ and the closedness
claim with $t_n=1$ gives $1\in E_{J_*}$. Since $S>R_*+2$ was
arbitrary, this proves the assertion about curves through $(S,z)$
made at the beginning of the section.

\smallskip
\noindent\emph{Letting the height tend to infinity.}
Choose any sequence $S_n>R_*+2$ with $S_n\to+\infty$. For each $n$
take a $J_*$-holomorphic map $u_n$ as just obtained, with
$u_n(a_n)=(S_n,z)$, one positive puncture at $P$, no negative
punctures and genus at most $g$. All the maps now solve the equation
for the same structure $J_*$. In particular the preceding energy
estimate applies with the fixed cutoff $R_*$ in place of $R$, giving
a bound independent of $n$.

We claim that for all sufficiently large $n$ the image of $u_n$ is
contained in $(R_*,+\infty)\times S^3$. Otherwise, passing to a
subsequence of constant genus, choose a second mark $b_n$ with
$u_n(b_n)\in W\cup([0,R_*]\times S^3)$. Apply~\cite[Theorem~9.24]{W2}
with both marks, cf.~the argument for fast planes
in~\cite[proof of Proposition~3.8, p.~29]{AEK}. The second mark ensures
that the limiting building contains a nonconstant component in the
filling. The first mark escapes to an upper level. Its projection
to $S^3$ is $z$, since translation changes only the first coordinate.
It may lie on a constant component or on a marked trivial cylinder.
If every upper level had zero $d\lambda$-area, the preceding argument
would show that all nonconstant components in these levels are
trivial cylinders over $P$. Every constant component joined to them
by nodes would also project to $P$, contradicting $z\notin P$. Hence
there is an upper level of positive $d\lambda$-area. The first such
level encountered from the top again gives a curve as in~(i), which
proves the claim.

For any sufficiently large $n$ we can now translate $u_n$ by $-S_n$
in the first coordinate. The resulting map is $J_\infty$-holomorphic,
passes through $(0,z)$ and has a single puncture, positive and
asymptotic to $P$. Its $d\lambda$-area is $\A(P)>0$. For every smooth
nondecreasing $f:\R\to[0,1]$, the integral of $d(f\lambda)$ on this
curve is at most $\A(P)$ by Stokes' theorem. Thus it has finite energy
and satisfies~(ii), as desired.
\end{proof}


\section{Proof of Theorem~\ref{thm:periodic}}\label{sec:induction}

We first specify our conventions concerning intersections. Let $\lambda$
be a nondegenerate contact form on $S^3$, let $X=X_\lambda$ and fix a
cylindrical almost complex structure $J$ on $\R\times S^3$ as in
Section~\ref{sec:continuation}. Denote by $s$ the coordinate on $\R$.
Consider a connected finite-energy $J$-holomorphic curve
\[
    \wt u=(a,u):\dot\Sigma\longrightarrow\R\times S^3,\qquad
    \int_{\dot\Sigma}u^*d\lambda>0 .
\]
Here $\dot\Sigma$ is obtained from a closed Riemann surface by removing
finitely many punctures. Denote by $\Sigma_0\subset\dot\Sigma$ a compact
surface obtained by truncating all ends along circles in holomorphic
cylindrical coordinates. Let $Q$ be a simple periodic orbit such that
$u(\partial\Sigma_0)\cap Q=\emptyset$.

Orient $Q$ by $X$ and $\Sigma_0$ by its complex structure. We claim that
\[
  \lk(u_*[\partial\Sigma_0],Q)
   =\sum_{\substack{w\in\Sigma_0\\u(w)\in Q}}
      \iota_w(\wt u,\R\times Q)\ge0 ,
\]
where the first entry on the left denotes the oriented boundary cycle and
$\iota_w$ is the local intersection number at $w$. Indeed, the left hand
side is the algebraic intersection number of $u|_{\Sigma_0}$ with $Q$.
Choose positively oriented flow box coordinates $(r,x_1,x_2)$ centered
at $u(w)$ such that $X=\partial_r$ and $Q$ is given locally by
$x_1=x_2=0$. The local intersection number of $u$ with $Q$ is the local
degree of $(x_1,x_2)\circ u$ at $w$. Since the complex orientation of
$\R\times Q$ is given by $(\partial_s,\partial_r)$, this degree is
$\iota_w(\wt u,\R\times Q)$. An open subset of $\dot\Sigma$ cannot be
mapped into the cylinder, by unique continuation and positivity of the
$d\lambda$-area. Hence the intersections are isolated and have positive
local intersection numbers, also at critical points of $\wt u$,
see~\cite[Theorem~2.10.2]{W3}. There are only finitely many of them by
compactness.

We orient each truncating circle by increasing the angular variable in
the cylindrical coordinates on the end, so that the limiting orbit is
traversed in the direction of $X$. With this convention a positive end
contributes the circle with sign $+1$ to the boundary cycle, and a
negative end with sign $-1$. If the corresponding asymptotic limit is
$B^m$ with $B$ simple and distinct from $Q$, the circle represents
$m[B]$ in $H_1(S^3\setminus Q;\Z)$ for every sufficiently far out
truncation. When $B=Q$ we shall compute the linking number of the
truncating circle itself with $Q$.

\subsection{Orbits of bounded degree}

Given an open book as in Subsection~\ref{subsec:braids} with binding
$\gamma$, we call $d_\gamma(P)=\lk(P,\gamma)$ the degree of a periodic
orbit $P\ne\gamma$. It is a positive integer by~\eqref{eq:degree}.
We will use the following version of the nondegenerate case in which
the index hypothesis is imposed only up to a fixed degree.

\begin{proposition}\label{prop:finite}
Let $\lambda$ be a nondegenerate contact form on the tight $3$-sphere,
adapted to an open book with disk-like pages and binding $\gamma$.
Suppose the page coordinate has positive derivative along the lifted flow
on $M_\gamma$ and $\rho(\gamma)>1$. Let $B>0$ be an upper bound for the
first return time to a fixed page. Fix an integer $N\ge1$ and assume that
$\CZ(P)\ge3$ for every simple periodic orbit $P\ne\gamma$ with
$d_\gamma(P)\le N$. This assumption holds, in particular, if $\lambda$
is dynamically convex up to action $NB$.

Every such $P$ is a fibered knot, satisfies $\slk(P)=2g(P)-1$ and bounds
a compact connected embedded symplectic surface with cylindrical collar
in the star-shaped filling. Moreover, for every periodic orbit $Q$
geometrically distinct from $P$ we have $\lk(P,Q)>0$, without any
restriction on the degree or the action of $Q$.
\end{proposition}

\begin{proof}
Let $\mathcal P_N$ denote the set of simple periodic orbits $P\ne\gamma$
with $d_\gamma(P)\le N$, considered up to time translation. Every
$P\in\mathcal P_N$ returns to the fixed page precisely $d_\gamma(P)$
times in one period. Consequently
\[
             \A(P)\le B d_\gamma(P)\le NB .
\]
In particular $\mathcal P_N$ is finite. Otherwise, by compactness and
the positive lower bound on periods furnished by flow boxes, we could
find a sequence of distinct elements converging, after a choice of
initial points, to a periodic orbit of period in $(0,NB]$. This orbit
could be an iterate. In either case the corresponding fixed point of
the appropriate iterate of a local return map is isolated by
nondegeneracy, a contradiction.

Order $\mathcal P_N$ by increasing degree and, among orbits of the same
degree, by increasing action. Order orbits having the same degree and
action arbitrarily. We prove all assertions simultaneously by induction
with respect to this ordering. In particular, the induction hypothesis
for a predecessor $B'$ of $P$ includes positivity of $\lk(B',Q)$ for
\emph{every} periodic orbit $Q$ distinct from $B'$.

Fix $P\in\mathcal P_N$ and suppose that the assertions hold for every
predecessor of $P$. Set $p=d_\gamma(P)$. Every simple orbit of degree
strictly less than $p$ belongs to $\mathcal P_N$ and precedes $P$.
Thus~\eqref{eq:smaller-degrees} holds. This also applies to the first
element of $\mathcal P_N$, since in this case there is no orbit of
smaller positive degree. Proposition~\ref{prop:surface} gives the knot
assertions and the symplectic surface bounded by $P$.

It remains to study linking with $P$. By multiplicativity under iteration
it suffices to consider a simple orbit $Q$ distinct from $P$. We may
assume that $Q\ne\gamma$ and that $Q$ is not a predecessor of $P$, since
in the other cases the assertion follows from $p>0$ or from the induction
hypothesis. Fix $z\in Q$. Since $\CZ(P)\ge3$, the surface just obtained
allows us to apply Proposition~\ref{prop:continuation} with the point
$z$ and the almost complex structure $J$ fixed above. Denote the resulting
curve by $\wt u=(a,u)$. Its unique positive puncture is asymptotic to
$P$. If it has no negative punctures then $(0,z)$ belongs to its image.
The intersection computation at the beginning of this section, applied
to a truncation containing a preimage of $(0,z)$, gives $\lk(P,Q)\ge1$.

Suppose now that there are $k\ge1$ negative punctures. For each
$j\in\{1,\ldots,k\}$ denote the asymptotic limit at the $j$-th puncture
by $B_j^{m_j}$, with $B_j$ simple and $m_j\ge1$. The orbits $B_j$
need not be distinct. We claim that
\begin{equation}\label{eq:degree-descent}
  \sum_{B_j\ne\gamma}m_j\lk(B_j,\gamma)
   +\sum_{B_j=\gamma}\left\lceil m_j(\rho(\gamma)-1)\right\rceil
       \le \lk(P,\gamma).
\end{equation}
We will use the intersection computation with $\gamma$ in place of $Q$.
The positive boundary circle contributes $p$ and each negative boundary
circle with $B_j\ne\gamma$ contributes $-m_j d_\gamma(B_j)$. We explain
the estimate at the remaining punctures.

Fix $j$ such that $B_j=\gamma$ and write $m=m_j$. The end cannot be
contained in $\R\times\gamma$ by positivity of the $d\lambda$-area and
unique continuation. By the asymptotic formula
\cite[Theorem~2.6]{HSS1}, its leading transverse term in negative
cylindrical coordinates $(s',t)\in(-\infty,0]\times\R/\Z$ is of the form
$e^{\sigma s'}v(t)$, where $v$ is a nowhere vanishing eigensection of the
asymptotic operator along $\gamma^m$ with eigenvalue $\sigma>0$.
After division by $e^{\sigma s'}$ the transverse component converges
uniformly to $v$ as $s'\to-\infty$. In particular the truncating circle
misses $\gamma$ for all sufficiently negative $s'$, and its linking
number with $\gamma$, when oriented by increasing $t$, is the winding
of $v$ in a Seifert frame along $\gamma$ pulled back to $\gamma^m$.

Choose a global unitary frame $\tau$ of $(\xi,d\lambda,J|_\xi)$.
Let $L(t)$ be the matrix in this frame of the infinitesimal generator
of the linearized flow along $\gamma^m$, parametrized with period one.
In the same frame the eigenvalue equation reads
\[
             v'=L(t)v+\sigma J_0v ,
\]
where $J_0$ is multiplication by $i$ on $\C=\R^2$. To compare the
windings write $e(\alpha)=e^{2\pi i\alpha}$ and put
\[
        F(t,\alpha)=\frac{1}{2\pi}
                    \det\big(e(\alpha),L(t)e(\alpha)\big).
\]
A lift of the argument of $v$ divided by $2\pi$ satisfies
$\alpha'=F(t,\alpha)+\sigma/(2\pi)$. For $b=0,\sigma$ denote by
$f_b:\R\to\R$ the time-one map of
$\alpha'=F(t,\alpha)+b/(2\pi)$. Comparison of the two scalar equations
gives $f_\sigma\ge f_0$. Both maps are increasing and commute with
integer translations. If $\alpha_0$ represents the initial direction
of $v$ and $w=\wind_\tau(v)$, then $f_\sigma(\alpha_0)=\alpha_0+w$.
It follows that for every integer $l\ge1$,
\[
  f_0^l(\alpha_0)-\alpha_0\le f_\sigma^l(\alpha_0)-\alpha_0=lw .
\]
Dividing by $l$ and letting $l\to\infty$ gives $m\rho(\gamma)\le w$.
Recall that $\slk(\gamma)=-1$. Indeed, project an outward radial
vector field on a disk page along $X$ onto $\xi$. The projection
on the interior of the disk preserves orientation, and the projected
vector field has a single zero of index one. Along $\gamma$ it determines
the Seifert framing, which therefore winds once in the global frame.
Changing to the Seifert frame adds $m\slk(\gamma)$
to $w$ by the convention in~\eqref{eq:rotation}. Hence the linking
number of the truncating circle with $\gamma$ is at least
\[
           \lceil m\rho(\gamma)\rceil-m
              =\lceil m(\rho(\gamma)-1)\rceil .
\]
Taking account of the negative boundary orientation and using
nonnegativity of the intersection number with $\gamma$ proves
\eqref{eq:degree-descent}.

All summands on the left hand side of~\eqref{eq:degree-descent} are
positive since $\rho(\gamma)>1$. Moreover, by Stokes' theorem,
\begin{equation}\label{eq:action-descent}
        \A(P)-\sum_{j=1}^k m_j\A(B_j)=\int_{\dot\Sigma}u^*d\lambda>0 .
\end{equation}
Thus for every $j$ with $B_j\ne\gamma$ we have
$d_\gamma(B_j)\le p$ and $\A(B_j)<\A(P)$. In particular $B_j$
precedes $P$, also when the degrees coincide. These two estimates
apply to any curve given by Proposition~\ref{prop:continuation}
with positive end $P$, independently of the point $z$.

By the choice of $Q$ we have $B_j\ne Q$ for all $j$. Intersecting now
with $\R\times Q$ gives
\[
         \lk(P,Q)\ge\sum_{j=1}^k m_j\lk(B_j,Q)>0 .
\]
Indeed, if $B_j=\gamma$ then $\lk(B_j,Q)=d_\gamma(Q)>0$, and otherwise
$\lk(B_j,Q)>0$ by the induction hypothesis. This finishes the induction.
\end{proof}

\subsection{Passage to a possibly degenerate form}

\begin{proof}[Proof of Theorem~\ref{thm:periodic}]
Let $\lambda$ be dynamically convex and choose a disk open book with
binding $\gamma$ as in Subsection~\ref{subsec:braids}. The assertions
about knot type and self-linking hold for $\gamma$, since $\gamma$
is a Hopf orbit. Every other orbit links $\gamma$ positively.

Fix any nonempty finite set $\mathcal P$ of simple orbits distinct
from $\gamma$ and set
\[
                N=\max_{P\in\mathcal P}d_\gamma(P).
\]
Apply Lemma~\ref{lem:approx} to $\mathcal P\cup\{\gamma\}$ and denote
by $\lambda_n=f_n\lambda$ the resulting nondegenerate contact forms.
For all sufficiently large $n$ the same open book has positive page
speed on $M_\gamma$ and the first return times admit a common upper
bound $B$. Indeed, the lifts converge smoothly since the vector fields
converge smoothly and preserve $\gamma$. The transverse rotation
numbers of $\gamma$ converge to $\rho(\gamma)>1$ by continuity of the
translation number of a lift of a circle homeomorphism. In particular
they are greater than one for all sufficiently large $n$.

Having fixed $N$ and $B$, use the assertion of Lemma~\ref{lem:approx} for the action
bound $NB+1$. For all sufficiently large $n$ every periodic orbit of
$\lambda_n$ of action at most $NB$ has Conley--Zehnder index at least
three. The degrees of the orbits in $\mathcal P$ are unchanged, since
these orbits and $\gamma$ are preserved as oriented knots. Thus
Proposition~\ref{prop:finite} applies simultaneously to all elements
of $\mathcal P$ for each such $n$. Fiberedness, Seifert genus and
pairwise linking depend only on the oriented knots, and the self-linking
numbers are unchanged since $\ker\lambda_n=\ker\lambda$. Taking
$\mathcal P$ to consist of one or two orbits proves the theorem for
simple orbits. Finally $\lk(P^m,Q^l)=ml\lk(P,Q)$ whenever $P,Q$ are
distinct simple orbits and $m,l\ge1$.
\end{proof}

\begin{remark}\label{rem:seifert-positive}
For every simple periodic orbit $P$ of the original Reeb flow,
\eqref{eq:rotation}, Theorem~\ref{thm:periodic} and dynamical convexity give
\[
                  \rho_{\rm S}(P)=\rho(P)+2g(P)-1>0 .
\]
This verifies the condition in Definition~\ref{def:rh} for two
ergodic measures carried by the same periodic orbit.
\end{remark}


\section{Global surfaces of section with prescribed boundary}
\label{sec:sections}

Throughout this section $\lambda$ is a dynamically convex contact form on
$S^3$. We write $X=X_\lambda$ and denote its flow by $\phi^t$. Let $K$
be a simple periodic orbit oriented by $X$. As in
Section~\ref{sec:surface}, we identify the interior of the real blow-up
$M_K$ with $S^3\setminus K$. Denote by $y_K\in H^1(M_K;\Z)$ the class
characterized by
\[
           \langle y_K,[c]\rangle=\lk(c,K)
\]
for every $1$-cycle $c$ in $S^3\setminus K$. We use the same notation
for its restriction to the interior and for its image in real cohomology.

Fix tubular coordinates about $K$ in a Seifert framing and denote by
$\varphi\in\R/2\pi\Z$ the meridional angle. Choose a smooth closed
$1$-form $\eta_K$ on $M_K$ representing $y_K$ which agrees with
$d\varphi/(2\pi)$ on a collar of $\partial M_K$. In fact, the difference
between this angular form and any smooth closed representative of $y_K$
has vanishing periods on the meridian and longitude. It is exact on
the collar, and it suffices to add the differential of a primitive
multiplied by a cutoff equal to one near the boundary.

For every $\phi^t$-invariant Borel probability measure $\mu$ on
$S^3\setminus K$ we have
\begin{equation}\label{eq:measure-class}
           \mu\cdot y_K=\int_{S^3\setminus K}\eta_K(X)\,d\mu ,
\end{equation}
see~\cite[Corollary~2.6]{H}. Here $\mu\cdot y_K$ denotes the intersection
number of $\mu$ with $y_K$. The function $\eta_K(X)$ is bounded since
both the form and the lifted vector field are smooth on the compact manifold
$M_K$. If $\eta_K$ is replaced by $\eta_K+df$ with $f\in C^\infty(M_K)$,
the integral does not change since $\int Xf\,d\mu=0$ by invariance.
For a recurrent point at which the time average of $\eta_K(X)$ exists,
this average can be computed by closing long returns in a coordinate
ball disjoint from $K$ and dividing the linking number with $K$ by
the elapsed time. Indeed, the integral of $\eta_K$ on the closing arc
is a difference of values of a local primitive and tends to zero.

\begin{proposition}\label{prop:intersection}
For every periodic orbit $K$ of $X$ and every $\phi^t$-invariant Borel
probability measure $\mu$ on $S^3\setminus K$ we have $\mu\cdot y_K>0$.
\end{proposition}

It suffices to consider simple $K$, since a covering multiplicity
multiplies the linking class by the same positive integer. Extend
$\mu$ to $S^3$ by giving $K$ measure zero. Almost every measure in its
ergodic decomposition gives $K$ measure zero. Thus, in view of
\eqref{eq:measure-class}, it suffices to prove the proposition for
ergodic $\mu$. If $\mu$ is carried by a periodic orbit $Q\ne K$ then,
taking $Q$ simple, we get
\[
          \mu\cdot y_K=\frac{\lk(Q,K)}{\A(Q)}>0
\]
by Theorem~\ref{thm:periodic}. Fix a binding $\gamma$ of a disk open book
as in Subsection~\ref{subsec:braids}. In case $K=\gamma$ we may use
the differential of the page coordinate as representative of
$y_\gamma$. It evaluates positively on the lifted vector field everywhere on
$M_\gamma$.

It remains to consider $K\ne\gamma$ and an ergodic $\mu$ which is not
carried by a periodic orbit. Fix such $K$ and $\mu$. We will construct
$2$-chains bounded by $K$ using a sequence of nondegenerate approximations
of $\lambda$. The main point is to find an open set of positive
$\mu$-measure and a number $\tau>0$ such that, after passage to a subsequence,
every trajectory of the $n$-th flow starting in this set intersects
the $n$-th chain positively in the interval $[-\tau,\tau]$.

\subsection{A two-chain bounded by the prescribed orbit}

Choose a recurrent point $z\in\supp\mu\setminus K$ such that
\[
     \lim_{R\to+\infty}\frac1R\int_0^R f(\phi^t(z))\,dt
                   =\int_{S^3}f\,d\mu
\]
for $f=\eta_K(X)$ and for all $f\in C^0(S^3)$. To make this choice we
extend $\eta_K(X)$ by zero on $K$ and apply the ergodic theorem to this
function and to a countable dense subset of $C^0(S^3)$ in the uniform
norm. The point $z$ cannot be periodic, since otherwise the equalities
for continuous functions would identify $\mu$ with the normalized
measure on its orbit.

By Lemma~\ref{lem:approx} there are nondegenerate contact forms
$\lambda_n=f_n\lambda$ converging to $\lambda$ in $C^\infty$ and
preserving $\gamma$ and $K$ together with their parametrizations.
Write $X_n=X_{\lambda_n}$, denote by $\phi_n^t$ the flow of $X_n$ and
by $\A_n$ the action with respect to $\lambda_n$. Fix a cylindrical
almost complex structure $J$ adapted to $\lambda$ and let $J_n$ be the
cylindrical almost complex structure determined by
$J_n\partial_s=X_n$ and $J_n|_\xi=J|_\xi$. These structures are adapted
to $\lambda_n$ since $d\lambda_n|_\xi=f_n d\lambda|_\xi$, and
$J_n\to J$ smoothly.

Fix $T>\max\{\A(K),\A(\gamma)\}$. There exists $a_0>0$ such that every
periodic orbit of $X$ or of any $X_n$ has period at least $a_0$.
Indeed, in each of finitely many flow boxes covering $S^3$ one of the
coordinates has derivative bounded away from zero along $X$ and along
$X_n$ for all large $n$. Use smaller boxes still covering $S^3$ and
a common positive lower bound for the time to exit the corresponding
larger boxes. Decreasing the bound takes care of the remaining finitely
many vector fields. In particular the set
\[
   F_T=\{q\in S^3\mid \phi^t(q)=q\text{ for some }t\in[a_0,T]\}
\]
is compact. Since $z\notin F_T$, we may fix a closed flow box $D$ for
$X$ with $z\in\Int D$ and $D\cap F_T=\emptyset$. For all sufficiently
large $n$, every periodic orbit of $X_n$ of period at most $T$ misses
$D$. Otherwise we could find $n_i\to\infty$, $q_i\in D$ and
$t_i\in[a_0,T]$ with $\phi_{n_i}^{t_i}(q_i)=q_i$. Passing to a
convergent subsequence of $(q_i,t_i)$ would give a point of $D\cap F_T$.

\smallskip
\noindent\emph{The pieces of the chain.}
Set $N=d_\gamma(K)$. By the argument in the proof of
Theorem~\ref{thm:periodic}, Proposition~\ref{prop:finite} applies to
$\lambda_n$ with this $N$ and a common bound for the return times
for all sufficiently large $n$. Discard finitely many terms so that
this and the conclusion concerning $D$ hold for every $n$. Denote by
$\mathcal P_{n,N}$ the ordered set used in that proposition for
$\lambda_n$. The disk page through $z$, denoted by $\Delta$, is the
same for all $n$.

Fix $n$. We construct a finite rooted tree whose vertices are labeled
by simple periodic orbits of $X_n$. Label the root by $K$. To each
vertex with label $P$ we associate a piece of the chain and specify
its successors as follows.
\begin{enumerate}[label=\textup{(\roman*)}]
\item If $P=\gamma$, associate to the vertex a copy of $\Delta$ and
give it no successors.
\item If $P\ne\gamma$, then $P\in\mathcal P_{n,N}$ and $\A_n(P)<T$,
as verified below. Apply Proposition~\ref{prop:continuation} with
$J_n$, $P$ and the point $z$, using the symplectic surface provided by
Proposition~\ref{prop:finite}. Denote the resulting curve by
$U=(a,u):\dot\Sigma_U\to\R\times S^3$. Associate to the vertex the
projection $u$ of this curve. For each of its negative punctures
asymptotic to $B^m$ with $B$ simple, attach $m$ successors, all with
label $B$. If there are no negative punctures then $(0,z)$ belongs
to the image of $U$.
\end{enumerate}
The assertion used in~(ii) holds at the root. By
\eqref{eq:degree-descent} and~\eqref{eq:action-descent}, the label
of each successor in~(ii) is either $\gamma$ or a predecessor of $P$
in $\mathcal P_{n,N}$ with action strictly smaller than $\A_n(P)$.
In particular every label misses $D$, so $z\notin P$ at every
application of Proposition~\ref{prop:continuation}. The tree is finite
since each vertex has finitely many successors and its depth is
bounded by $\#\mathcal P_{n,N}+1$. Every terminal piece passes
through $z$ after projection.

Let $\mathcal U_n$ be the family of curves $U$ used in~(ii) indexed
by the corresponding vertices, and let $d_n$ be the number of vertices
in~(i). Repetitions are counted throughout. Compactify each
$\dot\Sigma_U$ by adding a circle at every puncture. By the asymptotic
formula, $u$ extends continuously to this compactification, mapping
each added circle to its parametrized asymptotic orbit. Sum the
push-forwards of oriented fundamental chains of these compactifications
and $d_n$ copies of the oriented disk $\Delta$. At each negative
puncture over $B^m$ the corresponding boundary cycle and the $m$
positive cycles of its successors add up to zero in $H_1(B;\Z)$.
Adding a singular $2$-chain supported in $B$ we can cancel these
cycles at the chain level. We thus obtain an integral $2$-chain $S_n$
in $S^3$ with
\[
                            \partial S_n=K ,
\]
where on the right we take the oriented cycle at the root. Write
$|S_n|$ for the compact union of the images of all pieces, including
the asymptotic circles. For a form on $\R\times S^3$ we write
$\int_U$ for the integral of its pullback to $\dot\Sigma_U$ and
use the same convention for forms pulled back from $S^3$.
Adding~\eqref{eq:action-descent} over the vertices, with empty sums
allowed at terminal vertices, gives
\begin{equation}\label{eq:chain-area}
       \sum_{U\in\mathcal U_n}\int_U d\lambda_n+d_n\A_n(\gamma)
                       =\A_n(K)<T .
\end{equation}
Indeed all actions cancel in pairs except for the action at the root.

\smallskip
\noindent\emph{Counting intersections.}
Let $c:[a,b]\to S^3$ be an arc of a trajectory of $X_n$ disjoint
from the orbits labeling the tree and such that $c(a),c(b)\notin|S_n|$.
By $c\cdot S_n$ we mean the sum of the local intersection numbers,
counted on the parametrizing domains and with repetitions of the pieces.
For each holomorphic piece these are the local intersection numbers
of $U$ with the strip $(s,t)\mapsto(s,c(t))$, $a<t<b$, by the
flow box computation of Section~\ref{sec:induction}. The strip is
$J_n$-holomorphic. Local coincidence is impossible since $U$ has
positive $d\lambda_n$-area. Indeed the projection of its differential
to $\xi$ would vanish on an open set and hence everywhere by unique
continuation. The intersections are isolated and positive, and there
are only finitely many since sufficiently far out the ends miss the
compact arc $c$. For the copies of $\Delta$ this follows from positive
transversality. If $e$ is a path from $c(b)$ to $c(a)$ disjoint from
$|S_n|$, we obtain
\[
                         \lk(c*e,K)=c\cdot S_n .
\]
To compute the intersection one may truncate all ends sufficiently
far out and complete the chain inside tubes about the asymptotic
orbits disjoint from $c*e$.

\subsection{An area estimate near a nonperiodic point}

Fix $n$ and $U=(a,u)\in\mathcal U_n$. For an interval $I\subset\R$
the notation $\int_{U\cap(I\times S^3)}$ refers to integration over
$a^{-1}(I)$. The map $a$ is proper by the asymptotics at all punctures.
For a regular value $h$ of $a$ orient $a^{-1}(h)$ as the boundary of
$\{a\le h\}$. If $P$ is the positive asymptotic limit of $U$, Stokes'
theorem above height $h$ gives
\[
       \int_{a^{-1}(h)}u^*\lambda_n
            =\A_n(P)-\int_{\{a\ge h\}}u^*d\lambda_n\le T.
\]
Here all negative punctures are below height $h$ sufficiently far
out on the ends. The forms $U^*(ds\wedge\lambda_n)$ and $u^*d\lambda_n$
are nonnegative, and the former vanishes at critical points of $a$.
Integrating over the regular levels we obtain, for every nonnegative
$\chi\in C^\infty_c(\R)$,
\begin{equation}\label{eq:height-action}
              \int_U\chi(s)\,ds\wedge\lambda_n
                         \le T\int_\R\chi(s)\,ds .
\end{equation}
Put $Y=(-1,2)\times S^3$ and let $U^j=(a-j,u)$ for $j\in\Z$.
By~\eqref{eq:chain-area} and~\eqref{eq:height-action},
\[
        \int_{U^j\cap Y}d(e^s\lambda_n)
        \le e^2\left(\int_U d\lambda_n+3T\right)\le4e^2T
\]
for all $n$, $U\in\mathcal U_n$ and $j\in\Z$. In the second term we
used~\eqref{eq:height-action} with cutoffs increasing to the
characteristic function of $(j-1,j+2)$.

\begin{lemma}\label{lem:height-area}
There exist $\eps>0$ and $n_0$ such that for all $n\ge n_0$,
$U\in\mathcal U_n$ and $j\in\Z$,
\[
  \im U\cap([j,j+1]\times D)\ne\emptyset
   \quad\Longrightarrow\quad
   \int_{U\cap((j-1,j+2)\times S^3)}d\lambda_n\ge\eps .
\]
\end{lemma}

\begin{proof}
Arguing by contradiction we find $n_i\to\infty$, $U_i\in\mathcal U_{n_i}$
and $j_i\in\Z$ such that $U_i^{j_i}$ meets $[0,1]\times D$ and
\[
                  \lim_{i\to\infty}
                  \int_{U_i^{j_i}\cap Y}d\lambda_{n_i}=0 .
\]
Consider the images of $U_i^{j_i}$ in $Y$ as holomorphic subvarieties
with multiplicity one. They are relatively closed by properness, and
the area bound just obtained applies to the images since it applies
to the parametrizations. The compatible pairs
$(d(e^s\lambda_{n_i}),J_{n_i})$ converge smoothly on compact subsets
of $Y$ to $(d(e^s\lambda),J)$. Applying the local compactness theorem
of Taubes~\cite[Proposition~3.8, p.~250]{T} to the restrictions to an
exhaustion of $Y$ we obtain, after passage to a subsequence, a
$J$-holomorphic subvariety $C\subset Y$ of finite $d(e^s\lambda)$-area.
Convergence is geometric. In particular the supports converge locally
and the integration currents converge to a current $\mathcal C$
supported on $C$, with positive integer multiplicities on the
irreducible components. Since $[0,1]\times D$ is compact in $Y$,
there exists $(s_0,q)\in C\cap([0,1]\times D)$.

For every nonnegative $\psi\in C^\infty_c(Y)$ and every nonnegative
$\chi\in C^\infty_c((-1,2))$ we have
\[
         \mathcal C(\psi\,d\lambda)=0,\qquad
         \mathcal C(\chi(s)\,ds\wedge\lambda)
                         \le T\int_{-1}^2\chi(s)\,ds .
\]
The first assertion follows from the choice of $U_i,j_i$ and the second
from~\eqref{eq:height-action} applied after translation. In both cases
one can use the corresponding forms involving $\lambda_{n_i}$ as test
forms before taking the limit, since the currents have locally bounded
mass and the forms converge smoothly on compact sets.

It follows that every regular tangent plane of $C$ is spanned by
$\partial_s$ and $X$. In fact these are the only complex lines on
which $d\lambda$ vanishes. We claim that the image of
\begin{equation}\label{eq:cylinder-map}
   F_q:(-1,2)\times\R\longrightarrow Y,\qquad
                F_q(s,t)=(s,\phi^t(q))
\end{equation}
is contained in $C$. The set $F_q^{-1}(C)$ is closed and contains
$(s_0,0)$. To see that it is open, take $(s,t)\in F_q^{-1}(C)$ and
a local parametrized branch of $C$ through $F_q(s,t)$. In a flow box
for $X$ the two transverse coordinates are constant on this branch,
since their differentials vanish at regular points and hence everywhere
on the parametrizing disk. In the remaining coordinates, height and
flow time, the branch is a nonconstant holomorphic map to an open
subset of $\C$. The open mapping theorem proves the claim, including
when $F_q(s,t)$ is a singular point of $C$.

Since $q\in D$ and $D\cap F_T=\emptyset$, there is $L>T$ such that
$t\mapsto\phi^t(q)$ is injective on $[0,L]$. Indeed if $q$ is periodic
choose $L$ strictly between $T$ and its least period. Otherwise any
$L>T$ will do. Take $\chi$ as above with integral one. The embedded
strip $F_q((-1,2)\times[0,L])$ contributes at least $L$ to
$\mathcal C(\chi(s)\,ds\wedge\lambda)$ since
$F_q^*(ds\wedge\lambda)=ds\wedge dt$ and every multiplicity is at
least one. This contradicts the upper bound $T$.
\end{proof}

\subsection{Intersections along nearby trajectories}

\begin{lemma}\label{lem:crossing-neighborhood}
After passage to a subsequence there exist $\tau>0$, an open
neighborhood $U_0$ of $z$ and coordinate balls $V_\pm$ about
$\phi^{\pm\tau}(z)$, all contained in $\Int D$, such that the following
hold for all sufficiently large $n$.
\begin{enumerate}[label=\textup{(\roman*)}]
\item $V_\pm\cap |S_n|=\emptyset$.
\item For every $y\in U_0$ the arc
$c_{n,y}:[-\tau,\tau]\to S^3$, $c_{n,y}(t)=\phi_n^t(y)$, takes values
in $D$, satisfies $c_{n,y}(\pm\tau)\in V_\pm$ and
$c_{n,y}\cdot S_n\ge1$.
\end{enumerate}
\end{lemma}

\begin{proof}
For each $n$ put
\[
   I_n=\{(U,j)\in\mathcal U_n\times\Z\mid
             \im U\cap([j,j+1]\times D)\ne\emptyset\}.
\]
Each occurrence of a repeated piece has its own index in $\mathcal U_n$.
For any $h\in\R$ there are at most three integers $j$ such that
$h\in(j-1,j+2)$. Consequently Lemma~\ref{lem:height-area}
and~\eqref{eq:chain-area} give, for all sufficiently large $n$,
\[
      \eps\,\# I_n
      \le\sum_{(U,j)\in I_n}
             \int_{U\cap((j-1,j+2)\times S^3)}d\lambda_n
      \le 3\sum_{U\in\mathcal U_n}\int_U d\lambda_n<3T .
\]
In particular we need no uniform bound on the number of pieces whose
projections miss $D$.

Passing to a subsequence we may assume that $\#I_n=l$ is independent
of $n$. Label the elements of $I_n$ by $1,\ldots,l$. For each label
translate the corresponding curve by $-j$ and restrict it to $Y$ as
in the proof of Lemma~\ref{lem:height-area}. The area bound $4e^2T$
and~\cite[Proposition~3.8]{T} yield, on a common subsequence, limiting
subvarieties $C_1,\ldots,C_l$ in $Y$ of finite area. Denote by
$\pi:Y\to S^3$ the projection onto the second factor and set
\[
     F=(\Delta\cap D)\ \cup\
          \bigcup_{i=1}^l\pi\big(C_i\cap([0,1]\times D)\big).
\]
This is a compact subset of $D$. If $q_n\in|S_n|\cap D$ and
$q_n\to q$ along any further subsequence then $q\in F$. Indeed, we
may suppose that all $q_n$ lie on $\Delta$, or that each $q_n$ has
a preimage on a holomorphic piece. The orbits labeling the tree
miss $D$. In the latter case the height of this preimage belongs to
some $[j,j+1]$, giving an element of $I_n$. Passing to a further
subsequence, the label is fixed and the translated heights converge
in $[0,1]$. The assertion follows from local convergence of supports.

Choose $\tau_0>0$ so small that the arc
$t\mapsto\phi^t(z)$, $|t|\le2\tau_0$, lies in $\Int D$. We claim that
\[
          \{t\in[-\tau_0,\tau_0]\mid\phi^t(z)\in F\}
\]
is finite. The intersections with $\Delta$ are isolated by transversality
and finite by compactness. For $i\in\{1,\ldots,l\}$ consider the map
$F_z$ of~\eqref{eq:cylinder-map}. The restriction to any sufficiently
small open rectangle is an embedded $J$-holomorphic strip. If
$F_z^{-1}(C_i)$ had infinitely many points in
$[0,1]\times[-\tau_0,\tau_0]$, there would be an accumulation point
in this rectangle. By local finiteness of the parametrized branches
of $C_i$ and positivity of isolated intersections
\cite[Theorem~2.10.2]{W3}, a branch would coincide locally with the
strip. More precisely the interior of $F_z^{-1}(C_i)$ would be nonempty.
This interior is also closed in $(-1,2)\times\R$. At any limit of
points of the interior, the same argument applied in a small open
rectangle gives local coincidence. It follows that $C_i$ contains
the entire image of $F_z$. Since $z$ is nonperiodic,
$F_z|_{[0,1]\times[-R,R]}$ is an embedding for every $R>0$ and
\[
   \int_{[0,1]\times[-R,R]}F_z^*d(e^s\lambda)=2R(e-1).
\]
This contradicts finiteness of the area of $C_i$ and proves the claim.

Choose $0<\tau<\tau_0$ such that $x_\pm=\phi^{\pm\tau}(z)$ both lie
outside $F$. Take disjoint coordinate balls $V_\pm$ about $x_\pm$
with closures in $\Int D\setminus F$. By the defining property of
$F$ established above, both closures miss $|S_n|$ for all sufficiently
large $n$. This proves~(i). By continuous dependence of the flows on
the initial point and uniform convergence on bounded time intervals,
we can choose an open neighborhood $U_0$ of $z$ with closure in
$\Int D$ such that $c_{n,y}([-\tau,\tau])\subset\Int D$ and
$c_{n,y}(\pm\tau)\in V_\pm$ for every $y\in U_0$ and all sufficiently
large $n$.

Fix such $n,y$. Concatenate $c_{n,y}$ with the reverse of $c_{n,z}$,
joining the two pairs of endpoints by paths in the respective balls.
The resulting loop lies in the contractible box $D$ disjoint from $K$,
and hence has linking number zero with $K$. Since the joining paths
miss $|S_n|$ and $\partial S_n=K$, this gives
\[
                   c_{n,y}\cdot S_n=c_{n,z}\cdot S_n\ge1 .
\]
The last inequality holds because the tree has at least one terminal
vertex, every terminal piece passes through $z=c_{n,z}(0)$, and all
local intersections have positive multiplicities.
\end{proof}

\begin{proof}[Conclusion of the proof of Proposition~\ref{prop:intersection}]
Keep the subsequence, the number $\tau>0$ and the open sets given by
Lemma~\ref{lem:crossing-neighborhood}. Put $x=\phi^{-\tau}(z)$ and
$V=V_-$. Since $x$ is a fixed time translate of $z$, it is recurrent
and has the same time averages as $z$ for all the bounded functions
considered above. Fix $b\in C^0(S^3,[0,1])$ supported in $U_0$ with
$b(z)=1$. In particular $\int b\,d\mu>0$ since $z\in\supp\mu$.

Let $R_j\to+\infty$ be a sequence such that $\phi^{R_j}(x)\to x$.
Discarding finitely many terms we may assume that $R_j>2\tau$ and
$\phi^{R_j}(x)\in V$ for every $j$. Denote by $c_{R_j}$ the loop
obtained by following $\phi^t(x)$ for $0\le t\le R_j$ and returning
to $x$ along the straight segment in coordinates on $V$.

Fix $j$ and write $R=R_j$. For every sufficiently large $n$, depending
on $R$, we have $\phi_n^R(x)\in V$. Close the arc
$t\mapsto\phi_n^t(x)$, $0\le t\le R$, in the same way and denote the
resulting loop by $c_{n,R}$. Uniform convergence on $[0,R]$ implies
that $c_{n,R}$ is homotopic to $c_R$ in $S^3\setminus K$, since the
compact image of $c_R$ misses $K$. The trajectory of $x$ under $X_n$
misses the orbits labeling the tree since they are invariant and
disjoint from $D$. The closing arc misses $|S_n|$ by
Lemma~\ref{lem:crossing-neighborhood}~(i). Thus $\lk(c_R,K)$ equals
the number of intersections of the trajectory segment with $S_n$
counted with positive local multiplicities.

Let $E_{n,R}\subset(0,R)$ be the finite set of intersection times.
For every $t\in[\tau,R-\tau]$ such that $\phi_n^t(x)\in U_0$, part~(ii)
of the lemma gives an intersection in $[t-\tau,t+\tau]$. Hence
\[
  \{t\in[\tau,R-\tau]\mid\phi_n^t(x)\in U_0\}
        \subset\bigcup_{s\in E_{n,R}}[s-\tau,s+\tau].
\]
Since $0\le b\le1$ and $\#E_{n,R}\le\lk(c_R,K)$, we obtain
\begin{equation}\label{eq:visit-lower-bound}
       \lk(c_R,K)\ge\frac{1}{2\tau}
                      \int_\tau^{R-\tau} b(\phi_n^t(x))\,dt .
\end{equation}
First let $n\to\infty$ along our subsequence with $R$ fixed.
The left hand side is independent of $n$ and the right hand side
converges to the same expression with $\phi^t$ in place of $\phi_n^t$.
This gives the desired inequality for the original flow for every
$R=R_j$. The integrals of $\eta_K$ on the closing arcs in $V$ tend
to zero. Dividing by $R_j$ and then letting $j\to\infty$ we get
\[
  \mu\cdot y_K=\lim_{j\to\infty}\frac{\lk(c_{R_j},K)}{R_j}
             \ge \frac{1}{2\tau}\int_{S^3}b\,d\mu>0 .
\]
Here we used the choice of $x$ for the functions $\eta_K(X)$ and $b$.
\end{proof}

\subsection{The open book}

\begin{proof}[Proof of Theorem~\ref{thm:sections}]
Let $L=K_1\cup\cdots\cup K_m$, $m\ge1$, where the $K_i$ are pairwise
distinct simple periodic orbits. For $1\le i\le m$ denote by $\iota_i$
the inclusion of $S^3\setminus L$ into $S^3\setminus K_i$ and put
\[
           y_L=\sum_{i=1}^m\iota_i^*y_{K_i}
                     \in H^1(S^3\setminus L;\Z).
\]
This is the class dual to an oriented Seifert surface for $L$ with
boundary orientation given by $X$, since it evaluates to one on every
positive meridian and these meridians generate the first homology of
the complement. For every invariant probability measure $\mu$ on
$S^3\setminus L$, Proposition~\ref{prop:intersection} gives
\begin{equation}\label{eq:link-measure}
          \mu\cdot y_L=\sum_{i=1}^m\mu\cdot y_{K_i}>0 .
\end{equation}
In the $i$-th summand we regard $\mu$ as a measure on $S^3\setminus K_i$
by giving all other components of $L$ measure zero.

For every $i$ choose tubular coordinates $(t_i,r_i e^{i\varphi_i})$
in a Seifert framing about $K_i$, where $t_i\in\R/\Z$ on $K_i$ is Reeb
time divided by $\A(K_i)$ and $\varphi_i\in\R/2\pi\Z$. By
Remark~\ref{rem:seifert-positive} and Lemma~\ref{lem:polar} we may
choose them so that $d\varphi_i$ is positive on the lifted vector field up
to and including the boundary torus. Put
\begin{equation}\label{eq:meridian-link}
         \eta_i=\frac{1}{2\pi}d\varphi_i+\ell_i\,dt_i,\qquad
         \ell_i=\sum_{j\ne i}\lk(K_i,K_j).
\end{equation}
The restriction of $y_L$ to the punctured tube is represented by
$\eta_i$. Indeed the periods of both are one on the meridian and
$\ell_i$ on the Seifert longitude. In the normalization of
\cite[equation~(6)]{HSS1} this gives
\[
     2\pi\rho^{y_L}(K_i)=\rho(K_i)+\slk(K_i)+\ell_i
                         =\rho(K_i)+2g(K_i)-1+\ell_i>0 .
\]
Here we used~\eqref{eq:rotation}, Theorem~\ref{thm:periodic} and
$\rho(K_i)>1$. When $m=1$ the sum defining $\ell_i$ is zero.
Together with~\eqref{eq:link-measure} this verifies the hypotheses of
\cite[Theorem~1.3]{H}, recalled in~\cite[Theorem~2.11]{HSS1}.

We give the construction on the blow-up in order to obtain
$\partial$-strong positive global surfaces of section. Denote by $M_L$ the real
blow-up along $L$, and by $\widehat X,\widehat\phi^t$ the lifted
vector field and its flow. As before, identify $y_L$ with a class on $M_L$
using the inclusion of the interior. On the boundary torus over $K_i$
we have $dt_i(\widehat X)=1/\A(K_i)$. Since $\ell_i\ge0$, we may
choose pairwise disjoint closed collars on which $\eta_i(\widehat X)>0$.
As in the construction of $\eta_K$, cutting off primitives of exact
differences gives a smooth closed representative $\eta$ of $y_L$
agreeing with $\eta_i$ on smaller collars of all boundary components.

For every $\widehat\phi^t$-invariant probability $\nu$ on $M_L$,
\[
                      \int_{M_L}\eta(\widehat X)\,d\nu>0 .
\]
In fact the interior and the boundary are invariant. Normalize each
nonzero restriction of $\nu$ to have mass one and use
\eqref{eq:link-measure} on the interior and pointwise positivity
on the boundary. We claim that there are $\delta>0$ and $H_0>0$
such that for all $H\ge H_0$ and all $q\in M_L$,
\[
   \frac1H\int_0^H\eta(\widehat X)(\widehat\phi^t(q))\,dt\ge2\delta .
\]
Otherwise there exist $H_j\to+\infty$ and $q_j\in M_L$ for which
the averages are less than $1/j$. By compactness, a subsequence of
the probability measures $H_j^{-1}\int_0^{H_j}\delta_{\widehat\phi^t(q_j)}dt$
converges weakly to a probability $\nu$. Translating the integration
interval by any fixed time changes the average of a continuous function
by a quantity tending to zero. Thus $\nu$ is invariant and
$\int\eta(\widehat X)\,d\nu\le0$, a contradiction.

Fix $H\ge H_0$. Since $d\eta=0$, Cartan's formula gives
\[
  \eta_H=\frac1H\int_0^H(\widehat\phi^t)^*\eta\,dt=\eta+df,\qquad
  f(q)=\frac1H\int_0^H (H-t)\eta(\widehat X)(\widehat\phi^t(q))\,dt .
\]
In particular $\eta_H(\widehat X)\ge2\delta$. On the closed collars
where $\eta=\eta_i$ take a common positive lower bound $a$ for
$\eta(\widehat X)$ and a constant $C>0$ such that
$|dr_i(\widehat X)|\le Cr_i$. The latter bound follows from smoothness
and tangency to the boundary. Choose a smooth function
$\chi:M_L\to[0,1]$ equal to zero near the boundary, equal to one off
these collars and depending only on $r_i$ in each collar, with
\[
         C(1+\|f\|_{C^0})\sup_{i,r_i}|r_i\chi'(r_i)|
                           <\tfrac12\min\{a,2\delta\}.
\]
This can be done by using a transition over a sufficiently long
interval of $\log r_i$ as in Section~\ref{sec:prelim}. The closed form
\[
        \beta=\eta+d(\chi f)=(1-\chi)\eta+\chi\eta_H+f\,d\chi
\]
represents $y_L$, agrees with $\eta_i$ near the $i$-th boundary
component and satisfies $\beta(\widehat X)>0$ everywhere.

Fix $q_0\in M_L$ and define
\[
   \Pi:M_L\longrightarrow\R/\Z,\qquad
   \Pi(q)=\int_{q_0}^q\beta\pmod{\Z}.
\]
The map is well defined since the periods of $\beta$ are integral.
The complete vector field $\widehat X/\beta(\widehat X)$ is tangent to the
boundary and has $\Pi$-speed one. Its flow provides local trivializations
of $\Pi$, also on the boundary. The fibers are connected. Indeed the
homomorphism induced on fundamental groups is onto since a meridian
maps with degree one, and $M_L$ is connected. Near the $i$-th boundary
component we have, for some $c_i\in\R/\Z$,
\[
                 \Pi=\frac{\varphi_i}{2\pi}+\ell_i t_i+c_i
                         \pmod{\Z}.
\]
Since $\ell_i$ is an integer, replacing the transverse coordinate
$r_i e^{i\varphi_i}$ by $r_i e^{i(\varphi_i+2\pi\ell_i t_i)}$ is a
smooth change of framing. The fibers therefore blow down to smooth
pages of an open book with binding $L$. Each boundary circle of
a fiber maps diffeomorphically onto the corresponding $K_i$.

To check the orientations, fix a page $S$ and orient its interior
by positive transversality to $X$. Since $d\Pi(\widehat X)>0$,
the algebraic intersection number of an oriented loop in
$S^3\setminus L$ with $S$ is the degree of its composition with
$\Pi$. In particular, for every $i$ a small positive meridian $\mu_{K_i}$ of
$K_i$ has intersection number $y_L(\mu_{K_i})=1$ with $S$.
This number is $+1$ or $-1$ according as the boundary orientation
of $S$ along $K_i$ agrees or disagrees with the orientation of
$K_i$ by $X$. Hence the two orientations agree for every $i$.

Finally, put $b_0=\min_{M_L}\beta(\widehat X)>0$. For every
$q\in M_L$ and every $\theta\in\R/\Z$ there exist
$-1/b_0\le t_-<0<t_+\le 1/b_0$ such that
$\Pi(\widehat\phi^{t_\pm}(q))=\theta$. Indeed, any lift of the
page coordinate along the trajectory of $q$ has derivative at
least $b_0$. This applies also to trajectories in $\partial M_L$.
Since the fibers are transverse to $\widehat X$ up to their
boundaries, the characterization following
Definition~\ref{def:partial-strong} shows that each page is a
$\partial$-strong positive global surface of section.

\end{proof}

\subsection{A uniform estimate for orbits of bounded period}

We derive a uniform version of Proposition~\ref{prop:intersection} when
the period of the prescribed orbit is bounded. We allow the vector field
to vary. For a smooth nonsingular vector field $Y$ and a simple periodic
orbit $P$ of $Y$ write $T_Y(P)$ for its least period and orient $P$ by $Y$.
If $\nu$ is a $Y$-invariant probability on $S^3\setminus P$, define
$\nu\cdot y_P$ by~\eqref{eq:measure-class} with $Y$ in place of $X$,
using a smooth closed representative on the blow-up along $P$.

\begin{proposition}\label{prop:bounded}
For every $T>0$ there exist $c_T>0$ and a $C^1$ neighborhood
$\mathcal V_T$ of $X=X_\lambda$ such that
\[
                     \frac{\nu\cdot y_P}{T_Y(P)}\ge c_T
\]
for every smooth $Y\in\mathcal V_T$, every simple periodic orbit
$P$ of $Y$ with $T_Y(P)\le T$ and every $Y$-invariant probability
measure $\nu$ on $S^3\setminus P$. In particular, for all distinct
simple periodic orbits $P,Q$ of $X$,
\[
     \min\{\A(P),\A(Q)\}\le T
      \quad\Longrightarrow\quad
     \frac{\lk(P,Q)}{\A(P)\A(Q)}\ge c_T .
\]
\end{proposition}

\begin{proof}
Suppose that the first assertion fails for some $T>0$. For each
$n\ge1$ choose a smooth vector field $Y_n$ at $C^1$ distance less than $1/n$
from $X$, a simple periodic orbit $P_n$ of $Y_n$ with least period
$T_n\le T$ and an invariant probability $\nu_n$ on $S^3\setminus P_n$
such that
\[
                         \frac{\nu_n\cdot y_{P_n}}{T_n}<\frac1n .
\]
We may suppose that all $Y_n$ are nonsingular. Denote their flows by
$\phi_n^s$. As before, flow boxes give a common positive lower bound
for $T_n$. Choose $q_n\in P_n$ and pass to a subsequence such that
$q_n\to q$ and $T_n\to T'\in(0,T]$. Then $\phi^{T'}(q)=q$. Denote
by $K$ the simple orbit of $X$ through $q$ and write $T'=m\A(K)$,
$m\in\Z_{>0}$. The maps $\R/\Z\ni u\mapsto\phi_n^{uT_n}(q_n)$
converge in $C^1$ to the parametrization $u\mapsto\phi^{uT'}(q)$
of $K^m$. We allow $m>1$.

By Remark~\ref{rem:seifert-positive} and Lemma~\ref{lem:polar} choose
Seifert coordinates $(t,z)\in(\R/\Z)\times\C$ in a tube about $K$
such that $t$ is normalized Reeb time along $K$ and $d\arg z$ is
positive on the lifted vector field up to the boundary. Take a smooth closed
representative $\eta$ of $y_K$ on $M_K$ agreeing with
$d\arg z/(2\pi)$ near $\partial M_K$. By the averaging argument in
the proof of Theorem~\ref{thm:sections}, with $L=K$, there exist
$H,\delta>0$ such that
\begin{equation}\label{eq:uniform-H}
          \frac1H\int_0^H \eta(X)(\phi^s(x))\,ds\ge 2\delta
                      \qquad \forall x\in M_K .
\end{equation}
Here $X,\phi^s$ also denote the lifts to $M_K$.

\smallskip
\noindent\emph{Representatives of the linking classes.}
Fix $0<r_1<r_2$ such that the closed tube $|z|\le r_2$ is contained
in the coordinate domain, $\eta=d\arg z/(2\pi)$ for $0<|z|\le r_2$
and $dt(X)>0$ throughout the tube. For all sufficiently large $n$,
$dt(Y_n)$ is bounded away from zero on this tube and $P_n$ lies in
$|z|<r_1/2$. The longitude projection restricted to $P_n$ is a
covering of degree $m$ by the above $C^1$ convergence. Thus over the
lifted longitude $t\in\R$ the strands of $P_n$ are smooth functions
$b_{n,i}(t)$, $1\le i\le m$, pairwise distinct at each $t$. Translation
by one permutes the functions and
\[
       \max_{1\le i\le m}\sup_{t\in\R}
                \big(|b_{n,i}(t)|+|b'_{n,i}(t)|\big)\longrightarrow0 .
\]
On the complement of $P_n$ in $|z|<r_1$ put
\[
                \eta_n=\frac1{2\pi}\sum_{i=1}^m
                               d\arg(z-b_{n,i}(t)).
\]
The sum is invariant under permutation of labels and descends to the
tube. On the annulus $r_1\le|z|\le r_2$ the same sum differs from
$m\eta$ by $dG_n$, where
\[
              G_n(t,z)=\frac1{2\pi}\sum_{i=1}^m
                              \arg(1-b_{n,i}(t)/z).
\]
Here we use the branch of the argument vanishing at $1$ on
$\{w\in\C\mid |w-1|<1/2\}$. Thus $G_n$ is single-valued and tends
to zero in $C^1$ on the annulus. Fix a smooth radial cutoff $\chi$
equal to one near $r_1$ and zero near $r_2$. Extend $\eta_n$ by
$m\eta+d(\chi G_n)$ on the annulus and by $m\eta$ outside the tube.
The resulting closed form has integral one on a sufficiently small
positive meridian of any strand, so represents $y_{P_n}$. It extends
smoothly to the blow-up along $P_n$. Indeed, near a point of one strand
the corresponding summand is a meridional angular form in coordinates
centered on that strand and the remaining summands are smooth across it.

\smallskip
\noindent\emph{The uniform estimate.}
We claim that for all sufficiently large $n$,
\begin{equation}\label{eq:uniform-braid}
      \frac1H\int_0^H\eta_n(Y_n)(\phi_n^s(x))\,ds\ge m\delta
                   \qquad \forall x\in S^3\setminus P_n .
\end{equation}
Otherwise pass to a subsequence and choose $x_n\notin P_n$ violating
this inequality, with $x_n\to x\in S^3$. If $x\notin K$, the arc
$\phi^{[0,H]}(x)$ is compact and disjoint from $K$. On a fixed compact
neighborhood of this arc disjoint from $K$ the forms $\eta_n$ converge
uniformly to $m\eta$ by construction. The arcs $\phi_n^{[0,H]}(x_n)$
converge uniformly to the given arc, so the lower limit of the averages
is at least $2m\delta$ by~\eqref{eq:uniform-H}.

Suppose $x\in K$. Write the arc $\phi_n^s(x_n)$ in coordinates as
$(t_n(s),z_n(s))$, $0\le s\le H$, choosing lifts so that $t_n(0)\to t_0$
for some lift $t_0$ of the longitude of $x$. These arcs lie in
$|z|<r_1$ for all large $n$ and $(t_n,z_n)$ converges in $C^1$ to
$(t_0+s/\A(K),0)$. With $t$ as independent variable, the transverse
equations for $Y_n$ and $X$ are respectively
\[
    z'=V_n(t,z)=\frac{dz(Y_n)}{dt(Y_n)},\qquad
    z'=V(t,z)=\frac{dz(X)}{dt(X)} .
\]
In particular $V_n\to V$ in $C^1$ and $b'_{n,i}(t)=V_n(t,b_{n,i}(t))$.
Fix a label $i$. Since $x_n\notin P_n$, the difference
$w_{n,i}(s)=z_n(s)-b_{n,i}(t_n(s))$ never vanishes and satisfies
\[
 \frac{d}{ds}w_{n,i}(s)=
 \left[t_n'(s)\int_0^1 D_zV_n\big(t_n(s),b_{n,i}(t_n(s))
                                +u w_{n,i}(s)\big)\,du\right] w_{n,i}(s).
\]
The real $2\times2$ matrices in brackets converge uniformly on $[0,H]$
to $\A(K)^{-1}D_zV(t_0+s/\A(K),0)$. This is precisely the generator
of the normal linearized equation in Reeb time, since $V(t,0)=0$
for every $t$. Pass to a common subsequence such that for all $i$
the unit vectors $w_{n,i}(0)/|w_{n,i}(0)|$ converge. It follows that
$w_{n,i}/|w_{n,i}(0)|$ converges in $C^1([0,H])$ to a nowhere
vanishing solution $w_i$ of this normal linearized equation.

Let $\hat x_i\in\partial M_K$ be the ray at $x$ represented by $w_i(0)$.
The contribution of the $i$-th summand of $\eta_n$ to the left hand
side of~\eqref{eq:uniform-braid} converges to
\[
    \frac1{2\pi H}\int_0^H
       \frac{\det(w_i(s),w_i'(s))}{|w_i(s)|^2}\,ds
     =\frac1H\int_0^H\eta(X)(\phi^s(\hat x_i))\,ds\ge2\delta .
\]
Indeed a constant positive rescaling has no effect on the change of
argument, and the flow on the boundary is the normal linearized flow
on rays. Summing over $i$ gives the same contradiction as before.
This proves~\eqref{eq:uniform-braid}.

For each $n$, $\eta_n(Y_n)$ is bounded since it extends smoothly to
the blow-up along $P_n$. Integrating~\eqref{eq:uniform-braid} against
$\nu_n$ and using invariance we obtain
\[
       \frac{\nu_n\cdot y_{P_n}}{T_n}\ge\frac{m\delta}{T},
\]
contrary to the choice of the sequence. Finally, if $\A(P)\le T$,
apply the first assertion to $Y=X$ and the normalized measure carried
by $Q$. This gives the desired bound, and the case $\A(Q)\le T$
follows by symmetry.
\end{proof}


\section{From periodic orbits to right-handedness}\label{sec:boxes}

Let $\lambda$ be a dynamically convex contact form on $S^3$ satisfying
\eqref{eq:growth}. As before, $X=X_\lambda$ and $\phi^t$ denotes the flow
of $X$. We fix a global $d\lambda$-symplectic frame $\tau$ of $\xi$ and
constants $a>0$, $b\geq 0$ as in~\eqref{eq:growth}. We shall use
\[
              a_0=\frac{a}{2\pi},\qquad b_0=\frac{b}{2\pi}.
\]
Thus the variation of the argument in $\tau$ of any nonzero solution
of the linearized equation in $\xi$, divided by $2\pi$, is bounded from
below by $a_0 t-b_0$ on every interval of length $t\geq 0$.

Proposition~\ref{prop:bounded} gives a positive lower bound for the
normalized linking number of two periodic orbits if one of the periods
is bounded by a prescribed constant $T$. We have no estimate for the
constants $c_T$ in that proposition as $T\to+\infty$. The argument below
uses only the results on periodic orbits proved in
Section~\ref{sec:induction}.

Suppose, for instance, that two distinct nonperiodic trajectories
visit the same flow box infinitely often. On each of them take an arc
from the exit disk of the box to the next intersection with the entrance
disk. We shall modify $\lambda$ in the interior of the box in such a way
that both arcs extend to periodic Reeb orbits of the modified contact
form. There are two requirements on the modification. The first is that
the two strands introduced in the box wind sufficiently many times
around each other in the negative sense. The second is that the modified
contact form be dynamically convex. In particular we have to control
the rotation of the linearized flow along \emph{every} periodic orbit
of the modified Reeb flow passing through the box. We shall see that
the length of the box can be fixed in terms of $a_0,b_0$ before the two
arcs are chosen.

\subsection{An isotopy of the disk}

For $r>0$ let $D_r=\{z\in\C\mid |z|<r\}$, write $z=x+iy$ and set
$\omega=dx\wedge dy$. Given a smooth time-dependent Hamiltonian
$H$ on $D_r$, we write $H_s=H(s,\cdot)$ and use the convention
$\iota_{X_{H_s}}\omega=-dH_s$. If $v\colon [s_0,s_1]\to\C\setminus\{0\}$
is continuous and $\theta$ is a continuous lift of its argument, put
\[
  \wind_{s\in[s_0,s_1]}v(s)=\frac{\theta(s_1)-\theta(s_0)}{2\pi}.
\]
This is defined also when the two end points are distinct.

\begin{lemma}\label{lem:box-motion}
There exists $C>0$ such that for every $r>0$ and all
$u_1,u_2,v_1,v_2\in D_r$ satisfying $u_1\ne u_2$ and $v_1\ne v_2$,
there exists $H\in C^\infty_c((0,1)\times D_r,\R)$ with the following
properties. The isotopy $f_s$ generated by $H$, $0\leq s\leq 1$,
satisfies
\begin{align}
  &f_0=\id,\qquad f_1(u_i)=v_i\quad (i=1,2), \nonumber\\
  &\wind_{s\in[0,1]}\big(f_s(u_2)-f_s(u_1)\big)\le -5,
      \label{eq:box-pair}\\
  &\wind_{s\in[0,1]}\big(Df_s(z)w\big)\ge -30
     \quad \text{for all }z\in D_r,\ w\in\C\setminus\{0\},
      \label{eq:box-derivative}\\
  &\sup|H|\le Cr^2,\qquad \sup|X_{H_s}|\le Cr .
      \label{eq:box-speed}
\end{align}
Both suprema in~\eqref{eq:box-speed} are taken over $[0,1]\times D_r$.
Given only $u_1,v_1\in D_r$, one can prescribe $f_1(u_1)=v_1$
and still satisfy~\eqref{eq:box-derivative} and~\eqref{eq:box-speed}.
\end{lemma}

\begin{proof}
We describe first the Hamiltonians used in the construction. Fix
seven open intervals with pairwise disjoint closures in $(0,1)$, ordered
from left to right. To each such interval $I$ associate a smooth
nondecreasing function $\beta_I\colon [0,1]\to[0,1]$, equal to zero to
the left of $I$ and to one to its right, with $\supp\beta_I'\subset I$.
These choices are made once and for all.

Let $0<d<R_0$, and let $\chi\colon[0,R_0]\to[0,1]$ be smooth, equal
to one on $[0,d]$ and zero near $R_0$. For $\alpha\in\{\pi,-16\pi\}$
consider the isotopy of $D_{R_0}$ given by
\[
 z\longmapsto e^{i\theta_s(|z|)}z,\qquad
 \theta_s(R)=\alpha\beta_I(s)\chi(R).
\]
It is generated by the Hamiltonian
\[
             H_s(z)=\int_{R_0}^{|z|} R\,\partial_s\theta_s(R)\,dR.
\]
Indeed, the Hamiltonian vector field is $\partial_s\theta_s(|z|)\,iz$.
In particular, the Hamiltonian is smooth at the origin and vanishes
near the boundary. With $B=16\pi\max_I\|\beta_I'\|_\infty$ we have
\[
               |H_s|\leq BR_0^2/2,\qquad |X_{H_s}|\leq BR_0 .
\]
Neither estimate involves any derivative of $\chi$.

Let $\mathcal E$ be an open ellipse with semiaxes $l_1\geq l_2>0$
and $\overline{\mathcal E}\subset D_r$. Taking $R_0=\sqrt{l_1l_2}$ we
can write $\mathcal E=A(D_{R_0})$, where $A$ is an affine symplectic
map whose linear part has norm $l_1/R_0$. Conjugation of the above
isotopy by $A$ gives the isotopy generated by $H_s\circ A^{-1}$ on
$\mathcal E$. Extend this Hamiltonian by zero to $D_r$. Its absolute
value is bounded by $Br^2/2$ and the norm of its Hamiltonian vector field
is bounded by $Bl_1\leq Br$. The same estimates hold for the original
radial isotopy with $R_0=r$.

We claim that one can take a point $u$ to a point $v$ in $D_r$, keeping a
point $w\in D_r\setminus\{u,v\}$ fixed, using at most two of the above
isotopies with $\alpha=\pi$. If $u=v$ there is nothing to do. If
$w\notin[u,v]$, choose $\mathcal E$ centered at $(u+v)/2$ containing
$[u,v]$ and with closure contained in $D_r\setminus\{w\}$. Such ellipses
exist since the segment is a compact subset of this open set. The points
$A^{-1}(u),A^{-1}(v)$ are antipodal. Choose $d$ larger than their common
norm. This gives the required motion in one step. If $w\in(u,v)$, take
$u'$ off the line through $u,v$ in $D_r$ and apply the preceding
construction to $[u,u']$ and $[u',v]$. In each step the moving point
stays in an ellipse whose closure misses the fixed point. By convexity
the difference of the two points stays in an open half-plane bounded
by a line through zero. Its winding during this step has absolute value
less than $1/2$.

Choose $u_*\in D_r\setminus\{u_1,u_2,v_1,v_2\}$. Using the first six
intervals, perform successively the motions
\[
 (u_1,u_2)\longmapsto(u_*,u_2)\longmapsto(u_*,v_2)
                         \longmapsto(v_1,v_2)
\]
just described. Leave the isotopy stationary on unused intervals.
On the seventh interval apply the radial isotopy of $D_r$ with
$\alpha=-16\pi$ and $\max\{|v_1|,|v_2|\}<d<r$. It fixes the two points
at time one and adds $-8$ to the winding of their difference. This proves
\eqref{eq:box-pair}. Since the Hamiltonians have disjoint time supports,
their sum generates the required concatenation and satisfies
\eqref{eq:box-speed} with $C=B$.

It remains to check~\eqref{eq:box-derivative}. For $z\ne0$ write the
components of a vector in the basis $(z/|z|,iz/|z|)$ as $(a_1,a_2)$.
The derivative of the radial isotopy acts on this vector by
\[
       (a_1,a_2)\longmapsto
       (a_1,a_2+|z|\partial_R\theta_s(|z|)a_1)
\]
followed by rotation through $\theta_s(|z|)$. The winding of the vector
under the first map has absolute value less than $1/2$ since its first
component is constant, and if the first component vanishes the vector
is fixed. At $z=0$ the derivative is a rotation. Moreover, applying
the linear part of $A$ to a path of nonzero vectors changes its winding
by less than one in absolute value. In fact, a lift $F\colon\R\to\R$
of the induced map on rays, in turns, is increasing and satisfies
$F(u+1)=F(u)+1$. Hence the oscillation of $F-\id$ is less than one.
Thus the winding in each of the first six steps is bounded below by $-2$
for every initial vector. In the last step the lower bound is $-8-1/2$.
Applying the chain rule at the beginning of each step and adding the
bounds gives~\eqref{eq:box-derivative}. For a single point one uses
only the first half-turn, or the identity if $u_1=v_1$.
\end{proof}

\subsection{Changing the contact form in a flow box}

For a nonsingular vector field $Y$ denote the projection to its normal
bundle by $\pi_Y\colon TS^3\to N_Y=TS^3/\R Y$. The form $d\lambda$
induces a symplectic form on $N_X$ and $\pi_X|_\xi$ is a symplectic
isomorphism intertwining the linearized flow on $\xi$ with the normal
linearized flow. We also denote the induced frame of $N_X$ by $\tau$.

Fix once and for all $L>1$ such that
\begin{equation}\label{eq:box-length}
                        a_0L-2b_0-32>1 .
\end{equation}
Let $p_0$ be a nonperiodic point. There exist $r>0$ and an embedding
$\Psi$ of a neighborhood of $[0,L]\times\overline D_r$ into $S^3$
such that
\begin{equation}\label{eq:box-coordinates}
 \Psi(s,0)=\phi^s(p_0),\qquad
 \Psi^*\lambda=ds+\eta,\qquad \eta=\tfrac12(x\,dy-y\,dx).
\end{equation}
We can arrange that $\pi_X d_z\Psi(0,0)=\tau(p_0)$, viewing a frame at a
point as an isomorphism from $\R^2$ onto the corresponding fiber. To see
this, take a transverse disk $\psi$ with $\psi(0)=p_0$ and use Darboux
coordinates for $\psi^*d\lambda$ followed by a linear symplectic change
of coordinates so that $\psi^*d\lambda=\omega$ and
$\pi_X d\psi(0)=\tau(p_0)$. Choose $G$ with $dG=\psi^*\lambda-\eta$,
$G(0)=0$, and put
\[
                  \Psi(s,z)=\phi^{s-G(z)}(\psi(z)).
\]
Invariance of $\lambda$ under the Reeb flow gives~\eqref{eq:box-coordinates}.
The map is a local diffeomorphism along $[0,L]\times\{0\}$ and is
injective there. Compactness gives the required embedding upon decreasing
$r$. We identify each such box with its image under $\Psi$. In
particular $X=\partial_s$ in these coordinates.

\begin{lemma}\label{lem:box-insertion}
For every box as in~\eqref{eq:box-coordinates} there exists $r_*>0$ such
that the following holds for every $0<r\leq r_*$. Given any Hamiltonian
$H$ as in Lemma~\ref{lem:box-motion} on $D_r$, there exists a dynamically
convex contact form $\lambda'$ on $S^3$ agreeing with $\lambda$ outside
a compact subset of $(0,L)\times D_r$. For each $z\in D_r$ the trajectory
of $X_{\lambda'}$ starting at $(0,z)$ meets the disk of height $s$ at
$(s,f_{s/L}(z))$ as $s$ increases from $0$ to $L$. The same assertion
holds simultaneously for two boxes with disjoint closures, with the
modification supported in the union of their interiors.
\end{lemma}

\begin{proof}
Put $K_s=L^{-1}H_{s/L}$ and $g_s=f_{s/L}$ for $0\leq s\leq L$. On the
box define
\[
            \lambda'=(1-K_s)\,ds+\eta,\qquad
            V=\partial_s+X_{K_s}.
\]
The form extends smoothly by $\lambda$ since $K$ has compact support in
the interior. We have $d\lambda'=\omega+ds\wedge d_zK_s$ and therefore
$\iota_Vd\lambda'=0$. Denote by $C$ the constant of
Lemma~\ref{lem:box-motion}. In view of~\eqref{eq:box-speed},
\[
   \big|\lambda'(V)-1\big|
   =\big|-K_s+\eta(X_{K_s})\big|\leq\frac{3Cr^2}{2L}.
\]
Choose $r_*$ so small that the last bound is less than $1/2$ for
$r\leq r_*$. Since $d\lambda'$ restricts to $\omega$ on each disk
of constant $s$, $\lambda'$ is a positive contact form and
$X_{\lambda'}=V/\lambda'(V)$ in the box. The same estimate holds with
$K_s$ replaced by $uK_s$ for every $u\in[0,1]$, giving an isotopy
through contact forms. Along a passage, with $s$ as independent
variable, the transverse equation is $dz/ds=X_{K_s}(z)$. This proves
the formula in the statement. The Reeb time of passage is
$\int_0^L\lambda'(V)(s,g_s(z))\,ds\geq L/2$.

We next compare symplectic frames. Denote by $\sigma(s,z)$ the frame
of $N_X$ obtained by projecting the coordinate vectors
$\partial_x,\partial_y$, and let
\[
              M(s,z)=\tau(s,z)^{-1}\sigma(s,z)\in\mathrm{Sp}(2,\R).
\]
Here and below evaluation at $(s,z)$ means evaluation at $\Psi(s,z)$.
Since $M(0,0)=\id$, the induced maps on the circle of rays have a
unique continuous family of lifts $\wt M(s,z)\colon\R\to\R$ normalized
by $\wt M(0,0)=\id$, where $u\in\R$ represents the ray of $e^{2\pi iu}$.
Indeed, the box is contractible. By continuity and periodicity of
$\wt M(s,z)(u)-u$ in $u$, we can decrease $r_*$ so as to have
\begin{equation}\label{eq:box-frame}
             |\wt M(0,z)(u)-u|<1
          \qquad (z\in D_{r_*},\ u\in\R).
\end{equation}
This choice is independent of $H$.

Let $X'=X_{\lambda'}$ and let $\sigma'$ be the frame obtained by
projecting the same coordinate vectors to $N_{X'}$. It is symplectic
for the form induced by $d\lambda'$. Set $\tau'=\sigma'M^{-1}$ inside
the box and $\tau'=\tau$ outside. These definitions agree in a
neighborhood of the boundary and give a global symplectic frame of
$N_{X'}$.

Fix $z\in D_r$. In $\sigma'$ the normal linearized flow from $(0,z)$
up to the disk of height $s$ is represented by $Dg_s(z)$. In fact, the
derivative of the time needed to reach this disk contributes a multiple
of $X'$ at the end point, which disappears under $\pi_{X'}$. Given
$u\in\R$, let $u_s$ be the continuous lift, with $u_0=u$, of the direction
of $Dg_s(z)e^{2\pi iu}$ in turns. Thus $\wt M(s,g_s(z))(u_s)$ is the
corresponding lift in $\tau'$. Write $w=g_L(z)$. The variation of this
lift during the passage is
\begin{align*}
 \wt M(L,w)(u_L)-\wt M(0,z)(u)
 &=\big[\wt M(L,w)(u_L)-\wt M(0,w)(u_L)\big]\\
 &\quad+\big[\wt M(0,w)(u_L)-u_L\big]+(u_L-u)\\
 &\quad+\big[u-\wt M(0,z)(u)\big]\\
 &\ge a_0L-b_0-32 .
\end{align*}
Indeed, along the original trajectory $s\mapsto(s,w)$ the normal
linearized flow is the identity in the frames $\sigma$. Hence the
first bracket is the variation in turns in the frame $\tau$ along
this trajectory for the vector of initial direction $u_L$ in $\sigma$.
It is at least $a_0L-b_0$ by~\eqref{eq:growth}. The two errors at
height zero have absolute value less than one by~\eqref{eq:box-frame},
and $u_L-u\geq-30$ by~\eqref{eq:box-derivative}.

The same construction of $\lambda'$ and $\tau'$ can be made on two
disjoint boxes, choosing the radius in each box as above. Let $P$ be
any periodic orbit of $X'$. If it misses the open boxes, the flow and
its linearization along $P$ are unchanged. Otherwise, starting at an
entrance disk, decompose one period into full passages, each followed
by the arc up to the next entrance. This decomposition is possible since
$s$ increases strictly in the boxes and the lateral boundaries are
invariant until the exit disks are reached. The number $m$ of passages
is finite since each takes Reeb time at least $L/2$. On every intervening
arc the frame and the linearized flow are the original ones, so the
variation in turns is bounded from below by $-b_0$. The estimates hold
for \emph{every} initial ray. Thus over $j$ periods, for every $j\geq1$,
the variation is at least $jm(a_0L-2b_0-32)$. Dividing by $j$ and
letting $j\to\infty$ we obtain $\rho(P)>1$ by~\eqref{eq:box-length}.
This proves dynamical convexity in view of Section~\ref{sec:prelim}.
\end{proof}

\subsection{Linking numbers obtained from first returns}

In what follows we take boxes satisfying Lemma~\ref{lem:box-insertion}.
A \emph{visit} of a trajectory of $X$ to such a box is a passage from
$\{0\}\times D_r$ to $\{L\}\times D_r$. Let two consecutive visits of
a nonperiodic trajectory be given. We call the oriented trajectory
segment from the end $(L,v)$ of the first visit to the beginning
$(0,u)$ of the second one a \emph{return arc}. Its interior misses
$[0,L]\times D_r$. Given $h\in(0,L)$, we close this arc by concatenating
the following three paths, in the indicated order,
\[
    (0,u)\longrightarrow(h,u)\longrightarrow(h,v)
                           \longrightarrow(L,v).
\]
The first and the last are vertical segments, and the middle one is a
polygonal path with at most two edges in $\{h\}\times D_r$. The resulting
oriented loop will be called a closed return arc. We also use linking
numbers for pairs of integral $1$-cycles with disjoint supports, computed
by intersecting a bounding $2$-chain for one of the cycles with the other.

\begin{lemma}\label{lem:box-linking}
Let two return arcs on distinct trajectories be given in the same box.
Close them at heights $0<h_1<h_2<L$, respectively. If the two resulting
loops are disjoint then their linking number is positive. The same holds
for two disjoint boxes if each trajectory misses the other box, and for
a closed return arc and a periodic orbit missing its box.
\end{lemma}

\begin{proof}
In the case of one box let $(L,v_i),(0,u_i)$ be the initial and final
points of the $i$-th return arc, $i=1,2$. In particular $u_1\ne u_2$
and $v_1\ne v_2$ since the trajectories are distinct. Denote the closed
return arcs by $K_i^0$. Apply Lemmas~\ref{lem:box-motion}
and~\ref{lem:box-insertion} with these data and close the same arcs by
the paths
\[
                  s\longmapsto (s,z_i^1(s)),\qquad
                  z_i^1(s)=f_{s/L}(u_i),\quad 0\leq s\leq L.
\]
The interiors of the return arcs miss the support of the modification.
Thus the new loops $K_i^1$ are periodic Reeb orbits for $\lambda'$.
They are disjoint since the return arcs are disjoint and $f_{s/L}$
is injective for every $s$. By Theorem~\ref{thm:periodic},
$\lk(K_1^1,K_2^1)\geq1$.

Choose disjoint closed intervals $I_i\subset(0,L)$ containing $h_i$
in their interiors. In the closing path of $K_i^0$ make the height
increase linearly over $I_i$ as the polygonal path is traversed,
shortening the adjacent vertical segments accordingly. This is a
homotopy through pairs of disjoint loops. Indeed, over $I_i$ the other
closing path is vertical and its projection to $D_r$ misses the
polygonal path. We can therefore assume that the original closing paths
are graphs $s\mapsto(s,z_i^0(s))$.

For $j=0,1$ put $W^j=\wind_{s\in[0,L]}(z_2^j(s)-z_1^j(s))$. We claim
that
\begin{equation}\label{eq:box-winding}
           \lk(K_1^1,K_2^1)-\lk(K_1^0,K_2^0)=W^1-W^0.
\end{equation}
To see this, consider the space of ordered pairs of distinct points
$(z_1,z_2)$ of $D_r$ and the map to the unit circle given by the
direction of $z_2-z_1$. This map is a homotopy equivalence. Indeed, for
each direction $\nu$ its fiber is parametrized by $(m,d)\in\C\times(0,\infty)$
satisfying $|m\pm d\nu|<r$, where $m$ is the midpoint and $2d$ the
distance between the points. This is a convex set containing $(0,r/2)$.
The straight line contraction to this point depends continuously on
$\nu$. Our two paths of pairs have the same end points. It follows that
$W^1-W^0$ is an integer and that the second path is obtained from the
first, up to homotopy relative to the end points, by inserting this many
signed full twists. A generator can be represented by keeping the first
point fixed and moving the second along a small positive circle about
the first, using a path to this configuration and its reverse. This
adds a positive meridian of the first strand, since the orientation
of the box is $ds\wedge dx\wedge dy$. It increases linking by one.
This proves~\eqref{eq:box-winding}.

Each of the at most four straight edges used in the original closures
contributes at most $1/2$ in absolute value to $W^0$, since the opposite
strand is then vertical. Consequently $W^0\geq-2$, whereas $W^1\leq-5$
by~\eqref{eq:box-pair}. In particular
$\lk(K_1^0,K_2^0)\geq\lk(K_1^1,K_2^1)>0$.

For disjoint boxes apply the one-point construction in each box,
simultaneously. The difference of the two closures of a given return
arc bounds a chain in its box, disjoint from both closures of the other
arc. Thus the linking number is unchanged. If the other trajectory is
a periodic orbit missing the box, it remains a periodic orbit of the
modified flow and the same argument applies.
\end{proof}

\subsection{Closing long pieces of recurrent trajectories}
\label{subsec:recurrent-closures}

\begin{proof}[Proof of Theorem~\ref{thm:uniform}]
We specify the auxiliary Riemannian metric used in~\eqref{eq:ell}.
Choose a smooth inner product on $\xi$ and extend it to a metric $g$
on $S^3$ by requiring $g(X,\cdot)=\lambda$. We fix this metric for
all pairs of points and all closing arcs. Its Levi-Civita connection
$\nabla$ satisfies $\nabla_X X=0$. Indeed, for every vector field $W$,
\[
  0=d\lambda(X,W)=g(\nabla_X X,W)-g(\nabla_W X,X)
                  =g(\nabla_X X,W)
\]
since $g(X,X)=1$. We will use this property when projecting the short
geodesics onto transverse disks.

Let $\mu_1,\mu_2$ be ergodic invariant probability measures. We first
assume that neither is carried by a periodic orbit. We allow
$\mu_1=\mu_2$. For each $i=1,2$, $\mu_i$-almost every point is
nonperiodic. Indeed the set of periodic points is Borel, being the
union over $j\geq1$ of the projections to $S^3$ of the compact sets
\[
          \{(z,t)\in S^3\times[1/j,j]\mid \phi^t(z)=z\}.
\]
If it had positive measure, it would contain a point generic for a
countable dense subset of $C^0(S^3,\R)$. Its time averages would
identify $\mu_i$ with the invariant probability on its periodic orbit.

\smallskip
\noindent\emph{Choice of the boxes.}
If $\supp\mu_1\cap\supp\mu_2$ contains a nonperiodic point, choose a box
of length $L$ starting at this point as in~\eqref{eq:box-coordinates}
and use it for both measures. Otherwise, for each $i$ choose a
nonperiodic point of $\supp\mu_i$ outside the other support. The
two supports are invariant. Hence the compact trajectory segments of
length $L$ starting at the chosen points are disjoint, and each misses
the other support. Take boxes about these segments with disjoint closures,
each closure disjoint also from the opposite support. In either case
take the radii small enough for Lemma~\ref{lem:box-insertion} to apply.

Write $B_i$ for the open box $(0,L)\times D_{r_i}$ chosen for
$\mu_i$, using $B_1=B_2$ when the box is common. By decreasing
the radii we arrange that each lateral boundary
$[0,L]\times\partial D_{r_i}$ has measure zero for both measures.
Indeed, distinct radii give pairwise disjoint lateral boundaries,
so for each measure at most countably many radii are excluded.
For either measure almost every trajectory misses these boundaries
altogether. A trajectory meeting such a boundary spends an interval
of positive length on it and hence meets it at a rational time.
The assertion follows by invariance and countability. Since the
interior of each box meets the corresponding support, we have
\begin{equation}\label{eq:box-frequencies}
                c_i:=\frac{\mu_i(B_i)}{L}>0,\qquad i=1,2.
\end{equation}

For $\mu_1\times\mu_2$-almost every pair $(p_1,p_2)$ the following
properties hold. Each $p_i$ is a recurrent nonperiodic point of
$\supp\mu_i$, its trajectory misses the lateral boundaries, and
\[
 \lim_{t\to+\infty}\frac1t\int_0^t {\bf 1}_{B_i}(\phi^s(p_i))\,ds
     =\mu_i(B_i).
\]
Moreover the two trajectories are distinct. For this last assertion,
the relation of lying on the same trajectory is Borel since it is the
union of the images of $S^3\times[-j,j]$ under the map
$(z,s)\mapsto(z,\phi^s(z))$, $j\geq1$. Each nonperiodic trajectory
has measure zero for every invariant probability, as is seen by writing
it as the disjoint union of the integer translates of a half-open unit
segment. The assertion now follows from Fubini's theorem. The other
properties follow from recurrence and the ergodic theorem.

Fix any such pair, and set $p=p_1$, $q=p_2$. For every $h\in(0,L)$
the number of intersections of $\phi^{[0,t]}(p_i)$ with the disk of
height $h$ in $B_i$, divided by $t$, tends to $c_i$ as $t\to+\infty$.
In fact each complete visit contributes one intersection and exactly
$L$ units of time in $B_i$, and at most two visits are incomplete.
This reasoning applies to all heights for the same pair of points.

Choose any $((T_j),(S_j))\in\mathcal S(p,q)$ as in~\eqref{eq:ell}.
We write $T=T_j$, $S=S_j$, $T_1'=T$, $T_2'=S$ and denote by
$\alpha_i$ the minimizing geodesic from $\phi^{T_i'}(p_i)$ to $p_i$,
parametrized at constant speed on $[0,1]$. These geodesics are unique
for all large $j$. The estimates below are to hold for every sufficiently
large $j$ and, for each such $j$, for every pair of sufficiently small
$C^1$ perturbations $\widehat\alpha_i$ of $\alpha_i$ with fixed end
points for which the resulting loops $k(T,p)$ and $k(S,q)$ are disjoint.
The size of the allowed perturbations may depend on $j$.

\smallskip
\noindent\emph{Moving the closing paths to transverse disks.}
Fix $0<h_1<h_2<L$. Let $\Sigma_i=\{h_i\}\times D_{r_i}$ in $B_i$ and
choose $t_i>0$ such that $p_i'=\phi^{t_i}(p_i)\in\Sigma_i$. These times
exist by~\eqref{eq:box-frequencies} and are fixed independently of $j$.
We first show that, up to arbitrarily small further perturbations
of the closing paths, we can apply $\phi^{t_1}$ to the first loop and
$\phi^{t_2}$ to the second without changing their linking number.

Put $A=t_1+t_2+1$. At a fixed $j$, by an arbitrarily small further
perturbation relative to the end points we may assume that
$\widehat\alpha_i$ misses $\phi^{[-A,T_k'+A]}(p_k)$ for $k\ne i$.
This follows from transversality since the end points lie on distinct
trajectories. We may do this without changing the linking number, by
compactness and disjointness of the two loops. Moreover, the compact
arcs $\phi^{[0,t_i]}(p_i)$, $i=1,2$, are disjoint. For all sufficiently
large $j$ and sufficiently small perturbations the paths
$\phi^{ut_i}\circ\widehat\alpha_i$, $0\leq u\leq1$, stay in disjoint
neighborhoods of these arcs since the lengths of the geodesics tend to
zero. During this simultaneous motion a closing path cannot meet the
other moving trajectory segment. Indeed, applying $\phi^{-ut_i}$ to
such an intersection would give a point of $\widehat\alpha_i$ in the
extended segment just excluded. This proves the assertion.

Now $\phi^{t_i}\circ\widehat\alpha_i$ joins
$\phi^{T_i'}(p_i')$ to $p_i'$. Write the coordinates of the former as
$(h_i+d_i,z_i^-)$ and those of the latter as $(h_i,z_i^+)$, where
$d_i\to0$ as $j\to\infty$. Replacing the duration $T_i'$ by
$\widehat T_i=T_i'-d_i$ makes the final point of the trajectory segment
equal to $(h_i,z_i^-)$. Close it by the projection of
$\phi^{t_i}\circ\widehat\alpha_i$ along vertical lines to $\Sigma_i$.
To justify this operation, take disjoint open product neighborhoods of
$p_i'$ with closures in $B_i$, choosing disjoint height intervals in
the case of one box. For all large $j$ the shifted closing paths and
the short vertical adjustments lie in these neighborhoods. In the
neighborhood of $p_i'$ the opposite loop consists of vertical segments
crossing the full local height interval, since its end points and closing
path lie in the other neighborhood. Thus sliding the closing path
vertically to height $h_i$, adjusting the end point of its trajectory
segment at the same time, keeps the loops disjoint. Denote the two
projected closing paths, in transverse coordinates, by $\beta_i$.

We claim that for each $i$ the path $\beta_i$ is strictly monotone
in the direction $z_i^+-z_i^-$. Pull the box coordinates back by
$\phi^{t_i}$ to a neighborhood of $p_i$. In these coordinates
$X=\partial_s$ and the vertical lines are unit speed geodesics of
$g$. The transverse displacement of $\alpha_i$ is
$\Delta z=z_i^+-z_i^-\ne0$, since otherwise
$\phi^{\widehat T_i}(p_i')=p_i'$ with $\widehat T_i>0$.
The estimate in Subsection~\ref{subsec:rh} therefore gives
\[
        \langle\dot\beta_i(u),z_i^+-z_i^-\rangle>0
                   \qquad\text{for every }u\in[0,1]
\]
for every sufficiently large $j$ and all sufficiently small $C^1$
perturbations at that $j$, including the further perturbations used
above. This holds even if $|z_i^+-z_i^-|$ is arbitrarily small
compared to the length of $\alpha_i$.

\smallskip
\noindent\emph{Decomposition into first returns.}
Denote by $x_0,\ldots,x_m$ the successive intersections of
$\phi^{[0,\widehat T_1]}(p_1')$ with $\Sigma_1$ and by
$y_0,\ldots,y_n$ those of $\phi^{[0,\widehat T_2]}(p_2')$ with
$\Sigma_2$, in each case including both end points. We identify
points of the disks with their transverse coordinates. Since the
initial shifts $t_i$ are fixed and $d_i\to0$, the visit frequencies give
\begin{equation}\label{eq:box-count}
                   \frac mT\longrightarrow c_1,\qquad
                   \frac nS\longrightarrow c_2
                   \qquad\text{as } j\to\infty .
\end{equation}

Choose a point $o_1\in\Sigma_1$ and for $0\leq l<m$ close the trajectory
segment from $x_l$ to $x_{l+1}$ by the oriented edges
$[x_{l+1},o_1]$ and $[o_1,x_l]$. Call the resulting loop $P_l$.
Using $o_2\in\Sigma_2$ and the points $y_k,y_{k+1}$ define analogously
$Q_k$, $0\leq k<n$. We can choose $o_1$ so that all the edges in
$\Sigma_1$ miss the second trajectory segment. Indeed, its intersection
with $\Sigma_1$ is finite and disjoint from $\{x_0,\ldots,x_m\}$.
It suffices to avoid the finitely many lines determined by a point of
each of these sets. We can also exclude the lines through pairs of
distinct points among the $x_l$. Choose $o_2$ in the same manner. Since the two
disks are disjoint, we have $P_l\cap Q_k=\emptyset$ for all $l,k$.
Each of these loops consists of a return arc with the two vertical
segments and the polygonal path described before
Lemma~\ref{lem:box-linking}. If the boxes are distinct each trajectory
misses the other box by the choice of the supports. The lemma therefore
gives
\[
             \lk(P_l,Q_k)\geq1,\qquad 0\leq l<m,\quad 0\leq k<n.
\]

Viewing oriented paths as integration currents, the intermediate edges cancel in the sum of the
$P_l$. Thus $\sum_l P_l$ is the adjusted first trajectory segment closed
by $[x_m,o_1]$ followed by $[o_1,x_0]$. A similar assertion holds for
$\sum_k Q_k$. We estimate the effect of replacing $\beta_i$ by the
corresponding pair of edges. For the first replacement the difference
of the two closing paths is a cycle in $\Sigma_1$. Its linking number
with the opposite loop is the signed sum of its planar winding numbers
about the intersections of that loop with $\Sigma_1$. In fact one
can bound the cycle in $\Sigma_1$, and the local multiplicity of a
bounding chain at each of these points is the winding number there.

Each straight edge contributes at most $1/2$ in absolute value to the
winding about any point it misses. By monotonicity and the half-plane
argument in Subsection~\ref{subsec:rh}, the contribution of $\beta_1$
is at most one in absolute value. The absolute
value of each local multiplicity is therefore at most two. The opposite
loop has at most $n+1$ intersections with $\Sigma_1$. Indeed its closing
path misses $\Sigma_1$, and in the case of a common box the trajectory
segment makes $n+1$ visits counting the two partial visits, with at most
one intersection per visit. Thus the first replacement changes linking by
at most $2(n+1)$. Applying the same argument after this replacement to
the second loop gives the bound $2(m+1)$, since the new edges of the first
loop miss $\Sigma_2$. For disjoint boxes both changes are zero.

By bilinearity of linking on cycles with disjoint supports we obtain
\begin{equation}\label{eq:box-quadratic}
\begin{split}
 \lk(k(T,p),k(S,q))
 &\ge\sum_{l=0}^{m-1}\sum_{k=0}^{n-1}\lk(P_l,Q_k)-2(m+n+2)\\
 &\ge mn-2(m+n+2).
\end{split}
\end{equation}
The integers $m,n$ in~\eqref{eq:box-quadratic} were determined by the two return times and the
fixed disks, independently of the perturbations of the geodesics.
For every sufficiently large $j$, taking the inner lower limit over
these perturbations gives the same bound for $\mathcal L(T_j,p;S_j,q)$.
Dividing by $T_jS_j$, taking the lower limit as $j\to\infty$ and using
\eqref{eq:box-count} gives a lower bound $c_1c_2$. Since this holds
for every element of $\mathcal S(p,q)$, we obtain
\[
                         \ell(p,q)\geq c_1c_2>0.
\]
This proves positive linking of $\mu_1,\mu_2$ when both are aperiodic.

\smallskip
\noindent\emph{Measures supported on periodic orbits.}
Suppose that $\mu_1$ is aperiodic and $\mu_2$ is supported on a simple
periodic orbit $Q$ of period $T_Q$. Choose a box as above in the
complement of $Q$ about a nonperiodic point of $\supp\mu_1$, and put
$c_1=\mu_1(B_1)/L$. For $\mu_1$-almost every $p$ we can repeat the
preceding construction with one transverse disk. The shift by the flow
preserves linking with $Q$ since $Q$ is invariant. All replacements of
the closing path inside the box preserve this linking since the box
misses $Q$. The last assertion of Lemma~\ref{lem:box-linking} then gives
\[
                \lk(k(T_j,p),Q)\geq m,\qquad m/T_j\to c_1.
\]
For every $q\in Q$ and every sequence $S_j$ returning to $q$ write
$S_j=d_jT_Q+\sigma_j$ with $d_j\in\Z$ and
$-T_Q/2\leq\sigma_j<T_Q/2$. Simplicity of $Q$ implies $\sigma_j\to0$.
For all large $j$ the minimizing geodesic back to $q$ is the short arc
of $Q$ of signed duration $-\sigma_j$, by our choice of metric. The
unperturbed second cycle is therefore $d_jQ$. For fixed large $j$ the
first trajectory segment is compact and disjoint from $Q$, and its
closing path lies in a fixed neighborhood of $p$ missing $Q$. Hence all
sufficiently small perturbations of the second closing arc preserve its
linking with the first loop. Since $d_j/S_j\to1/T_Q$, the two lower
limits and the infimum in~\eqref{eq:ell} give
$\ell(p,q)\geq c_1/T_Q>0$. Interchanging the measures gives the other
mixed case.

If $\mu_1,\mu_2$ are supported on distinct simple periodic orbits $P,Q$,
respectively, the same argument identifies the two recurrent closures
with multiples of the two orbits in disjoint tubular neighborhoods.
By Theorem~\ref{thm:periodic}, for every $p\in P$ and $q\in Q$,
\[
                 \ell(p,q)=\frac{\lk(P,Q)}{\A(P)\A(Q)}>0 .
\]
Finally, if both measures are carried by the same simple orbit $P$,
Remark~\ref{rem:seifert-positive} gives
$\rho_{\rm S}(P)=\rho(P)+2g(P)-1>0$. This is the remaining alternative
in Definition~\ref{def:rh}, see also~\cite[Definition~2.6]{FH}.
\end{proof}


\section{Strict convexity and angular estimates}\label{sec:convex}

\subsection{The normal linearized flow}\label{subsec:normal}

We verify~\eqref{eq:growth} under the assumptions of
Theorem~\ref{thm:main}. The computation is closely related to that
in~\cite[Section~2.4]{FH}. We give the details since we shall
use both the geometric and the Hamiltonian expressions for the
angular speed in Section~\ref{subsec:ghys}, and the two terms in
the formula separately in Section~\ref{sec:kappa}.

Let $M\subset\C^2$ be a smooth compact star-shaped hypersurface
transverse to the radial vector field, and put $\lambda=\alpha_0|_M$.
We denote the real Euclidean inner product by $\langle\cdot,\cdot\rangle$
and multiplication by $i$ by $J_0$. Let $n\colon M\to S^3$ be the unit
outward normal. For every $z\in M$ set
\[
  Y(z)=J_0n(z),\qquad
  L_z=\big(\R n(z)\oplus\R J_0n(z)\big)^\perp\subset T_zM .
\]
Since $\omega_0(v,w)=\langle J_0v,w\rangle$, the kernel of
$\omega_0|_{T_zM}$ is spanned by $Y(z)$. Moreover
\[
              f(z):=\alpha_0(Y(z))=\tfrac12\langle z,n(z)\rangle>0,
              \qquad X_\lambda=f^{-1}Y.
\]
Both $L$ and $\xi=\ker\lambda$ project isomorphically onto $TM/\R Y$,
and both projections preserve the symplectic forms induced by $\omega_0$.
We use these projections to identify the three bundles. Writing
$n=(n_1,n_2)$, put
\begin{equation}\label{eq:normal-frame}
             e=(-\overline n_2,\overline n_1),\qquad
             \tau=(e,J_0e).
\end{equation}
Indeed $e$ has unit norm and is Hermitian orthogonal to $n$, so $\tau$
is a global unitary frame of $L$. We use the same letter for the
corresponding symplectic frames of $TM/\R Y$ and $\xi$.

Let $\psi^t$ be the flow of $Y$. By a solution $\eta(t)$ of the normal
linearized equation along $z(t)=\psi^t(z_0)$ we mean the representative
in $L_{z(t)}$ of the class of $d\psi^t(z_0)V_0$ modulo $\R Y(z(t))$,
for some $V_0\in T_{z_0}M$. It depends only on the class of $V_0$
modulo $\R Y(z_0)$ since $d\psi^t(z_0)Y(z_0)=Y(z(t))$. A positive
change of time of $Y$ induces the same change of time in the normal
linearized flow. In fact, if the new flow is
$z\mapsto\psi^{s(t,z)}(z)$, the term in its differential involving
$d_zs(t,z)$ is a multiple of $Y$ at the end point.

\begin{lemma}\label{lem:curvature}
Let $\eta(t)$ be a nonzero solution of the normal linearized equation
along a trajectory $z(t)$ of $Y$. Write
$\eta(t)=|\eta(t)|e^{i\theta(t)}e(z(t))$ with $\theta$ continuous.
Then
\begin{equation}\label{eq:curvature}
     \dot\theta=\frac{\mathrm{II}(\eta,\eta)}{|\eta|^2}
                         +\mathrm{II}(Y,Y),\qquad
     \mathrm{II}_z(v,w)=\langle dn(z)v,w\rangle,\quad v,w\in T_zM .
\end{equation}
Suppose that $M$ is a regular level of a Hamiltonian $H$ and that
$\nabla H$ points outwards along $M$. In the time parametrization
of $X_H=J_0\nabla H$ the angular speed in the same frame is
\begin{equation}\label{eq:hessian}
           \frac{\langle H''\eta,\eta\rangle}{|\eta|^2}
                         +\langle H''J_0n,J_0n\rangle .
\end{equation}
Both angular speeds are measured in radians per unit time.
\end{lemma}

\begin{proof}
Write $V(t)=d\psi^t(z_0)V_0=\eta(t)+c(t)Y(z(t))$ with $c(t)\in\R$.
Differentiating in $\R^4$, we have $\dot V=J_0dn(V)$ and
$\frac{d}{dt}Y(z(t))=J_0dn(Y)$. Subtracting the terms involving $c$
gives
\[
                  \dot\eta+\dot cY=J_0dn(\eta).
\]
Since $J_0\eta\in L_{z(t)}$, taking the inner product with $J_0\eta$
yields $\langle\dot\eta,J_0\eta\rangle=\mathrm{II}(\eta,\eta)$.
On the other hand, differentiating the expression for $\eta$ in the
statement gives
\[
 \frac{\langle\dot\eta,J_0\eta\rangle}{|\eta|^2}
             =\dot\theta+\langle\dot e,J_0e\rangle ,
 \qquad \dot e=\frac{d}{dt}e(z(t)).
\]
The real linear map $A\colon\C^2\to\C^2$ defined by
$A(w_1,w_2)=(-\overline w_2,\overline w_1)$ is orthogonal and satisfies
$AJ_0=-J_0A$. Since $e=An$, it follows that
\[
  \langle\dot e,J_0e\rangle=-\langle dn(Y),J_0n\rangle
                           =-\mathrm{II}(Y,Y).
\]
This proves~\eqref{eq:curvature}. Along $M$ we have
$\nabla H=|\nabla H|n$. Differentiating this identity in the direction of
$v\in T_zM$ and pairing with $w\in T_zM$ gives
$\langle H''(z)v,w\rangle=|\nabla H(z)|\mathrm{II}_z(v,w)$.
Now $X_H=|\nabla H|Y$. Multiplication of~\eqref{eq:curvature} by
$|\nabla H|$ gives~\eqref{eq:hessian}.
\end{proof}

\begin{proof}[Proof of Theorem~\ref{thm:main}]
Take $M=\partial C$ and let
\[
   \delta=\min\{\mathrm{II}_z(v,v)\mid z\in M,\ v\in T_zM,\ |v|=1\},
   \qquad F=\max_{z\in M} f(z).
\]
By strict convexity and compactness $\delta>0$. Since $|Y|=1$, each
term on the right hand side of~\eqref{eq:curvature} is at least
$\delta$. The normal linearized flow in Reeb time is obtained by
multiplying the angular speed by $1/f$. Hence, for all $z\in M$,
$v\in\xi_z\setminus\{0\}$ and $t\geq0$,
\[
                      \Theta_\tau(t,z,v)\geq \frac{2\delta}{F}\,t .
\]
Identify $M$ with $S^3$ by radial projection, transporting the contact
form and the frame by this diffeomorphism. The form is dynamically convex
by~\cite[Theorem~3.4]{HWZ}. The assertion follows from
Theorem~\ref{thm:uniform} with $a=2\delta/F$ and $b=0$.
\end{proof}

\begin{corollary}\label{cor:weak}
Let $C\subset\R^4$ be a compact convex body with smooth boundary
containing the origin in its interior. If $\alpha_0|_{\partial C}$ is
dynamically convex then its Reeb flow is right-handed.
\end{corollary}

\begin{proof}
Set $M=\partial C$. Now $\mathrm{II}$ is positive semidefinite.
For each $z\in M$ put $h(z)=\mathrm{II}_z(Y(z),Y(z))$. We claim that
for every $z\in M$ there exists $s\geq0$ such that $h(\psi^s(z))>0$.
Otherwise positive semidefiniteness gives $\mathrm{II}(Y,w)=0$ for
every tangent vector $w$ along the whole positive trajectory of $z$.
Since $dn(Y)$ is tangent to $M$, we have $dn(Y)=0$ along this trajectory.
Consequently $\frac{d}{ds}Y(\psi^s(z))=0$ for all $s\geq0$, so
$\psi^s(z)=z+sY(z)$ for $s\geq0$, contradicting compactness.

For $k=1,2,\ldots$ define $h_k(z)=\int_0^k h(\psi^s(z))\,ds$. By
the claim the open sets $\{h_k>0\}$ form an increasing cover of $M$.
Fix $k$ such that $\Delta:=\min_M h_k>0$. For every $z\in M$ and
every $s\geq0$ the angular variation in~\eqref{eq:normal-frame} in
$Y$-time $s$ is at least $\Delta\lfloor s/k\rfloor$ in every initial
direction, by~\eqref{eq:curvature}. An interval of Reeb time $t\geq0$
corresponds to an interval of $Y$-time of length at least $t/F$, where
$F=\max_M f$. Therefore
\[
    \Theta_\tau(t,z,v)\geq\frac{\Delta}{kF}\,t-\Delta
    \qquad (z\in M,\ v\in\xi_z\setminus\{0\},\ t\geq0).
\]
Apply Theorem~\ref{thm:uniform} as above.
\end{proof}

\subsection{Geodesic flows}

\begin{proof}[Proof of Corollary~\ref{cor:sphere}]
Identify the unit tangent and cotangent bundles of $(S^2,g)$ by means
of $g$, and denote by $\lambda_g$ the restriction of the tautological
$1$-form to the latter. Its Reeb flow is the geodesic flow. Let
$\Pi\colon S^3\to T^1S^2$ be the double covering. Under the pinching
assumption of Corollary~\ref{cor:sphere} the form $\Pi^*\lambda_g$ is
dynamically convex by Harris and Paternain~\cite[Corollary~6.1]{HP},
see also~\cite[Theorem~3.1]{FH}.

Fix an orientation of $S^2$. At $(q,v)\in T^1S^2$ let $N(q,v)$ be the
rotation of $v$ by $\pi/2$ in $T_qS^2$. Use the horizontal and vertical
splitting determined by the Levi-Civita connection. In this splitting
$\ker\lambda_g$ consists of the pairs $(yN,wN)$, $y,w\in\R$, and
$d\lambda_g$ restricts to $dw\wedge dy$. Thus
$\tau=((N,0),(0,-N))$ is a global symplectic frame of the contact
structure. Along any unit speed geodesic $q(t)$ the vector field
$N(q(t),\dot q(t))$ is parallel. A solution of the linearized equation
in the contact structure is given by a normal Jacobi field $yN$ and its
covariant derivative, so $w=y'$ and $y''+K(q(t))y=0$. In the frame
$\tau$ the solution has coordinates $(y,-y')$. For each nonzero solution
the angular speed in radians is
\[
       \frac{-yy''+(y')^2}{y^2+(y')^2}
       =\frac{K(q(t))y^2+(y')^2}{y^2+(y')^2}
       \geq\min\{K_{\min},1\}.
\]
Lifting $\tau$ to $S^3$ gives~\eqref{eq:growth} with
$a=\min\{K_{\min},1\}>0$ and $b=0$. The result follows from
Theorem~\ref{thm:uniform}.
\end{proof}

\begin{remark}
For a contact form $\lambda$ on $S^3$ let $\mathcal R$ be the compact
bundle of oriented rays in $\xi$, and write
$\Phi^t(z,[v])=(\phi^t(z),[d\phi^t(z)v])$ for the induced flow.
Fix a global symplectic frame $\tau$ and define
\[
 G_\tau(z,[v])=\left.\frac{d}{dt}\right|_{t=0}\Theta_\tau(t,z,v).
\]
This is a smooth function on $\mathcal R$. The cocycle property gives
$\Theta_\tau(t,z,v)=\int_0^tG_\tau(\Phi^s(z,[v]))\,ds$.
Then~\eqref{eq:growth} holds if and only if
$\int_{\mathcal R}G_\tau\,d\mu>0$ for every $\Phi^t$-invariant
probability measure $\mu$. Indeed, integrating~\eqref{eq:growth}
against $\mu$, dividing by $t$ and letting $t\to+\infty$ gives the
lower bound $a$ for each of these integrals. Conversely, by weak
compactness of the set of invariant probabilities, strict positivity
gives a positive minimum $m$. There exists $T>0$ such that for every
$w\in\mathcal R$ and $t\geq T$ we have
$t^{-1}\int_0^t G_\tau(\Phi^s(w))\,ds\geq m/2$. Otherwise there exist
$w_j\in\mathcal R$ and $t_j\to+\infty$ violating this inequality.
Any weak limit of a subsequence of the probabilities
$t_j^{-1}\int_0^{t_j}\delta_{\Phi^s(w_j)}\,ds$ is invariant and gives
an integral at most $m/2$, a contradiction. Taking $a=m/2$ and
$b=T(a+\|G_\tau\|_\infty)$ gives~\eqref{eq:growth} also for $t<T$.
In particular the estimate used in Section~\ref{sec:boxes} concerns
rotation per unit time, whereas dynamical convexity gives a lower bound
on the rotation over a whole period.
\end{remark}

\subsection{The planar circular restricted three-body problem}
\label{subsec:ghys}

\begin{proof}[Proof of Corollary~\ref{cor:ghys}]
Fix $0<\mu<1$, $E<E_c(\mu)$ and one of the two primaries. Let $m$
be its mass, $n=1-m$ the mass of the other primary, and $a_*$ the
distance from the chosen primary to the collinear equilibrium
between the primaries. Thus $0<a_*<1$. Following~\cite{LS} we set
\[
                   \delta=\frac{E_c(\mu)-E}{a_*^2}>0 .
\]
We use $a_*$ for the number denoted by $a$ in~\cite{LS}, reserving
$a$ for the constant in~\eqref{eq:growth}. The frame and this
constant are allowed to depend on all the above choices.

\smallskip
\noindent\emph{The double cover.}
We recall the conventions of~\cite[\S3]{LS}. Identify the plane
with $\C$ and write $u\cdot v=\operatorname{Re}(\bar u v)$,
$u\times v=\operatorname{Im}(\bar u v)$. In rotating coordinates
with the chosen primary at $0$ and the other at $1$, after a
translation of the momentum, the Hamiltonian is
\[
 H(Q,P)=\tfrac12|P-iQ|^2-\frac{m}{|Q|}
        -\frac{n}{|1-Q|}-\tfrac12|Q-n|^2 .
\]
Here $Q\in\C\setminus\{0,1\}$, $P\in\C$. We use the symplectic
form $\sum_j dP_j\wedge dQ_j$ and the convention
$\iota_{X_H}\omega=-dH$ for a Hamiltonian vector field on a
symplectic manifold with symplectic form $\omega$.

Set $\mathcal U=\{(u,v)\in\C^2\mid |u|<1\}$. For $(u,v)\in\mathcal U$
with $u\ne0$ put
\begin{equation}\label{eq:lc-cover}
 \Pi(u,v)=(Q,P)=\big(a_*\bar u^2,-a_*\bar v/u\big),\qquad
 K(u,v)=\frac{|u|^2}{a_*^2}\big(H(\Pi(u,v))-E\big).
\end{equation}
Since $\Pi^*(P\cdot dQ)=-2a_*^2v\cdot du$, the pullback of the
symplectic form is $2a_*^2\omega_0$, where
$\omega_0=\sum_j du_j\wedge dv_j$. In particular the complex
coordinates of Section~\ref{subsec:normal} are $u_j+iv_j$, $j=1,2$.
Writing $r=|u|^2$ and $Q=a_*\bar u^2$, we obtain
\[
 \begin{split}
 K(u,v)&=\tfrac12|v-iru|^2+V(u),\\
 V(u)&=-\frac{m}{a_*^3}
   -\frac{r}{a_*^2}\left(\frac{n}{|1-Q|}+\tfrac12|Q-n|^2+E\right).
 \end{split}
\]
This defines $K$ smoothly on $\mathcal U$. Set
\[
 D=\{z\in\mathcal U\mid K(z)\leq0\},\qquad
 \Sigma=\{z\in\mathcal U\mid K(z)=0\},\qquad X=X_K=J_0\nabla K .
\]
The collision set in $\Sigma$ is the circle
$\{(0,v)\mid |v|^2=2m/a_*^3\}$. For every $z=(u,v)\in\Sigma$
with $u\ne0$, differentiating~\eqref{eq:lc-cover} gives
\[
 dK_z=\frac{|u|^2}{a_*^2}(\Pi^*dH)_z,\qquad
 d\Pi_z X(z)=2|u|^2 X_H(\Pi(z)).
\]
The physical time factor $2|u|^2$ vanishes at collision, where
$\Pi$ is undefined. Below we compare smooth vector fields on
regularized levels. Their time factors will be positive everywhere.

By~\cite[\S\S3 and~10.1]{LS}, $D$ is compact in $\mathcal U$,
$\Sigma=\partial D$ is a smooth star-shaped three-sphere and
\[
 \lambda=\left.\tfrac12(u\cdot dv-v\cdot du)\right|_\Sigma,\qquad
 \lambda(X)>0,\qquad X_\lambda=X/\lambda(X).
\]
At collision we have $X(0,v)=(-v,0)$ and $\lambda(X)=|v|^2/2=m/a_*^3$.
The deck involution $(u,v)\mapsto(-u,-v)$ of~\eqref{eq:lc-cover}
extends freely over the collision circle and preserves $\lambda$.
The quotient of $\Sigma$ is the regularized component
diffeomorphic to $\R P^3$. Every periodic
orbit on $\Sigma$ projects, with its given period, to a contractible
periodic orbit on the quotient. A capping disk projects to a
capping disk, and the differential of the covering identifies the
symplectic trivializations over these disks. It follows from~\cite[Theorem~1.1]{LS} that $\lambda$ is dynamically convex.

We claim that there exist a global $d\lambda$-symplectic frame
$\tau$ of $\xi=\ker\lambda$ and a number $a>0$ such that
\begin{equation}\label{eq:lc-goal}
 \Theta_\tau(t,z,w)\geq at\qquad
 \text{for every }t\geq0,\quad z\in\Sigma,\quad
 w\in\xi_z\setminus\{0\}.
\end{equation}
Here time is measured along $X_\lambda$. We specify which of the
estimates of Liu and Salom\~ao we use. In the overlapping ranges
of their table on p.~2 of~\cite{LS} we make the following choices.
\[
\begin{array}{@{}lll@{}}
\text{Parameters}&\text{Estimate}&\text{Reference in~\cite{LS}}\\
\hline
 0<a_*\leq1/2 & \text{Convexity in elliptic coordinates} & \text{\S7}\\
 1/2<a_*\leq103/128 & \text{Convexity after a map of degree $5$} &\text{\S8}\\
 103/128<a_*\leq221/256 & \text{Convexity after a map of degree $9$} &\text{\S8}\\
 a_*>221/256,\ \delta\geq1/4 &\text{Convexity in Levi--Civita coordinates}&\text{\S5}\\
 a_*>221/256,\ 0<\delta<1/4 &\text{Transverse rotation}&\text{\S\S4, 6}
\end{array}
\]
The first three rows apply to every $\delta>0$ and correspond
to the proof of~\cite[Theorem~1.3]{LS}. The degrees in the second
and third rows refer to polynomial maps of the base. We shall
specify their cotangent lifts and the exact translations in the
momentum variables. In the last two rows we use $221/256>43/50$.
For each of the first four rows we will use a single chart on a
neighborhood of the whole of $D$. In the last row we will work
directly with the transverse linearized flow on $\Sigma$.

\smallskip
\noindent\emph{Change of regularizing coordinates and of time.}
Let $\Psi$ be a diffeomorphism from an open neighborhood of $D$
onto an open subset of a second copy of $\R^4$ endowed with the
standard symplectic form $\widehat\omega$. Suppose that a smooth
Hamiltonian $\widehat K$ on this open subset satisfies
\begin{equation}\label{eq:chart-pair}
 \Psi^*\widehat\omega=c\,\omega_0,\qquad
 \widehat K\circ\Psi=\rho K ,
\end{equation}
where $c>0$ is a constant and $\rho$ a smooth strictly positive
function. For every $z\in\Sigma$ we have
\begin{equation}\label{eq:chart-time}
       d\Psi_z X(z)=\frac{c}{\rho(z)}X_{\widehat K}(\Psi(z)).
\end{equation}
Indeed, pairing the left hand side with $d\Psi_z V_0$ using
$\widehat\omega$ gives $-c\,dK_z V_0$ for every $V_0\in\R^4$.
The same holds for the right hand side since
$d(\rho K)_z=\rho(z)dK_z$ on $\Sigma$.

Suppose that $\Psi(D)$ is a convex body with strictly convex
boundary $M=\Psi(\Sigma)$. Take the origin at any interior point
by a translation. Denote by $N$ the outward unit normal to $M$
and set $Y=J_0N$. The gradient of $\widehat K$ points outwards
since $\rho>0$. Consequently $\Psi_*X_\lambda=hY$, where
\[
        h(\Psi(z))=\frac{c\,|\nabla\widehat K(\Psi(z))|}
                         {\rho(z)\lambda_z(X(z))}>0,\qquad z\in\Sigma .
\]
For each $z\in\Sigma$ the map
\[
 \mathcal A_z\colon \xi_z\longrightarrow T_{\Psi(z)}M/\R Y(\Psi(z)),
 \qquad w\longmapsto c^{-1/2}[d\Psi_z w]
\]
is symplectic, by~\eqref{eq:chart-pair}. We are using the form
induced by $\widehat\omega$ on the quotient. If $\tau_M$ denotes
the frame~\eqref{eq:normal-frame} of this quotient, put
$\tau(z)=\mathcal A_z^{-1}\circ\tau_M(\Psi(z))$.

Let $\phi^t$ and $\psi^s$ be the flows of $X_\lambda$ and $Y$,
respectively. Differentiating
\[
 \Psi(\phi^t(z))=\psi^{s(t,z)}(\Psi(z)),\qquad
 s(t,z)=\int_0^t h(\Psi(\phi^\ell(z)))\,d\ell
\]
in the direction $w\in\xi_z$ gives
\[
 \mathcal A_{\phi^t(z)}\,d\phi^t_z w
     =\overline{d\psi^{s(t,z)}}_{\Psi(z)}\,\mathcal A_z w ,
\]
where the bar denotes the induced map on the quotient. Indeed,
the term involving $d_zs(t,z)w$ is a multiple of $Y$ at the end
point. Thus the two paths of vectors have the same coordinates
in the indicated frames at corresponding times. Put
\[
 \sigma=\min\{\mathrm{II}_p(\eta,\eta)\mid p\in M,\
                    \eta\in T_pM,\ |\eta|=1\}>0 .
\]
Both terms on the right hand side of~\eqref{eq:curvature} are at
least $\sigma$. Hence~\eqref{eq:lc-goal} follows from
\[
                 \Theta_\tau(t,z,w)\geq 2\sigma s(t,z)
                      \geq 2\sigma(\min_M h)t .
\]
The argument uses the induced symplectic maps on the quotients.
In particular it requires no equality between $\lambda$ and the
pullback of the radial contact form on $M$.

\smallskip
\noindent\emph{Elliptic coordinates.}
Assume $0<a_*\leq1/2$. We describe the change of variables
in~\cite[\S7.1]{LS}. In a cotangent chart $(q,p)$ we take
$\widehat\omega=\sum_j dp_j\wedge dq_j$, so the complex coordinates
for~\eqref{eq:normal-frame} are $p_j+iq_j$. In the present case
write $q=(y,x)\in\R\times(-\pi,\pi)$ and put
\[
 Q_{\rm e}(q)=\frac{1-\cosh(y+ix)}{2},\qquad
 \overline{U(q)}=\frac{i}{\sqrt{a_*}}\sinh\left(\frac{y+ix}{2}\right).
\]
Then $Q_{\rm e}(q)=a_*\overline{U(q)}^{\,2}$. In particular, for every
$|u|<1$ the choice
\[
        y+ix=2\operatorname{arsinh}(-i\sqrt{a_*}\,\bar u)
\]
gives $U(q)=u$. We use the branch taking $0$ to $0$, defined on
the open unit disk. The function $\sinh$ is injective with nonzero
derivative on the strip $|\operatorname{Im}z|<\pi/2$. Thus
$U^{-1}$ is well-defined and smooth on $|u|<1$, including at $u=0$.

The two distances to the primaries and their product are
\[
 R_1=|Q_{\rm e}|=\tfrac12(\cosh y-\cos x),\qquad
 R_2=|1-Q_{\rm e}|=\tfrac12(\cosh y+\cos x),\qquad
 \chi=R_1R_2 .
\]
In particular $R_1,R_2$ are smooth even at $q=0$ and $R_2>0$ on
the strip. Define
\[
 g(q)=\tfrac14\sinh y\sin x,\qquad
 F(q)=\tfrac18(\sin 2x,\sinh 2y).
\]
With the order $(y,x)$ of the coordinates, differentiation gives
\[
 (DQ_{\rm e})^T DQ_{\rm e}=\chi\,\id,\qquad
 (DQ_{\rm e})^T iQ_{\rm e}=F-\nabla g.
\]
For $u\ne0$ we set $q=U^{-1}(u)$ and
$p=DQ_{\rm e}(q)^T P+\nabla g(q)$, with $P$ as
in~\eqref{eq:lc-cover}. In view of the formula for $\Pi^*(P\cdot dQ)$,
this is the restriction of the map
\[
 \Psi_{\rm e}(u,v)=(q,p),\qquad
 q=U^{-1}(u),\qquad p=-2a_*^2DU(q)^T v+\nabla g(q).
\]
Since $DU(q)$ is invertible, this last formula gives a diffeomorphism
of $\mathcal U$ onto its image, also at collision. Moreover
\[
 \Psi_{\rm e}^*(p\cdot dq)=-2a_*^2v\cdot du+d(g\circ U^{-1}),
 \qquad \Psi_{\rm e}^*\widehat\omega=2a_*^2\omega_0 .
\]

For $q\ne0$ multiply $H(Q_{\rm e}(q),P)-E$ by $\chi(q)$ and express
the result in $(q,p)$. Since
$p-F=DQ_{\rm e}(q)^T(P-iQ_{\rm e})$, we obtain the smooth Hamiltonian
\[
 K_{\rm e}(q,p)=\tfrac12|p-F(q)|^2-mR_2-nR_1
              -\big(E+\tfrac12|Q_{\rm e}(q)-n|^2\big)R_1R_2 .
\]
For $u\ne0$ we have $R_1=a_*|u|^2$ and hence
\[
 (K_{\rm e}\circ\Psi_{\rm e})(u,v)
   =\frac{a_*^2R_1R_2}{|u|^2}K(u,v)
   =a_*^3|1-a_*\bar u^2|\,K(u,v).
\]
By continuity $K_{\rm e}\circ\Psi_{\rm e}=a_*^3|1-a_*\bar u^2|\,K$
on all of $\mathcal U$. Thus in~\eqref{eq:chart-pair} we have
$c=2a_*^2$ and $\rho(u,v)=a_*^3|1-a_*\bar u^2|$. In particular
\[
 \rho\geq a_*^3(1-a_*)>0,\qquad
 \frac{c}{\rho}=\frac{2}{a_*|1-a_*\bar u^2|}.
\]
At collision $K_{\rm e}(0,p)=|p|^2/2-m$ and
the factor in~\eqref{eq:chart-time} is $2/a_*$.
By~\cite[\S\S7 and~10.3]{LS}, $\Psi_{\rm e}(D)$ is a convex body
with strictly convex boundary. This proves~\eqref{eq:lc-goal}
in the first range.

\smallskip
\noindent\emph{The two polynomial changes in Levi--Civita coordinates.}
Assume $1/2<a_*\leq221/256$. We now use~\cite[\S8]{LS}. Start with
\[
 \zeta=\bar u=x+iy,\qquad p_\zeta=-2\bar v .
\]
Thus $Q=a_*\zeta^2$ and $p_\zeta\cdot d\zeta=-2v\cdot du$.
In these coordinates
\[
 8K=\big|p_\zeta-2i|\zeta|^2\zeta\big|^2+8V(\bar\zeta).
\]
In particular the center of the momentum disk is $2i|\zeta|^2\zeta$.
This fixes the sign of the momentum translation in~\cite[\S8.1]{LS}.

For clarity we give the two maps explicitly. Set $d=5$ for
$1/2<a_*\leq103/128$ and $d=9$ for
$103/128<a_*\leq221/256$. In the following formulas $b_5=100$
and $b_9=1000$. Define
\[
 (A_d,C_d,D_d)(x,y)=\frac1{b_d}
 \sum_{\substack{i,j\geq0\\ 1\leq i+j\leq(d-1)/2}}
           c^{(d)}_{ij}\,x^{2i}y^{2j} .
\]
The triples $c^{(d)}_{ij}$ are the coefficients
of~\cite[\S8.1, pp.~14--15]{LS}, here grouped by monomial.
{\small\setlength{\arraycolsep}{3pt}
\[
\begin{array}{c|rr}
 (i,j)& c^{(5)}_{ij} & c^{(9)}_{ij}\\ \hline
 (1,0)&(-3,10,76)&(-94,-18,176)\\
 (0,1)&(-24,-1,50)&(-118,-105,7)\\
 (2,0)&(-11,48,54)&(-9,130,347)\\
 (1,1)&(-42,21,63)&(150,192,-62)\\
 (0,2)&(-2,12,-9)&(123,163,26)
\end{array}
\quad
\begin{array}{c|r}
 (i,j)& c^{(9)}_{ij}\\ \hline
 (3,0)&(189,129,305)\\
 (2,1)&(-91,19,31)\\
 (1,2)&(29,53,-20)\\
 (0,3)&(-19,-51,9)\\
 \vphantom{(0,4)}&
\end{array}
\quad
\begin{array}{c|r}
 (i,j)& c^{(9)}_{ij}\\ \hline
 (4,0)&(-190,201,224)\\
 (3,1)&(-358,-63,54)\\
 (2,2)&(128,46,9)\\
 (1,3)&(2,21,31)\\
 (0,4)&(-2,30,12)
\end{array}
\]
}
We use the base map $\Phi_d$ and the function $g_d$ given by
\[
 \Phi_d(x,y)=\big(x(1+A_d),y(1+C_d)\big),\qquad
 g_d(x,y)=xyD_d .
\]

We recall why $\Phi_d$ is a diffeomorphism of the open unit disk
onto its image. Write $\Phi_d=(U_1,U_2)$. The bounds
in~\cite[\S8.1, p.~15]{LS} imply
\[
 \partial_xU_1>0,\qquad \partial_yU_2>0,\qquad
 \det D\Phi_d>0,\qquad \partial_xU_1-(x/y)\partial_yU_1>0
\]
on the closed disk, with the last expression extended by continuity
to $y=0$. By parity and the first two inequalities the signs of
$x,y$ are preserved. For $0<y<1$ and $x=\sqrt{1-y^2}$ we have
\[
 \frac{d}{dy}U_1(\sqrt{1-y^2},y)
       =-\frac{y}{x}\left(\partial_xU_1-\frac{x}{y}\partial_yU_1\right)<0 .
\]
Consequently in the closed first quadrant each nonempty level
of $U_1$ in the disk is a graph $x=x(y)$ over an interval. Along
this graph $dU_2/dy=\det D\Phi_d/\partial_xU_1>0$. This gives
injectivity there and, by reflection, on the whole disk. The
inverse is smooth since the determinant is positive.

With the same convention for $\widehat\omega$ as in the elliptic
chart, define $\Psi_d(u,v)=(q,p)$ by
\[
      q=\Phi_d(\zeta),\qquad
      p=D\Phi_d(\zeta)^{-T}\big(p_\zeta+\nabla g_d(\zeta)\big).
\]
Here $L^{-T}$ denotes the transpose of the inverse of $L$. This
defines a diffeomorphism from $\mathcal U$ onto its image. In
particular $D\Phi_d(0)=\id$ and the formula is regular at collision.
Taking the pullback of the tautological form we get
\[
 \Psi_d^*(p\cdot dq)=-2v\cdot du+d\big(g_d(\bar u)\big),\qquad
 \Psi_d^*\widehat\omega=2\omega_0 .
\]
Choose $K_d=K\circ\Psi_d^{-1}$. Then~\eqref{eq:chart-pair} holds
with $c=2$, $\rho=1$, so $d\Psi_d X=2X_{K_d}\circ\Psi_d$ on
$\Sigma$. By~\cite[\S\S8 and~10.3]{LS} the body
$\Psi_d(D)$ is convex with strictly convex boundary. This proves
\eqref{eq:lc-goal} in the second and third ranges.

\smallskip
\noindent\emph{Convexity in the original chart.}
If $a_*>221/256$ and $\delta\geq1/4$, the estimate
in~\cite[\S5]{LS} gives positive definiteness of the restriction of
$K''(z)$ to $T_z\Sigma$ for every $z\in\Sigma$. Thus one can take
$\Psi=\id$, $\widehat K=K$ and $c=\rho=1$. Indeed $\Sigma$ is
already star-shaped and its second fundamental form is the
restriction of $K''/|\nabla K|$. The proof of~\eqref{eq:lc-goal}
applies verbatim.

All these charts intertwine the deck involution with the
antipodal map. Indeed $U$ and $\Phi_d$ are odd, their
differentials are even and the gradients of $g$ and $g_d$ are odd.
In particular each construction describes the same regularized
double cover through collision.

For $1/2\leq a_*\leq18/25$ there is also an alternative chart
in~\cite[\S9.1]{LS}, obtained by lifting the base change
$(y,x)\mapsto(y,(x+\sin x)/2)$ in elliptic coordinates. Its
cotangent lift sends $(p_y,p_x)$ to $(p_y,2p_x/(1+\cos x))$,
which is smooth since $|x|<\pi$. We have used the polynomial
chart of degree five in the interior of this range. A different
change of coordinates is used in~\cite[\S9.3, Proposition~9.1]{LS}.
There the change of one base coordinate is quadratic and depends
on the mass. The resulting convexity assertion is local near the
collinear equilibrium. In the last row of our table we need an
estimate on the entire three-sphere.

\smallskip
\noindent\emph{The estimate near the critical energy.}
Suppose $a_*>221/256$ and $0<\delta<1/4$. Write $s$ for time
along $X$, so that $dz/ds=X(z)$. We use~\cite[Proposition~4.1
and~\S6]{LS}. The pointwise estimate (4.1)
of that paper will be applied to arbitrary orbit segments.

Set $S=9/16$ and define
\[
 T(u,v)=(Su,S^{-1}v),\qquad G=K\circ T,\qquad
 \Sigma_T=T^{-1}(\Sigma).
\]
Since $T$ is linear and symplectic, $\Sigma_T$ is star-shaped and
$T$ conjugates the Hamiltonian flow of $G$ to that of $K$ with the
same time parameter. For $z\in\Sigma$ set $y=T^{-1}z$ and put
\[
 N_y=\frac{\nabla G(y)}{|\nabla G(y)|},\qquad
 Y_y=J_0N_y,\qquad L_y=(\R N_y\oplus\R Y_y)^\perp .
\]
The function denoted by $b$ in~\cite[\S4]{LS} will be written
\[
 \beta(z)=G''(y)[Y_y,Y_y]+
          \min_{\substack{\eta\in L_y\\|\eta|=1}}G''(y)[\eta,\eta].
\]
It is continuous since the minimum is taken over the unit circles
of a smooth plane bundle. In the order $(u_1,u_2,v_1,v_2)$ the
first vector in~\eqref{eq:normal-frame} is
$(-N_2,N_1,N_4,-N_3)$ when $N_y=(N_1,N_2,N_3,N_4)$. This is
precisely the vector $IN_y$ of~\cite[Proposition~4.1]{LS}. Transport the
frame~\eqref{eq:normal-frame} on $\Sigma_T$ by $T$ to the
symplectic quotient $T\Sigma/\R X$. Use the projection of $\xi$
onto this quotient to obtain a frame $\tau_0$ of $\xi$.

Fix any $z_0\in\Sigma$ and any $w_0\in\xi_{z_0}\setminus\{0\}$.
Let $\psi_K^s$ be the flow of $X$ on $\Sigma$ and set
$z(s)=\psi_K^s(z_0)$. Let $\theta(s)$ be any continuous lift
of the argument of $[d\psi_K^s(z_0)w_0]$ in the projected
frame $\tau_0(z(s))$. Applying~\eqref{eq:hessian} to $G$ along
$T^{-1}z(s)$ yields
\[
                         \frac{d\theta}{ds}\geq\beta(z(s)).
\]
We now use the particular linear map $B$ and smooth real function
$f$ of~\cite[p.~8]{LS}. For $z=(u,v)\in\Sigma$ write
$X(z)/|X(z)|=(j(z),k(z))$ in the two planar coordinates and set
\[
 B(u,v)=(u,2v+\tfrac{15}{4}iu),\qquad
 f(z)=\tfrac12 u\times k(z)+\tfrac38 v\cdot k(z).
\]
With $D_X$ denoting differentiation along $X$, the estimate
verified in~\cite[\S6]{LS} reads
\begin{equation}\label{eq:liu-salomao}
 \beta(z)>
 \left|D_X\left(\frac{BX}{|BX|}\right)(z)\right|+df_z(X(z))
                    \qquad\text{for every }z\in\Sigma .
\end{equation}
There are two coordinate domains in this verification. The inner
one covers $|u|\leq0.775$ and the outer one covers
$3/5\leq|u|^2<1$. They overlap since $0.775^2>3/5$. The two
orthonormal frames of $L_y$ used to compute the minimum differ
by a constant quarter turn, see~\cite[\S6.1]{LS}. In particular
both computations concern the same $\beta$ and the same function
$f$ on $\Sigma$. No change of time is made on passing from one
domain to the other.

The strict inequality~\eqref{eq:liu-salomao} and compactness give
\[
                    \epsilon:=\min_\Sigma(\beta-df(X))>0 .
\]
Regard a frame as a linear map from $\R^2$ to the corresponding
fiber and denote by $R_\alpha$ rotation through
$\alpha$ radians. Define
\[
                    \tau(z)=\tau_0(z)\circ R_{f(z)} .
\]
This is a global symplectic frame. The argument in $\tau$ satisfies
\[
 \frac{d}{ds}\big(\theta(s)-f(z(s))\big)
 \geq\beta(z(s))-df_{z(s)}(X(z(s)))\geq\epsilon .
\]
For each $t\geq0$ let $s\geq0$ be determined by
\[
               t=\int_0^s\lambda_{z(\ell)}(X(z(\ell)))\,d\ell .
\]
Such an $s$ exists and is unique since $\min_\Sigma\lambda(X)>0$.
Then $\phi^t(z_0)=z(s)$ and the differentials of the two flows
agree on the quotient at corresponding times, as above. Hence
\[
 \begin{split}
 \Theta_\tau(t,z_0,w_0)
   &=\theta(s)-f(z(s))-\theta(0)+f(z_0)\\
   &\geq\epsilon s\geq\frac{\epsilon}{\max_\Sigma\lambda(X)}\,t .
 \end{split}
\]
This proves~\eqref{eq:lc-goal} also in the last range.

We have verified both hypotheses of Theorem~\ref{thm:uniform}
on $\Sigma$, with $b=0$ in~\eqref{eq:growth} in the chosen frame.
It follows that the Reeb flow of $\lambda$ is right-handed.
Since $X=\lambda(X)X_\lambda$ on the whole of $\Sigma$, the
assertion for the regularized Hamiltonian flow follows by the
invariance under positive changes of time proved in
Section~\ref{sec:prelim}. This applies to either choice of primary.
\end{proof}

\begin{remark}
The formulation in~\cite[Conjecture~6.2.3]{Lhu} includes the limiting
cases $\mu=0,1$. After interchanging the primaries if necessary one
obtains the rotating Kepler problem. For every $E<-3/2$ the
regularization of its bounded component obtained by combining the
Ligon--Schaaf and Levi--Civita maps gives a strictly convex
three-sphere in $\R^4$, by Frauenfelder, van Koert and
Zhao~\cite[Theorem~A]{FKZ}. Taking the origin at an interior point
of the convex body, Theorem~\ref{thm:main} gives right-handedness
also in this case.
\end{remark}


\section{An example concerning the choice of a disk binding}
\label{sec:kappa}

We prove Theorem~\ref{thm:kappa}. Let $\lambda$ be a dynamically convex
contact form on $S^3$ and let $\gamma$ be a periodic orbit bounding a
disk-like global surface of section. Choose a disk page $\Sigma$ as in
Section~\ref{subsec:braids}, transverse to the lifted vector field up to the
boundary of $M_\gamma$. For $z\in S^3\setminus\gamma$ and $T>0$ set
\[
 t_-(z)=\max\{s\leq0\mid\phi^s(z)\in\Int\Sigma\},\qquad
 t_+(T,z)=\min\{s\geq T\mid\phi^s(z)\in\Int\Sigma\}.
\]
Close the trajectory from time $t_-(z)$ to time $t_+(T,z)$ by a path
in $\Int\Sigma$ and denote the linking number of the resulting loop
with $\gamma$ by $n_\gamma(T,z)$. The closing path is immaterial since
$\Int\Sigma$ is simply connected. This integer counts complete returns
on the extended interval. If $B$ is an upper bound for the return time,
then $n_\gamma(T,z)\geq T/B$.

Fix a global symplectic frame $\tau$ of $\xi=\ker\lambda$. With the
notation of~\eqref{eq:growth}, the number defined in~\cite[(5)]{FH}
is given by
\[
 \kappa(\gamma)=
 \liminf_{T\to+\infty}\ \inf_{\substack{z\in S^3\setminus\gamma\\
                                  v\in\xi_z\setminus\{0\}}}
       \frac{\Theta_\tau(T,z,v)}{n_\gamma(T,z)} .
\]
Indeed $\Theta_\tau$ is measured in radians. Two choices of $\tau$
change the numerator by a uniformly bounded amount. To see the
corresponding assertion for the denominator, let $\theta$ be the page
map on $M_\gamma$. The difference between $n_\gamma(T,z)$ and
$\int_0^T d\theta(X_\lambda)(\phi^s(z))\,ds$ is at most two. For two
page maps the differentials differ by the differential of a smooth
real-valued function on $M_\gamma$, since both have period one on a
meridian. The two integrals therefore differ by a bounded amount.
Together with the uniform linear upper bound for $|\Theta_\tau|$ and
the lower bound for $n_\gamma$, this proves independence of the choices.

By~\cite[Theorem~1.13]{FH}, $\kappa(\gamma)>2\pi$ implies
right-handedness. On the other hand, for every periodic orbit
$P\ne\gamma$ we have
\begin{equation}\label{eq:kappa-upper}
 \frac{\kappa(\gamma)}{2\pi}\leq\frac{\rho(P)}{\lk(\gamma,P)} .
\end{equation}
In fact, if $z\in P\cap\Int\Sigma$ and $T_P$ is the period of $P$,
then $n_\gamma(mT_P,z)=m\lk(\gamma,P)$ for every $m\in\N$. For any
$0\ne v\in\xi_z$, $\Theta_\tau(mT_P,z,v)/(2\pi m)$ converges to
$\rho(P)$. Taking this sequence of times proves the inequality.

We shall construct a strictly convex energy level carrying two simple
periodic orbits $x,y$ with $\rho(x),\rho(y)<2$. For every disk binding
$\gamma$ at least one of these orbits will be distinct from $\gamma$
and will link $\gamma$ at least twice. The order of these choices
allows us to use the same two orbits for all possible bindings.

\subsection{The construction}

Use the Euclidean inner product on $\C^2=\R^4$, and denote by $J_0$
multiplication by $i$. Set
\[
 H_0(z)=\sum_{j=1}^2\left(\frac{|z_j|^4}{4}+\frac{|z_j|^2}{4}\right),
 \quad a=\sqrt{3/2},\quad b=\sqrt{1/2},\quad E_0=H_0(a,b)=9/8 .
\]
Writing $\omega_j(z)=|z_j|^2+1/2$, we have
$\nabla H_0=(\omega_1z_1,\omega_2z_2)$. Each argument increases with
speed $\omega_j$ in Hamiltonian time wherever it is defined.
In particular the curves
\begin{equation}\label{eq:two-knots}
 x(t)=(ae^{2it},be^{it}),\qquad y(t)=(be^{it},ae^{2it}),
 \qquad t\in\R/2\pi\Z
\end{equation}
are simple periodic trajectories on $H_0^{-1}(E_0)$. They lie on
opposite sides of the invariant torus
$\mathcal T=H_0^{-1}(E_0)\cap\{|z_1|=|z_2|\}$. We shall keep the
value and differential of $H_0$ along both curves and prescribe its
Hessian there.

Put $D=\diag(2,1)$ as a complex linear operator. Along $x$ write
\[
 g(t)=Dx(t)=\nabla H_0(x(t)),\quad v(t)=J_0g(t)=\dot x(t),
 \qquad \dot g(t)=Dv(t).
\]
Let $\Pi_{v^\perp}$ denote real orthogonal projection onto $v^\perp$
and let $(w\otimes w)u=\langle w,u\rangle w$. Our prescribed real
symmetric operator along $x$ is
\begin{equation}\label{eq:target-hessian}
 A_*=\frac{\dot g\otimes\dot g}{\langle v,\dot g\rangle}
       +\delta\Pi_{v^\perp},\qquad \delta=1/100 .
\end{equation}
Since $\langle v,\dot g\rangle=\langle v,Dv\rangle>0$, the two
nonnegative summands have kernels with trivial intersection. Thus
$A_*$ is positive definite. Also
$A_*v=\dot g=H_0''(x)v$. This last identity is necessary if the
differential along $x$ is to be kept fixed. Prescribe the Hessian
along $y$ by interchanging the two complex coordinates.

\smallskip
\noindent\emph{Realization of the prescribed Hessian.}
Choose a radius $r_*>0$ such that the two Euclidean normal tubes of
radius $r_*$ are embedded, have disjoint closures and miss the coordinate
axes and $\{|z_1|=|z_2|\}$. In the tube about $x$ denote the nearest
point projection by $\pi_x$, put $u=z-\pi_x(z)$, $r=|u|$ and define
\[
 B(x(t))=A_*(t)-H_0''(x(t)),\qquad
 G_x(z)=\tfrac12\langle B(\pi_x(z))u,u\rangle .
\]
Along $x$, $G_x=dG_x=0$ and $du=\Pi_{v^\perp}$. Since $Bv=0$ and
$B$ is symmetric, $G_x''(x(t))=B(x(t))$ on the whole of $\R^4$.

Fix $0<r_0<r_*/2$ and $0<\eps<1$. There exists a smooth function
$\chi:[0,+\infty)\to[0,1]$ equal to one near zero, vanishing for
$r\geq r_0$, such that for all $r>0$
\[
 |r\chi'(r)|+|r^2\chi''(r)|\leq\eps .
\]
Indeed, for a fixed smooth function $\zeta$ equal to one on
$(-\infty,0]$ and zero on $[1,+\infty)$, with values in $[0,1]$, use
$\chi(r)=\zeta(1+A^{-1}\log(r/r_0))$ for $r>0$. The left hand side
is bounded by $2\|\zeta'\|_\infty/A+\|\zeta''\|_\infty/A^2$, so
$A$ can be chosen independently of $r_0$.

Set $F_x=\chi(r)G_x$ in the tube and extend it by zero. We claim that
there is a constant $C>0$, independent of $r_0,\eps$, such that for
$r\leq r_0$
\begin{equation}\label{eq:convex-blend}
 \begin{split}
 (H_0+F_x)''(z)
   &=(1-\chi(r))H_0''(\pi_x(z))+\chi(r)A_*(\pi_x(z))+\mathcal E(z),\\
 \|\mathcal E(z)\|&\leq C(r_0+\eps).
 \end{split}
\end{equation}
Here $A_*(x(t))$ denotes $A_*(t)$. In fact, uniformly for $r<r_*/2$,
\[
 |G_x|=O(r^2),\quad |dG_x|=O(r),\quad
 G_x''=B\circ\pi_x+O(r),\quad H_0''=H_0''\circ\pi_x+O(r).
\]
For $r>0$, $|dr|=1$ and $\|d^2r\|=O(1/r)$. The terms in
$(\chi G_x)''$ containing one or two derivatives of $\chi(r)$ are
therefore bounded by a constant times $\eps$. This proves the claim
and also gives $\|F_x\|_{C^1}\leq C r_0$ after increasing $C$.

Let $F_y(z_1,z_2)=F_x(z_2,z_1)$. By compactness and symmetry we may
take the same constants for the two tubes. Choose $\mu>0$ so that both
endpoint matrices in~\eqref{eq:convex-blend} are bounded below by
$\mu I$ on both curves. Choose $r_0,\eps$ so small that
$C(r_0+\eps)<\mu/2$. Then
\[
 H=H_0+F_x+F_y,\qquad M=H^{-1}(E_0)
\]
satisfy $H''>0$ everywhere, since outside the tubes $H_0''\geq I/2$.
The function $H$ is proper and has its unique minimum at $0$, of
value zero. Thus $M$ is smooth, compact and strictly convex and bounds
a body containing $0$ in its interior. The first jets along $x,y$ and
the Hamiltonian near $\mathcal T$ are unchanged. In particular
\eqref{eq:two-knots} still parametrizes two Hamiltonian trajectories.
All subsequent restrictions on $r_0,\eps$ can be imposed at this stage.

\subsection{The rotation numbers}

Hamiltonian time and Reeb time induce the same path on normal rays
up to an increasing change of parameter. Along $x$ put
$L(t)=\{g(t),J_0g(t)\}^{\perp}$ and identify it with
$T_{x(t)}M/\R v(t)$ by projection. Consider $U_t=\exp(tJ_0D)$.
Then $g(t)=U_tg(0)$, $v(t)=U_tv(0)$ and
$A_*(t)=U_tA_*(0)U_t^{-1}$. Writing a solution of the variational
equation tangent to $M$ as $U_tZ(t)$ gives
\[
 \dot Z=J_0 S Z,\qquad S=A_*(0)-D .
\]
Since $Sv(0)=0$, this equation preserves $g(0)^\perp$ and descends
to its quotient by $\R v(0)$. In the identification with $L(0)$
the symmetric form of the quotient equation is $S|_{L(0)}$ as a
quadratic form. Indeed $J_0$ commutes with orthogonal projection
onto $L(0)$ and $S$ kills the component along $v(0)$.

Write $n=g(0)/|g(0)|$ and $e=(-n_2,n_1)$, both real at time zero.
Since $g(0)=(2a,b)$, we obtain
\[
 n_2^2=\frac1{13},\qquad h=\langle Dn,n\rangle=\frac{25}{13},
 \qquad d=\langle De,e\rangle=\frac{14}{13}.
\]
If $q=\langle Dn,e\rangle$, then $hd-q^2=\det_\C D=2$. Also
$\dot g(0)=|g(0)|J_0Dn$. Evaluating~\eqref{eq:target-hessian} in
the basis $(e,J_0e)$ gives for the restriction of $S$ the matrix
\[
 \begin{pmatrix}-d+\delta&0\\0&q^2/h-d+\delta\end{pmatrix}
 =\begin{pmatrix}-d+\delta&0\\0&-2/h+\delta\end{pmatrix}.
\]
A constant symplectic scaling conjugates the quotient equation to
clockwise rotation with angular speed
$\Omega=\sqrt{(d-\delta)(2/h-\delta)}$. Such a scaling changes a lifted
argument by a bounded amount, so the number of turns per period in
the rotating frame is $-\Omega$.

Let $e(t)$ denote the first vector of~\eqref{eq:normal-frame} at $x(t)$.
The two components of $n(t)=U_t n$ have angular speeds $2,1$,
respectively. Substituting in the formula for $e(t)$ gives
$U_te(0)=e^{3it}e(t)$. The rotating frame therefore makes three
positive turns relative to the global frame during the prime period
$2\pi$. The unitary interchange of the coordinates carries the
linearized equation along $x$ to the one along $y$ and changes the
transported first frame vector by a constant sign. We conclude that
\begin{equation}\label{eq:xy-rotation}
 \rho(x)=\rho(y)=3-\sqrt{(14/13-1/100)(26/25-1/100)}\ \in(1,2).
\end{equation}

\subsection{Linking with an arbitrary binding}

Write $M_1=M\cap\{|z_1|\geq |z_2|\}$, $M_2=M\cap\{|z_2|\geq |z_1|\}$.
Radial projection identifies these two solid tori with the standard
solid tori in $S^3$. Denote by $K_j$ the core of $M_j$, oriented by
increasing $\arg z_j$. For an oriented loop $C$ in $M_j$ set
\[
 \wind_C z_j=\frac1{2\pi}\int_C d\arg z_j .
\]
Then $[C]=(\wind_C z_j)[K_j]$ in $H_1(M_j;\Z)$. Also
$\lk(K_1,K_2)=1$ with the stated orientations.

Let $\gamma$ be any periodic orbit bounding a disk-like global surface
of section. The common boundary $\mathcal T$ is invariant, so $\gamma$
lies in at least one of the closed solid tori. If $\gamma\subset M_1$
then $y\subset\Int M_2$ is disjoint from $\gamma$ and
\[
 \lk(\gamma,y)=(\wind_\gamma z_1)\lk(K_1,y)
              =2\wind_\gamma z_1 .
\]
This number is positive by the disk section and even by the displayed
formula. It is therefore at least two. If $\gamma\subset M_2$ the
same argument gives $\lk(\gamma,x)=2\wind_\gamma z_2\geq2$.
These alternatives include $\gamma=x$, $\gamma=y$ and orbits on
$\mathcal T$. By~\eqref{eq:kappa-upper} and~\eqref{eq:xy-rotation},
$\kappa(\gamma)/(2\pi)\leq\rho(x)/2<1$ for every such $\gamma$.

\subsection{Persistence of the obstruction}

We first show that the oriented link $x\cup y$ is not the closure of a
two-strand braid about any unknot. By~\eqref{eq:two-knots} and the
calculation above,
\[
 \lk(x,y)=\wind_x z_1\,\wind_y z_2=4 .
\]
The two-strand braid group is generated by a single positive half-twist
$\sigma_1$. A two-component closure is the closure of $\sigma_1^{2m}$
for some $m\in\Z$ and has linking number $m$ with the braid orientation.
The only possibility would therefore be the torus link $T(2,8)$.
We distinguish the two exteriors by the centers of their fundamental
groups.

For $j=1,2$ let $N_j$ be the complement in $M_j$ of an open tubular
neighborhood of $x$ for $j=1$ and of $y$ for $j=2$. Use on $M_j$ the
longitude angle $\arg z_j$ and meridian angle $\arg z_{3-j}$. In
these coordinates the corresponding knot is a $(2,1)$-cable, with
longitude listed first. Via the radial identification choose the
tubular neighborhood invariant under the circle action of speeds
$(2,1)$ in these angles. The map to the longitude circle on $N_j$
is a fibration whose fiber is a disk with two holes and whose monodromy
interchanges the holes. In particular, with a basepoint on $\mathcal T$,
we have an exact sequence
\[
 1\longrightarrow F_2\longrightarrow G_j:=\pi_1(N_j)
 \xrightarrow{\,d_j\,}\Z\longrightarrow0 ,
\]
where $F_2$ is the free group on the two inner boundary circles and
$d_j$ counts longitudinal winding. The inclusion of $\mathcal T$
is injective on fundamental groups. In fact the longitude maps to
$1$ under $d_j$ and the meridian represents, up to inversion and
conjugation, the product of the two free generators. This element
has infinite order. The image is proper since its intersection with
$F_2$ is cyclic.

Let $h_j\in G_j$ be the orbit of the basepoint under the circle
action. It is central, as is seen by applying the action to any loop
based at that point. Also $d_j(h_j)=2$. If $h\in G_j$ is central,
conjugation by $h$ acts trivially on the abelianization of $F_2$.
On the other hand this action interchanges the two generators whenever
$d_j(h)$ is odd. Hence $d_j(h)=2m$ for some $m\in\Z$. Now
$hh_j^{-m}$ is in the center of $F_2$, which is trivial. This proves
that the center of $G_j$ is generated by $h_j$.

Put $A=\pi_1(\mathcal T)$. By van Kampen's theorem the group of the
link exterior is $G=G_1*_A G_2$. To see that each central element
belongs to both factors, consider the tree with vertices the cosets
$gG_1,gG_2$ and edges $gA$ joining them. This is a tree by the normal
form for an amalgamated product. The vertex $G_j$ is fixed by $G_j$
and no adjacent edge is fixed by the whole of $G_j$, since its
stabilizer is conjugate in $G_j$ to the proper subgroup $A$. A second
fixed vertex would force the intervening path to be fixed. Thus a
central element must preserve the unique fixed vertex of each factor
and hence belong to both. In the common coordinates
$(\arg z_1,\arg z_2)$ on $\mathcal T$, the two centers in $A\simeq\Z^2$
are generated by $(2,1)$ and $(1,2)$, respectively. Their intersection
is trivial. This proves that $G$ has trivial center.

The two components of $T(2,8)$ can be realized as regular orbits of
the action $(z_1,z_2)\mapsto(e^{it}z_1,e^{4it}z_2)$ on $S^3$.
Another regular orbit gives a central element of the exterior group
by the same commuting homotopy. This element is nontrivial since such
an orbit links either component four times, as one sees by putting
the two orbits on nested tori. This proves the claimed distinction.

\begin{proof}[Proof of Theorem~\ref{thm:kappa}]
For a smooth positive function $r:S^3\to\R$ let
$M_r=\{r(z)z\mid z\in S^3\}$ and let $r_M$ denote the radial function
of $M$. The pullback of $\alpha_0|_{M_r}$ is $r^2\lambda_0$.
Consequently $C^2$ convergence of $r$ implies $C^1$ convergence of the
Reeb vector fields on $S^3$. By~\eqref{eq:xy-rotation} both $x$ and $y$ are
nondegenerate elliptic orbits. Choose disjoint local sections to these
orbits. The return maps vary continuously in $C^1$, so their fixed
points persist by nondegeneracy. The resulting simple orbits $x_r,y_r$
are $C^1$-close to $x,y$ after parametrizing on $\R/\Z$. Their
linearized paths in a global frame converge as well. By continuity of
the rotation number there exists a $C^2$-neighborhood $\mathcal U$
of $r_M$ such that for every smooth $r\in\mathcal U$ the level $M_r$
is strictly convex,
\[
 \rho(x_r)<2,\qquad \rho(y_r)<2,
 \qquad x_r\cup y_r\ \text{is oriented isotopic to } x\cup y .
\]
Here we use radial projection throughout to compare the links.
Every sufficiently small smooth $C^2$ perturbation of $M$ admits
such a radial parametrization.

Fix $r$ as above and any binding $\gamma$ of a disk-like global surface
of section on $M_r$. If $\gamma$ is one of $x_r,y_r$, its linking number
with the other is four. Otherwise both linking numbers are positive.
If both were one, the disk open book at $\gamma$ would present
$x_r\cup y_r$ as the closure of a two-strand braid by
\eqref{eq:degree}. We have just ruled this out. Thus for every such
$\gamma$ there is a $P\in\{x_r,y_r\}$ distinct from $\gamma$ with
$\lk(\gamma,P)\geq2$. Now~\eqref{eq:kappa-upper} gives
$\kappa(\gamma)\leq\pi\rho(P)<2\pi$.
\end{proof}

\begin{remark}
For the unperturbed example $M$ we can also check right-handedness
directly using~\cite{FH}. We give the argument since the binding
used in this verification depends on the side of $\mathcal T$.

Consider first $H_x=H_0+F_x$ at level $E_0$. In this remark the
tube about $x$ is $\{z\mid\dist(z,x)\leq r_0\}$, with $r_0$ as
in~\eqref{eq:convex-blend}. By radial projection the map
$\arg z_2/(2\pi)$ gives the disk open book with binding $K_1$. Let $\dot\varphi_2$ be the speed of $\arg z_2$
in Hamiltonian time. Off the tube it is $\omega_2$, extending
positively to the blow-up. In the tube $|z_2|$ is bounded away from
zero and $\|F_x\|_{C^1}\leq Cr_0$. Hence for $r_0$ small there are
$0<m_0<M_0$ such that $m_0\leq\dot\varphi_2\leq M_0$ everywhere
on the blow-up. In particular the pages are global surfaces of section.

Denote by $\dot\theta$ the angular speed of a nonzero normal solution
in~\eqref{eq:normal-frame}, still in Hamiltonian time. We claim that
there exists $\epsilon_0>0$ such that $\dot\theta\geq
\dot\varphi_2+\epsilon_0$ for every such solution. Outside the tube,
$H_0''\geq\diag(\omega_1,\omega_2)$ as real quadratic forms. Since
$\eta/|\eta|$ and $J_0n$ form a complex orthonormal basis, the sum
in~\eqref{eq:hessian} is at least the complex trace
$\omega_1+\omega_2\geq\omega_2+1/2$. Along $x$ we have
\[
 \langle A_*J_0 n,J_0 n\rangle
 =\langle H_0''J_0 n,J_0 n\rangle=25/13,\qquad
 \dot\varphi_2=1 .
\]
At a point $z$ of the level in the tube its unit normal differs
from the normal at $\pi_x(z)$ by $O(r_0)$, by the first derivative
estimate. Also $\dot\varphi_2=1+O(r_0)$. Thus~\eqref{eq:convex-blend}
bounds the second term of~\eqref{eq:hessian} below by
$25/13-O(r_0+\eps)$, uniformly in the tube. The first term is positive.
This proves the claim for all sufficiently small $r_0,\eps$.

Integrate $\dot\theta\geq(1+\epsilon_0/M_0)\dot\varphi_2$ along
the Hamiltonian interval corresponding to a Reeb interval of length
$T$. Its page displacement in turns differs from $n_{K_1}(T,z)$ by
at most two. The change of time is bounded above and below on this
compact level, so $n_{K_1}(T,z)\to+\infty$ uniformly in $z$.
We obtain $\kappa(K_1)\geq2\pi(1+\epsilon_0/M_0)>2\pi$ for $H_x$.
The same argument applies to $H_y=H_0+F_y$ with binding $K_2$.
Both auxiliary flows are therefore right-handed.

Use radial projection to put the three flows on $S^3$. On a neighborhood
of the closed side $M_1$ the full and first auxiliary forms agree,
and on a neighborhood of $M_2$ the full and second auxiliary forms
agree. Fix the same inner product on the standard contact structure
for all three metrics as in Section~\ref{sec:boxes}. For a pair of
ergodic measures carried by one closed side the trajectories, their
linearizations and all sufficiently short closing geodesics there
agree with those for the corresponding auxiliary flow. The same
linking inequalities therefore hold.

It remains to consider measures carried by opposite open sides.
For recurrent points $p_j\in\Int M_j$, $j=1,2$, take any pair of
return sequences as in~\eqref{eq:ell}. Each sufficiently short closing
arc, as well as all its sufficiently small $C^1$ perturbations, stays
in the open side of its endpoints. The linking number of the two
closed loops is the product of their longitudinal windings since
their respective cores link once. On $M_j$ the function $|z_j|$
is bounded away from zero and $d\arg z_j(X_\lambda)$ has a positive
minimum, by the $C^1$ estimates above and the positive change of time.
Thus the longitudinal winding on each side is bounded below by a
positive constant times the elapsed time minus a bounded closing
error. This gives a positive lower bound in~\eqref{eq:ell}. Since
$\Int M_1,\mathcal T,\Int M_2$ are disjoint invariant sets covering
$M$, ergodicity exhausts the possibilities.
\end{remark}


\begingroup
\raggedbottom
\urlstyle{same}
\newcommand{\doi}[1]{\href{https://doi.org/#1}{\nolinkurl{doi:#1}}}
\newcommand{\arxiv}[1]{\href{https://arxiv.org/abs/#1}{arXiv:#1}}
\renewcommand{\bibliofont}{\small}

\endgroup


\begin{thebibliography}{99}
\raggedright
\setlength{\itemsep}{1.3pt plus 0.2pt minus 0.3pt}
\interlinepenalty=10000

\bibitem{AEK}
A.~Abbondandolo, O.~Edtmair and J.~Kang,
\emph{On closed characteristics of minimal action on a convex three-sphere},
preprint, 2 December 2024, \arxiv{2412.01777v1}.

\bibitem{ABW}
P.~Albers, B.~Bramham and C.~Wendl,
\emph{On nonseparating contact hypersurfaces in symplectic $4$-manifolds},
Algebr. Geom. Topol. \textbf{10} (2010), no.~2, 697--737.
\doi{10.2140/agt.2010.10.697}.

\bibitem{Arn}
V.~I.~Arnol'd,
\emph{The asymptotic Hopf invariant and its applications},
Selecta Math. Soviet. \textbf{5} (1986), no.~4, 327--345.

\bibitem{Ben}
D.~Bennequin,
\href{https://numdam.org/book-part/AST_1983__107-108__87_0/}%
     {\emph{Entrelacements et \'equations de Pfaff}},
in \emph{III\textsuperscript{e} rencontre de g\'eom\'etrie du
Schnepfenried} (1982), vol.~1, Ast\'erisque \textbf{107--108},
Soc. Math. France, Paris, 1983, 87--161.

\bibitem{BEHWZ}
F.~Bourgeois, Y.~Eliashberg, H.~Hofer, K.~Wysocki and E.~Zehnder,
\emph{Compactness results in symplectic field theory},
Geom. Topol. \textbf{7} (2003), no.~2, 799--888.
\doi{10.2140/gt.2003.7.799}.

\bibitem{CDHR}
V.~Colin, P.~Dehornoy, U.~Hryniewicz and A.~Rechtman,
\emph{Generic properties of $3$-dimensional Reeb flows:
Birkhoff sections and entropy},
Comment. Math. Helv. \textbf{99} (2024), no.~3, 557--611.
\doi{10.4171/CMH/573}.

\bibitem{CGH}
V.~Colin, P.~Ghiggini and K.~Honda,
\emph{Sutured Heegaard Floer and embedded contact homologies are
isomorphic}, J. Eur. Math. Soc., published online 24 September 2025.
\doi{10.4171/JEMS/1719}. Numbering as in \arxiv{2403.16492v1}.

\bibitem{CGHH}
V.~Colin, P.~Ghiggini, K.~Honda and M.~Hutchings,
\emph{Sutures and contact homology I},
Geom. Topol. \textbf{15} (2011), no.~3, 1749--1842.
\doi{10.2140/gt.2011.15.1749}.

\bibitem{Deh1}
P.~Dehornoy,
\emph{Geodesic flow, left-handedness and templates},
Algebr. Geom. Topol. \textbf{15} (2015), no.~3, 1525--1597.
\doi{10.2140/agt.2015.15.1525}.

\bibitem{Deh2}
P.~Dehornoy,
\emph{Which geodesic flows are left-handed?}
Groups Geom. Dyn. \textbf{11} (2017), no.~4, 1347--1376.
\doi{10.4171/GGD/431}.

\bibitem{DRg}
P.~Dehornoy and A.~Rechtman,
\emph{Vector fields and genus in dimension $3$},
Int. Math. Res. Not. IMRN \textbf{2022}, no.~5, 3262--3277.
\doi{10.1093/imrn/rnaa255}.

\bibitem{DRs}
P.~Dehornoy and A.~Rechtman,
\emph{Left-handed geodesic flow of spheres of revolution},
preprint, 24 June 2025, \arxiv{2506.19979v1}.

\bibitem{EVHM}
J.~B.~Etnyre and J.~Van Horn-Morris,
\emph{Fibered transverse knots and the Bennequin bound},
Int. Math. Res. Not. IMRN \textbf{2011}, no.~7, 1483--1509.
\doi{10.1093/imrn/rnq125}. Numbering as in \arxiv{0803.0758v3}.

\bibitem{FH}
A.~Florio and U.~Hryniewicz,
\emph{Quantitative conditions for right-handedness of flows},
Ann. Sci. \'Ec. Norm. Sup\'er. (4) \textbf{58} (2025), no.~4, 899--941.
\doi{10.24033/asens.2620}.

\bibitem{FKZ}
U.~Frauenfelder, O.~van Koert and L.~Zhao,
\emph{On the problem of convexity for the restricted three-body problem
around the heavy primary},
Hokkaido Math. J. \textbf{51} (2022), no.~2, 287--317.
\doi{10.14492/hokmj/2020-370}.

\bibitem{FJR}
S.~Friedl, A.~Juh\'asz and J.~Rasmussen,
\emph{The decategorification of sutured Floer homology},
J. Topol. \textbf{4} (2011), no.~2, 431--478.
\doi{10.1112/jtopol/jtr007}. Numbering as in \arxiv{0903.5287v4}.

\bibitem{Ghys}
\'E.~Ghys,
\emph{Right-handed vector fields \& the Lorenz attractor},
Jpn. J. Math. \textbf{4} (2009), no.~1, 47--61.
\doi{10.1007/s11537-009-0854-8}.

\bibitem{GhysIMU}
\'E.~Ghys,
\emph{Linking in the 3-body problem},
lecture at \emph{Mathematics without Borders: The Centennial of the
International Mathematical Union}, Strasbourg, 27 September 2021.
\href{https://imucentennial.math.unistra.fr/slides/etienne_ghys.pdf}%
{Lecture slides}, 30~pp.

\bibitem{HP}
A.~Harris and G.~P.~Paternain,
\emph{Dynamically convex Finsler metrics and $J$-holomorphic embedding
of asymptotic cylinders},
Ann. Global Anal. Geom. \textbf{34} (2008), no.~2, 115--134.
\doi{10.1007/s10455-008-9111-2}.

\bibitem{HWZ}
H.~Hofer, K.~Wysocki and E.~Zehnder,
\emph{The dynamics on three-dimensional strictly convex energy surfaces},
Ann. of Math. (2) \textbf{148} (1998), no.~1, 197--289.
\doi{10.2307/120994}.

\bibitem{HWZT}
H.~Hofer, K.~Wysocki and E.~Zehnder,
\emph{A characterization of the tight $3$-sphere II},
Comm. Pure Appl. Math. \textbf{52} (1999), no.~9, 1139--1177.
\href{https://doi.org/10.1002/(SICI)1097-0312(199909)52:9\%3C1139::AID-CPA5\%3E3.0.CO;2-L}%
     {\nolinkurl{doi:10.1002/(SICI)1097-0312(199909)52:9<1139::AID-CPA5>3.0.CO;2-L}}.

\bibitem{Hdisk}
U.~L.~Hryniewicz,
\emph{Systems of global surfaces of section for dynamically convex
Reeb flows on the $3$-sphere},
J. Symplectic Geom. \textbf{12} (2014), no.~4, 791--862.
\doi{10.4310/JSG.2014.v12.n4.a5}.

\bibitem{H}
U.~L.~Hryniewicz,
\emph{A note on Schwartzman--Fried--Sullivan theory, with an application},
J. Fixed Point Theory Appl. \textbf{22} (2020), no.~1,
Paper No.~25, 20~pp. \doi{10.1007/s11784-020-0757-0}.

\bibitem{HSS1}
U.~L.~Hryniewicz, P.~A.~S.~Salom\~ao and R.~Siefring,
\emph{Global surfaces of section with positive genus for dynamically
convex Reeb flows},
J. Fixed Point Theory Appl. \textbf{24} (2022), no.~2,
Paper No.~45, 21~pp. \doi{10.1007/s11784-022-00950-z}.

\bibitem{HSS2}
U.~L.~Hryniewicz, P.~A.~S.~Salom\~ao and R.~Siefring,
\emph{On the knot types of periodic Reeb orbits of dynamically convex
contact forms}, preprint, revised 19 September 2026, \arxiv{2512.08190v3}.

\bibitem{Ju}
A.~Juh\'asz,
\emph{Holomorphic discs and sutured manifolds},
Algebr. Geom. Topol. \textbf{6} (2006), no.~3, 1429--1457.
\doi{10.2140/agt.2006.6.1429}.

\bibitem{KS}
\c{C}.~Kutluhan, S.~Sivek and C.~H.~Taubes,
\emph{Sutured ECH is a natural invariant},
Mem. Amer. Math. Soc. \textbf{275} (2022), no.~1350, v+136~pp.
\doi{10.1090/memo/1350}. Numbering as in \arxiv{1312.3600v3}.

\bibitem{Lhu}
M.~Lhuissier,
\emph{Le probl\`eme math\'ematique des trois corps, abord\'e
simultan\'ement sous l'angle de la recherche th\'eorique et celui
de la diffusion aupr\`es de publics vari\'es},
\href{https://drive.google.com/file/d/12pil-SefNRZLJVy6Vm0o47xNYJn9uvlu/view}%
{th\`ese de doctorat}, Universit\'e de Lyon, \'Ecole normale
sup\'erieure de Lyon, 21 November 2018.
\href{https://theses.fr/2018LYSEN077}{NNT 2018LYSEN077}.
\href{https://theses.hal.science/tel-02025349}{HAL tel-02025349}.

\bibitem{LSeq}
L.~Liu and P.~A.~S.~Salom\~ao,
\emph{Finite energy foliations and global dynamics in the restricted
three-body problem}, preprint, revised 25 May 2026,
\arxiv{2506.17867v2}.

\bibitem{LSHill}
L.~Liu and P.~A.~S.~Salom\~ao,
\emph{Birkhoff conjecture and finite energy foliations in Hill's lunar
problem}, preprint, 11 June 2026, \arxiv{2606.12912v1}.

\bibitem{LSsmall}
L.~Liu and P.~A.~S.~Salom\~ao,
\emph{The dynamics through the first two Lagrange necks in the
small-mass restricted three-body problem}, preprint, 6 November 2026,
\arxiv{2611.09034v1}.

\bibitem{LS}
L.~Liu and P.~A.~S.~Salom\~ao,
\emph{Birkhoff's retrograde orbit conjecture in the planar circular
restricted three-body problem}, preprint, 19 December 2026,
\arxiv{2612.32098v1}.

\bibitem{Mor}
H.~R.~Morton,
\emph{The multivariable Alexander polynomial for a closed braid},
in \emph{Low Dimensional Topology} (Funchal, 1998), H.~Nencka (ed.),
Contemp. Math. \textbf{233}, Amer. Math. Soc., Providence, RI, 1999,
167--172. \doi{10.1090/conm/233/03427}.

\bibitem{OS}
P.~Ozsv\'ath and Z.~Szab\'o,
\emph{Link Floer homology and the Thurston norm},
J. Amer. Math. Soc. \textbf{21} (2008), no.~3, 671--709.
\doi{10.1090/S0894-0347-08-00586-9}.
Numbering as in \arxiv{math/0601618v3}.

\bibitem{Pr}
R.~Prasad,
\emph{Volume-preserving right-handed vector fields are conformally Reeb},
J. Fixed Point Theory Appl. \textbf{24} (2022), no.~3, Paper No.~57.
\doi{10.1007/s11784-022-00970-9}.

\bibitem{Sh}
V.~V.~Shevchishin,
\emph{Pseudoholomorphic curves and the symplectic isotopy problem},
Habilitationsschrift, Ruhr-Universit\"at Bochum, 2001.
Preprint (2000), \arxiv{math/0010262}.

\bibitem{ST}
B.~Siebert and G.~Tian,
\emph{Lectures on pseudo-holomorphic curves and the symplectic isotopy
problem}, in \emph{Symplectic $4$-Manifolds and Algebraic Surfaces}
(Cetraro, 2003), F.~Catanese and G.~Tian (eds.),
Lecture Notes in Math. \textbf{1938}, Springer, Berlin, 2008, 269--341.
\doi{10.1007/978-3-540-78279-7_5}.
Numbering as in the
\href{https://www.math.uni-hamburg.de/home/siebert/preprints/cime.pdf}%
     {authors' manuscript}.

\bibitem{T}
C.~H.~Taubes,
\emph{The structure of pseudo-holomorphic subvarieties for a degenerate
almost complex structure and symplectic form on $S^1\times B^3$},
Geom. Topol. \textbf{2} (1998), no.~1, 221--332.
\doi{10.2140/gt.1998.2.221}.

\bibitem{Th}
W.~P.~Thurston,
\emph{A norm for the homology of $3$-manifolds},
Mem. Amer. Math. Soc. \textbf{59} (1986), no.~339, 99--130.
\doi{10.1090/memo/0339}.

\bibitem{Vog}
T.~Vogel,
\emph{On the asymptotic linking number},
Proc. Amer. Math. Soc. \textbf{131} (2003), no.~7, 2289--2297.
\doi{10.1090/S0002-9939-02-06792-8}.

\bibitem{W1}
C.~Wendl,
\emph{Automatic transversality and orbifolds of punctured holomorphic
curves in dimension four},
Comment. Math. Helv. \textbf{85} (2010), no.~2, 347--407.
\doi{10.4171/CMH/199}.

\bibitem{W3}
C.~Wendl,
\emph{Lectures on holomorphic curves in symplectic and contact geometry},
lecture notes, \href{https://www2.mathematik.hu-berlin.de/~wendl/pub/jhol_bookv33.pdf}%
{version 3.3, 7 May 2015}.

\bibitem{W2}
C.~Wendl,
\emph{Lectures on symplectic field theory},
lecture notes, revised 8 December 2016, \arxiv{1612.01009v2}.

\bibitem{Z}
K.~Zehmisch,
\emph{Holomorphic jets in symplectic manifolds},
J. Fixed Point Theory Appl. \textbf{17} (2015), no.~2, 379--402.
\doi{10.1007/s11784-014-0178-z}.

\end{thebibliography}
\end{document}